\documentclass[11pt,a4paper]{article}
\usepackage[hmargin=25mm,vmargin=21.25mm,headheight=14pt,headsep=7mm]{geometry}
\usepackage[T1]{fontenc}
\usepackage{lmodern}
\usepackage{amsmath,amssymb,amsthm,mathtools,bm}
\usepackage{enumitem,titlesec,fancyhdr,tocloft,xcolor,needspace}
\usepackage[unicode,colorlinks=true,linkcolor=blue!40!black,citecolor=blue!40!black,urlcolor=blue!40!black]{hyperref}
\numberwithin{equation}{section}
\newtheorem{theorem}{Theorem}[section]
\newtheorem*{periodictheorem}{Theorem A}
\newtheorem{proposition}[theorem]{Proposition}
\newtheorem{lemma}[theorem]{Lemma}
\theoremstyle{remark}\newtheorem*{remark}{Remark}
\newcommand{\R}{\mathbb R}
\newcommand{\C}{\mathbb C}
\newcommand{\Div}{\operatorname{div}}
\newcommand{\curl}{\operatorname{curl}}
\newcommand{\ran}{\operatorname{ran}}
\newcommand{\diag}{\operatorname{diag}}
\newcommand{\calL}{\mathcal L}
\newcommand{\norm}[1]{\left\|#1\right\|}
\titleformat{\section}{\normalfont\normalsize\bfseries}{\thesection.}{.65em}{}
\titleformat{\subsection}{\normalfont\normalsize\bfseries}{\thesubsection.}{.6em}{}
\titlespacing*{\section}{0pt}{3ex plus 1ex minus .2ex}{1.5ex}
\titlespacing*{\subsection}{0pt}{2.4ex plus .6ex minus .2ex}{1ex}
\allowdisplaybreaks[2]
\hypersetup{pdftitle={Nonlinear stability of planar viscous shocks for the compressible Navier--Stokes equations in the whole space},pdfsubject={Three-dimensional barotropic compressible Navier--Stokes equations},pdfauthor={Chenxiang Li, Min Li, Yatao Li and Minghua Yang}}
\begin{document}
\addtolength{\abovedisplayskip}{-2.95pt}
\addtolength{\belowdisplayskip}{-2.95pt}
\thispagestyle{empty}
\begin{center}
\vspace*{1mm}
{\Large\bfseries Nonlinear stability of planar viscous shocks for the\\[3pt]
compressible Navier--Stokes equations in the whole space\par}
\vspace{0.75em}
{\renewcommand{\thefootnote}{\fnsymbol{footnote}}%
\large Chenxiang Li, Min Li, Yatao Li and Minghua Yang\textsuperscript{*}\par}
\vspace{0.45em}
{\small School of Information Management and Mathematics,\\
Jiangxi University of Finance and Economics, Nanchang 330032, China\par}
\end{center}
\smallskip
\noindent\textbf{Abstract.}
We establish the nonlinear stability of weak planar viscous shocks for the three-dimensional barotropic compressible Navier--Stokes equations in $\mathbb{R}^3$, extending the result of Teng Wang and Yi Wang (J. Eur. Math. Soc. 28 (2026), 505--557) from $\mathbb{R}\times\mathbb{T}^2$ to the whole space. For small $H^2$ perturbations, we prove global existence and uniqueness of strong solutions and their uniform convergence to the prescribed shock profile, without any zero-mass condition or additional $L^1$ or $\dot H^{-1}$ assumption. Building on the low-frequency parabolic-dispersive semigroup estimates and momentum formulation developed by Zihua Guo, Zihao Song and the fourth author of the paper (arXiv:2509.17005, 2025), we establish corresponding resolvent estimates for the shock problem and exploit the conservative momentum structure to control nonlinear interactions. This overcomes the lack of a transverse Poincar\'e inequality in the whole space. We also construct examples showing that the gradient dissipation estimates generally fail relative to the unshifted shock profile.

\par\medskip
\setlength{\cftbeforetoctitleskip}{5pt}
\setlength{\cftaftertoctitleskip}{6pt}
\tableofcontents
\clearpage

\section{Introduction}\label{sec:results}
We consider the Cauchy problem for the three-dimensional barotropic compressible Navier--Stokes equations
\begin{equation}\label{NS}
\left\{
\begin{aligned}
&\rho_t+\Div(\rho u)=0,\\
&\rho(u_t+u\cdot\nabla u)+\nabla p(\rho)
=\mu\Delta u+(\mu+\lambda)\nabla\Div u,\\
&(\rho,u)|_{t=0}=(\rho_0,u_0),
\end{aligned}
\right.
\qquad (t,x)\in\R_+\times\R^3.
\end{equation}
Here $\rho>0$ is the density and $u=(u_1,u_2,u_3)^T$ the velocity. As in \cite{WW}, we take
\[
 p(\rho)=\rho^\Gamma,\quad \Gamma>1,\qquad
 \mu>0,\quad 2\mu+3\lambda\ge0,\qquad
 \nu=2\mu+\lambda,\quad \calL=\mu\Delta+(\mu+\lambda)\nabla\Div .
\]
We write $x=(z,y)$ in the moving shock frame, where $z$ is the normal coordinate and $y=(x_2,x_3)\in\R^2$ denotes the transverse variables. Let $u_\perp=(u_2,u_3)$ and let $e_1,e_2,e_3$ be the standard basis of $\R^3$.

In one space dimension, the zero mass condition ensures that the antiderivative of the perturbation vanishes at both infinities. Matsumura and Nishihara \cite{MN} used this property to prove the asymptotic stability of viscous shock waves. For perturbations of nonzero mass, the asymptotic behavior involves shifts and diffusion waves \cite{Liu,LZ,SX}. For the barotropic system with viscosity proportional to the pressure, Kang and Vasseur \cite[Theorems~1.1 and~1.2]{KV} proved contraction up to an absolutely continuous shift for weak shocks. The weighted relative entropy in the specific volume and effective velocity is nonincreasing for solutions in their class with finite initial relative entropy. For planar shocks in scalar conservation laws and composite waves in the barotropic system, see \cite{KVW19,KVW23}.

For perturbations periodic in the transverse variables, T.~Wang and Y.~Wang \cite[Proposition~3.6]{WW} combined the $a$-contraction method with higher-order energy estimates to control the $H^2$ norm of the perturbation about a shifted shock profile. For spatial oscillations and composite waves on $\R\times\mathbb T^2$, see \cite{Yuan} and \cite{KL,SW,TW}, respectively.

By translation invariance, the derivative of the shock profile belongs to the kernel of the one-dimensional linearized operator \cite{HuZ,MZ}. The corresponding eigenvalue at the origin also enters the low-frequency analysis of planar shocks \cite{GMWZ1,Z,ZS}. Under the uniform Evans condition and suitable structural assumptions, Gu\`es, M\'etivier, Williams and Zumbrun \cite[Theorem~1.1]{GMWZ} constructed viscous approximations of piecewise smooth inviscid shocks on a fixed time interval. For a transversal profile, the leading term of the Evans function at low frequencies is proportional to the inviscid Lopatinski determinant \cite[Proposition~2.23 and Theorem~A.2]{GMWZ}. Treating the shock front as an unknown and adjoining an equation for it removes the degeneracy at the origin \cite[Lemma~3.33 and Propositions~3.34--3.35]{GMWZ}.

\Needspace{3\baselineskip}
For small-amplitude extreme shocks with Laplacian viscosity in every equation, Freist\"uhler and Szmolyan \cite{FS} verified the inviscid Lopatinski condition and excluded zeros of the Evans function in $\{\Re s\ge0\}$ away from the origin under their convexity and genuine nonlinearity assumptions. For numerical results on ideal-gas shocks, see \cite{HLZ}. In \eqref{NS}, viscosity acts only on the velocity. We verify the low-frequency stability condition in Proposition~\ref{transmission-estimates} and prove spectral stability in Lemma~\ref{spectral}.

Nguyen \cite[Theorems~1.8 and~1.10]{Nguyen} proved nonlinear stability and decay for multidimensional Lax shocks under the uniform Evans condition and structural assumptions, for small $L^1\cap H^s$ perturbations with $s$ sufficiently large. In the low-frequency resolvent bounds of \cite[Propositions~2.2 and~4.1]{Nguyen}, the estimate for a normal derivative of the source uses integrability in $z$. For $f\in H^2(\R^3)$, $\mathcal F_y f\in L^2_\eta H^2_z$, but $\mathcal F_y f$ need not be integrable in $z$.

\Needspace{5\baselineskip}
Near a constant state, global existence and time decay have been studied in \cite{D,MNs} and \cite{GW,HZ}, respectively. Danchin and Xu \cite[Theorem~2.1 and Corollary~4.1]{DX} obtained optimal decay estimates in the critical $L^p$ framework under an additional low-frequency assumption. Guo, Song and Yang \cite[Theorem~1.1]{GSY} proved global well-posedness in critical Besov spaces with different integrability exponents at low and high frequencies. Their change of variables \cite[Eq.~(1.21)]{GSY} adds the low-frequency part of $(\rho-1)u$ to $u$, so that the new unknown agrees with $\rho u$ at low frequencies and with $u$ at high frequencies. Their low-frequency assumption concerns the initial density perturbation and momentum.

\Needspace{6\baselineskip}
For the full Navier--Stokes--Fourier system in $\R^3$, Huang and Xu \cite[Theorem~1.1, Eqs.~(1.5)--(1.6)]{HX} proved stability of weak planar viscous shocks without assuming spectral stability. For small $H^3\cap\dot H^{-1}$ perturbations of the conservative variables, the density, velocity and temperature converge in $H^3$ to the fixed profile in the moving shock frame. The mass perturbation on each normal line need not vanish \cite[Remark~1.2]{HX}. Indeed, for sufficiently localized perturbations the continuity equation gives \cite[Section~1.3]{HX}
\[
\partial_t\int_{\R}(\rho-R)(t,z,y)\,dz
=-\Div_y\int_{\R}\rho u_\perp(t,z,y)\,dz .
\]
In $\R^3$, $L^1\cap L^2\subset\dot H^{-1}$, and neither condition implies zero mass on each normal line. Huang and Xu \cite[Lemma~2.2 and Proposition~3.1]{HX} used a density-weighted $\dot H^{-1}$ estimate involving the inverse entropy Hessian and a modified curl operator. In Lemma~\ref{spectral} we adapt this estimate to the eigenvalue problem for the barotropic system.

\Needspace{3\baselineskip}
For the same system, Yujie Wang \cite[Theorem~2.2]{YW} obtained $H^2$ convergence for small $H^2\cap\dot H^{-1}$ perturbations of the conservative variables. Integration by parts in the pressure and viscous heating terms avoids third derivatives of the density. The dissipation controls those of the velocity and temperature in $L^2_{t,x}$.

Both \cite[Eq.~(1.5)]{HX} and \cite[Eq.~(2.7)]{YW} bound the space-time $L^2$ norm of the perturbation. For the heat equation the role of $\dot H^{-1}$ is explicit. By Plancherel's theorem, for $f\in L^2(\R^3)$,
\[
\int_0^\infty\|e^{t\Delta}f\|_{L^2(\R^3)}^2\,dt
=\frac12\int_{\R^3}\frac{|\widehat f(\xi)|^2}{|\xi|^2}\,d\xi
=\frac12\|f\|_{\dot H^{-1}(\R^3)}^2.
\]
This integral can diverge for arbitrarily small $H^2$ data. In the energy estimate for \eqref{NS}, each zeroth-order term arising from shock compression contains an exponentially decaying derivative of the profile. We therefore need an estimate near the shock, uniform as the transverse frequency tends to zero.

\Needspace{18\baselineskip}
\medskip
\noindent We recall the stability theorem for transversely periodic perturbations.

\begin{periodictheorem}[Wang--Wang {\cite[Theorem~2.3]{WW}}]
Let $(\rho^s,u^s)(x_1-\sigma t)$ be a planar $2$-viscous shock wave with $u^s=u_1^se_1$. There exist $\delta_0,\varepsilon_0>0$ such that if the shock strength satisfies $0<\delta\le\delta_0$ and
\[
 \|(\rho_0-\rho^s(x_1),u_0-u^s(x_1))\|_{H^2(\R\times\mathbb T^2)}\le\varepsilon_0,
\]
then \eqref{NS} on $\R\times\mathbb T^2$ has a unique global solution $(\rho,u)$. There exists an absolutely continuous shift function $X(t)$ such that, with spatial norms taken on $\R\times\mathbb T^2$,
\[
\begin{aligned}
 (\rho,u)(t,x)-(\rho^s,u^s)(x_1-\sigma t-X(t))&\in C([0,\infty);H^2),\\
 \nabla_x\big(\rho-\rho^s(x_1-\sigma t-X(t))\big)&\in L^2(0,\infty;H^1),\\
 \nabla_x\big(u-u^s(x_1-\sigma t-X(t))\big)&\in L^2(0,\infty;H^2).
\end{aligned}
\]
Moreover, as $t\to\infty$,
\[
 \|(\rho,u)(t,\cdot)-(\rho^s,u^s)(x_1-\sigma t-X(t))\|_{L^\infty}
 +|\dot X(t)|\longrightarrow0 .
\]
\end{periodictheorem}

\noindent\textit{Remark.}
Theorem~A requires no zero mass condition. On the cylinder, $\dot X(t)\to0$ implies $X(t)/t\to0$ \cite[Remarks~2.4--2.5]{WW}. A small constant translation of the shock shows that $X(t)$ need not tend to zero. In the whole space,
\[
 h\in\R\setminus\{0\}\quad\Longrightarrow\quad
 \|\rho^s(x_1-h)-\rho^s(x_1)\|_{L^2(\R^3)}=\infty .
\]
A displacement $h(y)$ can give a perturbation with small $H^2$ norm and infinite total mass (Theorem~\ref{fixed-obstruction}).

On $\R\times\mathbb T^2$ the shift controls a weighted average of the specific volume perturbation \cite[Lemma~3.1 and Eq.~(3.12)]{WW}. The sharp weighted Poincar\'e inequality \cite[Lemma~2.9]{KV} controls the normal variation, and the Poincar\'e inequality on $\mathbb T^2$ controls the transverse variation of the average. The latter fails on $\R^2$. Indeed, for $0\ne f\in C_c^\infty(\R^2)$,
\[
 \frac{\|f(\cdot/L)\|_2}{\|\nabla_y[f(\cdot/L)]\|_2}
 =L\frac{\|f\|_2}{\|\nabla_y f\|_2}\longrightarrow\infty\qquad(L\to\infty).
\]

\Needspace{6\baselineskip}
\medskip
\noindent\textbf{Question.} \textit{For a fixed weak shock, does Theorem~A extend to $\R^3$ without a zero mass condition or an additional $L^1$ or $\dot H^{-1}$ bound? If the solution converges uniformly to the prescribed shock profile, do the gradient estimates hold with respect to that same profile?}

\medskip
\noindent\textbf{The Cauchy problem in the whole space.}
For $x=(x_1,y)\in\R\times\R^2$, consider the planar $2$-viscous shock wave $(\rho^s,u^s)(x_1-\sigma t)$ of Theorem~A. By \cite[Eqs.~(2.3)--(2.4)]{WW},
\[
 \left\{\begin{aligned}
 -\sigma(\rho^s)' + (\rho^s u_1^s)'&=0,\\
 -\sigma(\rho^s u_1^s)' + \big(\rho^s (u_1^s)^2+p(\rho^s)\big)'&=\nu (u_1^s)'' .
 \end{aligned}\right.
\]
The end states satisfy the Rankine--Hugoniot conditions and the Lax entropy condition. We assume that the end-state densities lie in a fixed compact subinterval of $(0,\infty)$ and define the shock strength by
$\delta=p(\rho^s(-\infty))-p(\rho^s(+\infty))>0$.

For each $T<\infty$ the strong solutions considered here satisfy $\inf_{[0,T]\times\R^3}\rho>0$ and
\[
\begin{aligned}
(\rho,u)(t,x)-(\rho^s,u^s)(x_1-\sigma t)&\in C([0,T];H^2(\R^3)),\\
u(t,x)-u^s(x_1-\sigma t)&\in L^2(0,T;H^3(\R^3)).
\end{aligned}
\]
Uniqueness in Theorem~\ref{main} is understood in this class.

\Needspace{19\baselineskip}
\begin{theorem}\label{main}
Let $(\rho^s,u^s)(x_1-\sigma t)$ be a planar $2$-viscous shock wave with $u^s=u_1^se_1$. There exists $\delta_0>0$ such that for each shock of strength $0<\delta\le\delta_0$ there is an $\varepsilon_0>0$ with the following property. If
\begin{equation}\label{data}
 \|(\rho_0-\rho^s(x_1),u_0-u^s(x_1))\|_{H^2(\R^3)}\le\varepsilon_0,
\end{equation}
then \eqref{NS} has a unique global strong solution $(\rho,u)$ with density uniformly bounded away from zero. There exists a shift function $X\in C^1([0,\infty);L^2(\R^2))$, $X(0)=0$, such that, with spatial norms taken on $\R^3$,
\begin{equation}\label{shifted-regularity}
\begin{aligned}
 (\rho,u)(t,x)-(\rho^s,u^s)(x_1-\sigma t-X(t,y))&\in C([0,\infty);H^2),\\
 \nabla_x\big(\rho-\rho^s(x_1-\sigma t-X(t,y))\big)&\in L^2(0,\infty;H^1),\\
 \nabla_x\big(u-u^s(x_1-\sigma t-X(t,y))\big)&\in L^2(0,\infty;H^2).
\end{aligned}
\end{equation}
The $H^2$ norm of the shifted perturbation is bounded uniformly in time by a constant times the left-hand side of \eqref{data}. Moreover, as $t\to\infty$,
\begin{equation}\label{decay}
\begin{gathered}
 \|(\rho,u)(t,\cdot)-(\rho^s,u^s)(x_1-\sigma t-X(t,y))\|_{L^\infty(\R^3)}
 \longrightarrow0,\\
 \|X(t)\|_{L^\infty(\R^2)}+\|X_t(t)\|_{L^\infty(\R^2)}\longrightarrow0 .
\end{gathered}
\end{equation}
\end{theorem}

\begin{remark}
\begin{enumerate}[label=\textup{(\roman*)},leftmargin=*,itemsep=3pt,topsep=2pt]
\item\label{comparison} For each fixed shock, \eqref{shifted-regularity} extends the regularity and dissipation estimates of Theorem~A to $\R^3$. Here $\varepsilon_0$ may depend on the shock and $X$ depends on both $t$ and $y$. By \eqref{decay} and \eqref{phase-decay},
\[
 \lim_{t\to\infty}\big(\|X(t)\|_{\dot H^{1/2}(\R^2)}+\|X(t)\|_\infty+\|X_t(t)\|_\infty\big)=0 .
\]
Since $(\rho^s,u^s)'\in L^\infty$, \eqref{decay} and the mean value theorem give
\begin{equation}\label{prescribed-decay}
 \lim_{t\to\infty}\|(\rho,u)(t,\cdot)-(\rho^s,u^s)(x_1-\sigma t)\|_{L^\infty(\R^3)}=0 .
\end{equation}

\item For each finite $t$, the perturbations about the fixed and the shifted profiles both belong to $L^2(\R^3)$. By the remark after Theorem~A, a shift in \eqref{shifted-regularity} depending only on $t$ must vanish identically. For a given initial value the shift equation in \eqref{flatten} determines $X$ uniquely (Appendix~\ref{app:local}).

\item Nguyen \cite[Theorems~1.8 and~1.10]{Nguyen} obtained decay rates for small $L^1\cap H^s$ perturbations. For the full system, Huang and Xu \cite{HX} and Yujie Wang \cite{YW} proved $H^3$ and $H^2$ convergence, respectively, assuming smallness also in $\dot H^{-1}$. Here \eqref{LF-initial} requires only $L^2$ control at low frequencies. We obtain $L^\infty$ convergence to the prescribed profile in \eqref{prescribed-decay}, with no rate or assertion of $H^2$ convergence.
\end{enumerate}
\end{remark}

\Needspace{11\baselineskip}
Uniform convergence in \eqref{prescribed-decay} does not imply the gradient estimates in \eqref{shifted-regularity} with $X=0$.

\Needspace{10\baselineskip}
\begin{theorem}\label{fixed-obstruction}
For each shock in Theorem~\ref{main} there is a family of smooth initial perturbations tending to zero in $H^2(\R^3)$ and in $\dot H^{-\alpha}(\R^3)$ for every fixed $0<\alpha<1$. For each member of this family, $\rho_0-\rho^s$ belongs to neither $L^1(\R^3)$ nor $\dot H^{-1}(\R^3)$, and the corresponding solution satisfies
\begin{equation}\label{fixed-divergence}
\begin{aligned}
 \int_0^\infty\|\partial_{x_1}(\rho-\rho^s(x_1-\sigma t))\|_{L^2(\R^3)}^2\,dt&=\infty,\\
 \int_0^\infty\|\partial_{x_1}(u_1-u_1^s(x_1-\sigma t))\|_{L^2(\R^3)}^2\,dt&=\infty.
\end{aligned}
\end{equation}
For these data, every shift function satisfying \eqref{shifted-regularity} lies outside $L^2(0,\infty;L^2(\R^2))$.
\end{theorem}

For each such datum, Fatou's lemma gives $\liminf_{\alpha\uparrow1}\|\rho_0-\rho^s\|_{\dot H^{-\alpha}}\ge\|\rho_0-\rho^s\|_{\dot H^{-1}}=\infty$. In Section~\ref{sec:corproof} we use a weighted relative entropy estimate to compare the solution with distinct translates of the shock on disjoint transverse disks.

\Needspace{7\baselineskip}
\medskip\noindent\textit{The moving shock frame and the shift function.}
The change of variables $z=\sigma t-x_1$, $u\mapsto(\sigma-u_1,u_2,u_3)$ preserves the form of \eqref{NS}. The stationary shock profile is
\[
 \bar U(z)=(R(z),V(z)e_1)=(\rho^s(-z),(\sigma-u_1^s(-z))e_1).
\]
Write $f_\pm=f(\pm\infty)$ and $[f]=f_+-f_-$. In these coordinates the profile equations and the Rankine--Hugoniot conditions become \cite[Eq.~(2.8)]{WW}
\begin{equation}\label{profile}
\left\{
\begin{aligned}
&RV=\sigma_*>0,\qquad \nu V''=\sigma_* V'+p'(R)R',\\[2pt]
&R_-V_-=R_+V_+=\sigma_*,\qquad \sigma_* V_-+p(R_-)=\sigma_* V_++p(R_+).
\end{aligned}
\right.
\end{equation}
With $c(z)=\sqrt{p'(R(z))}$, the Lax entropy condition reads
\begin{equation}\label{lax}
V_->c_-,\qquad 0<V_+<c_+.
\end{equation}
By \eqref{profile} and the mean value theorem,
\[
 \sigma_*^2=R_-R_+\frac{[p]}{[R]}\sim1,\qquad
 \delta=[p]=-\sigma_*[V]\sim -[V]\sim [R]>0 .
\]
By translation we may assume $V(0)=(V_-+V_+)/2$. Choose $a>0$ so that $2a$ is smaller than the exponential decay rate in Lemma~\ref{profile-estimates}.

Since $-(z-X)=x_1-\sigma t+X$, the shift in the $z$-coordinate has the opposite sign to that in Theorem~\ref{main}. Choose $0<\kappa\le1$, $\ell$ with $\ell V'(0)>0$ and a real, even cutoff function $\chi\in C_c^\infty(\R^2)$ satisfying $\mathbf1_{\{|\eta|\le\kappa\}}\le\chi\le\mathbf1_{\{|\eta|\le2\kappa\}}$. Define the shifted density and velocity by
\begin{equation}\label{flatten}
\begin{aligned}
&(\widetilde\rho,\widetilde u)(t,z,y)=(\rho,u)(t,z+X(t,y),y),\\
&w=(r,\psi)=(\widetilde\rho-R,\widetilde u-Ve_1),\\
&X_t-\Delta_y X=-\chi(D_y)\ell \psi_1(t,0,y),\qquad X(0,y)=0.
\end{aligned}
\end{equation}
Then $w_0=(\rho_0-R,u_0-Ve_1)$. Following \cite[Eq.~(2.6)]{YW}, we use the logarithmic density perturbation $\Phi=\log(\widetilde\rho/R)$ in the energy estimates. We take the $L^4$ representative of $X\in\dot H^{1/2}(\R^2)$. Linearizing $\psi_1(t,0,y)$ gives the term $V'(0)X$, hence the damping term $\ell V'(0)\chi(D_y)X$ in \eqref{resolvent}.

\medskip\noindent\textit{Main difficulties and outline of the proof.}
To control the terms due to shock compression in \eqref{energy-integrated}, we need a bound on $\int_0^T\|e^{-a|z|}(\Phi,\psi)\|_2^2\,dt$ independent of $T$. The transverse Poincar\'e inequality used in \cite[Lemma~3.1 and Eq.~(3.9)]{WW} fails on $\R^2$. Even with the weight supplied by $V'$, the dissipation at a fixed time does not control the weighted norm. Indeed, for $f\in C_c^\infty(\R^3)$ with $f(0,\cdot)\ne0$, as $\varepsilon\downarrow0$,
\[
\varepsilon\,
\frac{\|e^{-a|z|}f(\varepsilon z,\varepsilon y)\|_2^2}
{\|\nabla[f(\varepsilon z,\varepsilon y)]\|_{H^2}^2}
\longrightarrow
\frac{\|f(0,\cdot)\|_{L^2(\R^2)}^2}{a\|\nabla f\|_2^2}>0 .
\]
We take the Laplace transform in $t$ and the Fourier transform in $y$, with $s=\gamma+i\tau$, $\gamma>0$, $k=|\eta|$ and $\varrho=(|s|^2+k^2)^{1/2}$.

At each end state we adapt the proof of the parabolic-dispersive semigroup estimate of Guo, Song and Yang \cite[Lemma~3.4, Eq.~(3.7)]{GSY}. For real frequencies, the uniform bounds on the acoustic spectral projectors and the heat equation for the divergence-free part of the velocity give \eqref{endstate-semigroup}. For a slow spatial eigenvalue $r$ with $\Re r>0$ in the outward normal coordinate, changing the normal frequency from $\Im r$ to $-ir$ changes the symbol by $O(\Re r)$. By Duhamel's formula (Lemma~\ref{endstate-bounds}),
\[
 \left.\begin{aligned}
 \gamma+c_0\bigl((\Im r)^2+k^2\bigr)&\le C\Re r,\\
 |s|&\le C(|r|+k)
 \end{aligned}\right\}
 \quad\Longrightarrow\quad
 \|e^{-r\,\cdot}\|_{L^2(0,\infty)}=(2\Re r)^{-1/2}\le C(\gamma+\varrho^2)^{-1/2}.
\]
Since $|r|\lesssim\varrho$, $(|r|+k+|s|)(\gamma+\varrho^2)^{-1/2}\lesssim1$.

The linearized operator in Section~\ref{sec:linear} satisfies $L_0\bar U'=0$. We remove this degeneracy by modifying the transmission conditions as in Gu\`es, M\'etivier, Williams and Zumbrun \cite{GMWZ}. By transversality and the uniform Lopatinski condition, the Evans function vanishes to first order in the radial variable. A column operation in \eqref{matchmatrix} then gives \eqref{matching-inverse}. The two inviscid acoustic roots at the downstream state coincide on the glancing set. Near this set, \eqref{ann}--\eqref{cancel} give
\[
 \mathcal T_+ C_+(0)\Pi_{n,\rm ac}=0,\qquad
 \mathcal T_+ C_+(0)\Pi_{p,\rm ac}
 =\mathcal T_+ C_+(0)(\Pi_{p,\rm ac}+\Pi_{n,\rm ac})=O(1).
\]

For the initial data, a direct application of \eqref{kernel-cs} before integration in $\tau$ would introduce the singular factor $k^{-1}$ as $\gamma\downarrow0$, since
\[
 \int_{\tau^2+k^2\le\varrho_0^2}\frac{d\tau}{\tau^2+k^2}
 =\frac2k\arctan\frac{\sqrt{\varrho_0^2-k^2}}k
 \qquad(0<k\le\varrho_0/2).
\]
If $\operatorname{supp}_\eta\widehat w_0\subset\{0<|\eta|<\varepsilon\}$, $\varepsilon<\varrho_0/2$, this bound is at least $\varepsilon^{-1}\|w_0\|_2^2$. But $\widehat w_0$ is independent of $\tau$, and $\partial_\tau\Im r\ge c_0>0$ on $\gamma\le\theta\varrho$ by Lemma~\ref{incoming-kernels}. The change of variables $\tau\mapsto\Im r$ and Lemma~\ref{hardy} give
\[
\int_{\{\tau:\,\varrho\le\varrho_0,\ \gamma\le\theta\varrho\}}
\left|\int_0^\infty e^{-rx}\widehat w_0(x,\eta)\,dx\right|^2d\tau
\le C\|\widehat w_0(\cdot,\eta)\|_{L^2(\R)}^2.
\]
On $\gamma\ge\theta\varrho$, \eqref{incoming-block} gives
$\int_{|\tau|\le\gamma/\theta}\int_0^\infty Ce^{-2c\gamma x}\,dx\,d\tau\lesssim1$.
These two estimates prove \eqref{LF-initial}.

\Needspace{6\baselineskip}
For the nonlinear terms the Fourier--Laplace transform depends on $\tau$. A product in \eqref{primitive-flat} may have nonzero mean in the transverse variables. For example,
\[
 \psi_2=\partial_{y_2}\psi_3
 \quad\Longrightarrow\quad
 \int_{\R^2}\psi_2\partial_{y_2}\psi_3\,dy=\|\partial_{y_2}\psi_3\|_{L^2_y}^2 .
\]
We therefore use the momentum formulation at low frequencies, following Guo, Song and Yang \cite[Eqs.~(4.3)--(4.4)]{GSY}. In the shifted coordinates of Section~\ref{sec:equations}, with $b$ as in \eqref{primitive-flat}, the identities $\rho_t+\Div(\rho b)=0$ and $(RV)'=0$ give
\[
\begin{aligned}
 &\rho(\partial_t+b\cdot\nabla)\psi_3-R(\partial_t+V\partial_z)\psi_3\\
 &\qquad=\partial_t(r\psi_3)+\Div\bigl((\rho b-RVe_1)\psi_3\bigr).
\end{aligned}
\]
The transverse derivative now acts on the product $\rho\psi_2\psi_3$. Its Fourier multiplier $i\eta_2$ vanishes at $\eta=0$. By \eqref{kernel-l2}, Plancherel's theorem and $|\eta_2|\le\varrho$,
\[
 \int_{\varrho\le\varrho_0}
 \frac{|\eta_2|^2}{\gamma+\varrho^2}
 \|\widehat{\rho\psi_2\psi_3}\|_{L^2(\R_z)}^2\,d\tau\,d\eta
 \le C\int_0^T\|\rho\psi_2\psi_3\|_2^2\,dt
 \le C\varepsilon_*^2\int_0^T\|\nabla\psi\|_2^2\,dt .
\]
Here $\|\rho\psi_2\psi_3\|_2\le C\|\psi\|_3\|\psi\|_6\le C\varepsilon_*\|\nabla\psi\|_2$ by \eqref{bootstrap}.

For the normal derivative we integrate by parts on each half-line. In \eqref{source-parts}--\eqref{gain-ratios}, the trace is bounded by $C\|\mathcal F_1\|_{H^1}$. Differentiation of the coefficient gives exponential decay, and differentiation of the slow exponential gives a factor $O(\varrho)$. For $\gamma\ge\theta\varrho$ we use \eqref{incoming-block}.

In $\rho u-RVe_1=R\psi+Vr e_1+r\psi$, the term $r\psi$ corresponds to $(\rho-1)u$ in \cite[Eq.~(1.21)]{GSY}. With $\psi$ as the velocity unknown, $\partial_t(r\psi)$ occurs in \eqref{velocity-flux}. Integrating by parts in time gives
\[
 -\int_0^Te^{-st}\partial_t(r\psi)\,dt
 =(r\psi)(0)-e^{-sT}(r\psi)(T)-s\int_0^Te^{-st}r\psi\,dt .
\]
Since $|s|^2/(\gamma+\varrho^2)\le1$, \eqref{shock-div-source} controls the last term. The products at $t=0,T$ are independent of $\tau$. Thus \eqref{LF-initial} and $|e^{-sT}|\le1$ yield \eqref{LF}. At higher frequencies we bound $\partial_t(r\psi)$ directly in $L^2$.

In Lemma~\ref{spectral} we use the density-weighted $\dot H^{-1}$ estimate of Huang and Xu \cite[Lemma~2.2 and Proposition~3.1]{HX} for eigenfunctions only. When $\eta=0$ and $s\ne0$, the conservation laws imply that the eigenfunctions in conservative variables have zero mean. Estimates \eqref{LF} and \eqref{initial-high} yield \eqref{hardy-full} uniformly in $\gamma>0$. The Paley--Wiener theorem \cite[Theorem~8.1.2]{STW} then gives \eqref{full}.

Lemmas~\ref{velocity-form} and~\ref{fluxbound} give \eqref{source-time}. Substituting \eqref{source-time} into \eqref{full} yields \eqref{observation-nonlinear}. Combining this bound with \eqref{energy-integrated} and \eqref{phaseenergy}, we obtain \eqref{closure}. For $C\varepsilon_*^2\le1/2$, absorption gives \eqref{aprioriestimate}.
The continuation criterion in Appendix~\ref{app:aux} then gives global existence.

\medskip\noindent\textit{Notation.}
We use the Euclidean norm for vectors and the induced operator norm $|\cdot|$ or $\|\cdot\|_{\rm op}$ for matrices. Appendix~\ref{app:basic} specifies the Fourier transform and Sobolev norms. Write $A\lesssim B$ if $A\le CB$ and $A\sim B$ if $A\lesssim B\lesssim A$. Unless otherwise indicated, constants may depend on the profile and on $a,\kappa,\chi,\ell$ but are independent of the final time.
\Needspace{12\baselineskip}
\section{Estimates for the linearized equations}\label{sec:linear}
For the perturbation $f=(f_\rho,f_u)$ about $\bar U$, set
\[
 A_0=\begin{pmatrix}1&0\\Ve_1&RI_3\end{pmatrix},\qquad
 F_i(\rho,u)=\begin{pmatrix}\rho u_i\\ \rho u u_i+p(\rho)e_i\end{pmatrix}.
\]
Linearizing \eqref{NS} in conservation form gives $f_t=Lf$, where
\[
 A_0 Lf=-\sum_{i=1}^3\partial_i\bigl(F_i'(\bar U)f\bigr)+(0,\calL f_u).
\]
The matrices $A_0^{\pm1}$ are smooth and bounded. For $\eta=(\eta_2,\eta_3)\in\R^2$, let $L_\eta=L(\partial_z,i\eta)$ on $L^2(\R;\C^4)$ with domain $H^1(\R)\times H^2(\R;\C^3)$. Write $(\phi,v)=\mathcal Cf=(f_\rho/R,f_u)$ for the first variation of $(\log\rho,u)$.
Since $V>0$ and the coefficient of $v_{zz}$ is $R^{-1}\diag(\nu,\mu,\mu)$, solving successively for $\phi_z$ and $v_{zz}$ gives
\begin{align*}
\|\partial_z\phi\|_{L^2(\R)}
&\le C_\eta(\|L_\eta f\|_{L^2(\R)}+\|\partial_zv\|_{L^2(\R)}+\|f\|_{L^2(\R)}),\\
\|\partial_z^2v\|_{L^2(\R)}
&\le C_\eta(\|L_\eta f\|_{L^2(\R)}+\|\partial_z\phi\|_{L^2(\R)}
+\|\partial_zv\|_{L^2(\R)}+\|f\|_{L^2(\R)}).
\end{align*}
Inserting the first inequality into the second, we use
$\|\partial_zv\|_2\le\epsilon\|\partial_z^2v\|_2+C_\epsilon\|v\|_2$ with $C_\eta\epsilon<1/2$. The reverse estimate follows from the definition of $L_\eta$. Hence
\begin{equation}\label{operator-graph}
\|f\|_{L^2(\R)}+\|L_\eta f\|_{L^2(\R)}
\sim_\eta \|\phi\|_{H^1(\R)}+\|v\|_{H^2(\R)}.
\end{equation}
Thus $L_\eta$ is closed with core $C_c^\infty(\R;\C^4)$.

For $w$ in \eqref{flatten}, let $\mathcal Bw=\ell\psi_1|_{z=0}$. In the shifted coordinates the linearized equations read
\begin{equation}\label{linear}
\left\{
\begin{aligned}
&w_t=Lw+\bar U'X_t-L(\bar U'X)+G,\\
&X_t-\Delta_y X+\chi(D_y)\mathcal Bw=0,\\
&w(0)=w_0,\qquad X(0)=0,
\end{aligned}
\right.
\qquad A_0G=\Div \mathcal F-(0,\partial_t Q).
\end{equation}
Here $\mathcal F=(\mathcal F_1,\mathcal F_2,\mathcal F_3)\in\R^{4\times3}$, $\Div\mathcal F=\sum_i\partial_i\mathcal F_i$ and $Q\in\R^3$.
As in \cite[Eq.~(2.46)]{GMWZ}, write $\zeta=(\tau,\eta,\gamma)$, $|\zeta|=\varrho$. Let $R_\eta(s)=(s-L_\eta)^{-1}$ and, with the unitary Fourier transform of Appendix~\ref{app:basic}, set
\[
\widehat f(s,z,\eta)=\int_0^\infty e^{-st}(\mathcal F_y f)(t,z,\eta)\,dt,
\qquad \widehat w_0(z,\eta)=(\mathcal F_yw_0)(z,\eta).
\]
By \eqref{flatten} and \eqref{linear}, the unshifted perturbation $f=w-\bar U'X$ satisfies
\[
f_t=w_t-\bar U'X_t=L(w-\bar U'X)+G=Lf+G,
\qquad f(0)=w_0.
\]
Taking the Fourier--Laplace transform for $\gamma\gg1$ gives
\begin{equation}\label{resolvent}
\begin{aligned}
\widehat f&=R_\eta(s)(\widehat w_0+\widehat G),\\
\widehat X&=\frac{-\chi(\eta)\mathcal B\widehat f}{s+k^2+d\chi(\eta)},
\qquad d=\mathcal B\bar U'=\ell V'(0)>0.
\end{aligned}
\end{equation}
The normalization at $z=0$ and \eqref{profilefirst} give $d\sim|\ell|\delta^2$. For a fixed profile, $k^2+d\chi\ge\min(\kappa^2,d)>0$, whence
\[
|s+k^2+d\chi|
\ge 2^{-1/2}(\gamma+|\tau|+k^2+d\chi)
\ge c_{d,\kappa}(1+|s|+k).
\]
Thus \eqref{resolvent} yields
\begin{equation}\label{phase-res}
(1+|s|+k)|\widehat X|\le C_{d,\kappa}|\mathcal B\widehat f|.
\end{equation}
Lemmas~\ref{spectral} and~\ref{remaining-resolvent} establish invertibility for $\Re s>0$, and Proposition~\ref{observation} justifies Laplace inversion.
\subsection{Low-frequency estimates at the end states}\label{sec:kernels}
Fix the profile and $a,\kappa,\ell$. The bounds are uniform in $\gamma>0,\tau,\eta$ for $0<\varrho\le\varrho_0$, with $\varrho_0\le\kappa$ sufficiently small.
At an end state $(R,Ve_1)$ with sound speed $c$, substitution of $e^{st+rz+i\eta\cdot y}$ into the linearized equations gives the acoustic characteristic polynomial
\begin{equation}\label{disp}
P(s,r,k)=(s+Vr)^2-\bigl(c^2+\frac\nu R(s+Vr)\bigr)(r^2-k^2).
\end{equation}
Let $\widehat L_*(\xi,\eta)$ denote the Fourier symbol of the linearization at this end state, including the transport term. As in \cite[Proposition~3.43 and Section~A.1.3]{GMWZ}, the slow modes satisfy $r\to0$ as $(s,\eta)\to0$, whereas the fast modes satisfy $|r|\gtrsim1$.

\Needspace{10\baselineskip}
\begin{lemma}\label{endstate-bounds}
At either end state, there exist constants $c_0,C>0$ such that
\begin{equation}\label{endstate-semigroup}
\bigl\|e^{t\widehat L_*(\xi,\eta)}\bigr\|_{\mathcal L(\C^4)}
\le C e^{-c_0t(\xi^2+k^2)},\qquad \xi^2+k^2\ll1,\quad t\ge0.
\end{equation}
For $0<\varrho\le\varrho_0$, each slow spatial eigenvalue $r$ satisfies $|r|\le C\varrho$ and
\begin{equation}\label{damping}
|\Re r|\ge c_0(\gamma+\varrho^2).
\end{equation}
\end{lemma}
\begin{proof}
\noindent\textit{(i) Low-frequency semigroup estimate, \eqref{endstate-semigroup}.}
We derive a matrix analogue of the parabolic-dispersive semigroup estimate of Guo--Song--Yang \cite[Lemma~3.4]{GSY}. In the frame moving with $Ve_1$,
\[
\left\{
\begin{aligned}
&\partial_t f_\rho+R\Div f_u=0,\\
&\partial_t f_u-R^{-1}\calL f_u+(c^2/R)\nabla f_\rho=0.
\end{aligned}
\right.
\]
For $\xi^2+k^2>0$, the Fourier transform gives a system for
$\bigl(\widehat f_\rho/R,i(\xi,\eta)\cdot\widehat f_u/\sqrt{\xi^2+k^2}\bigr)$ with coefficient matrix
\[
A_*(\xi,\eta)=
\begin{pmatrix}
0&-\sqrt{\xi^2+k^2}\\
c^2\sqrt{\xi^2+k^2}&-(\nu/R)(\xi^2+k^2)
\end{pmatrix},
\]
whose eigenvalues are
\[
\lambda_\pm=-\frac\nu{2R}(\xi^2+k^2)
\pm ic\sqrt{\xi^2+k^2}\sqrt{1-\frac{\nu^2}{4R^2c^2}(\xi^2+k^2)}.
\]
Under the scaling $(\nu\sqrt{\xi^2+k^2}/(Rc),Rc^2t/\nu)$ the exponents $t\lambda_\pm$ agree with those in \cite[Eq.~(1.15)]{GSY}. The symbol $h$ in \cite[Eq.~(3.3)]{GSY} is $-2$ times the corresponding eigenvalue, so the time variable in $e^{-th}$ is $Rc^2t/(2\nu)$. To obtain the analogue of \cite[Eq.~(3.7)]{GSY}, we use $0<\xi^2+k^2\ll1$ and
\[
|\lambda_+-\lambda_-|\ge c\sqrt{\xi^2+k^2},\qquad
\|A_*-\lambda_\mp I\|_{\mathcal L(\C^2)}\le C\sqrt{\xi^2+k^2}.
\]
The spectral projectors are therefore uniformly bounded, and
\[
e^{tA_*}=\sum_\pm e^{t\lambda_\pm}
\frac{A_*-\lambda_\mp I}{\lambda_\pm-\lambda_\mp},
\qquad
\|e^{tA_*}\|_{\mathcal L(\C^2)}\le Ce^{-c_0t(\xi^2+k^2)}.
\]
The divergence-free component of the velocity has multiplier $e^{-(\mu/R)t(\xi^2+k^2)}$. Restoring $f_\rho$ and the phase $e^{-iV\xi t}$ gives \eqref{endstate-semigroup}, which extends to zero frequency by continuity.

\par\smallskip
\noindent\textit{(ii) Slow spatial eigenvalues, \eqref{damping}.}
For a slow acoustic root, \eqref{disp} and $V^2\ne c^2$ give
\[
|V^2-c^2|\,|r|^2
\le C\bigl(|s||r|+|s|^2+k^2+(|s|+|r|)(|r|^2+k^2)\bigr).
\]
For $|s|+|r|+k\ll1$, Young's inequality gives $|r|^2\le C(|s|^2+k^2)=C\varrho^2$. For the vorticity modes,
\[
s+Vr-\frac\mu R(r^2-k^2)=0,
\qquad |V|\,|r|\le |s|+\frac\mu R(|r|^2+k^2),
\]
so $|r|\le C\varrho$ by absorption.
Since $-ir=\Im r-i\Re r$ and the symbol is polynomial in the normal frequency,
\[
\bigl\|\widehat L_*(-ir,\eta)-\widehat L_*(\Im r,\eta)\bigr\|_{\mathcal L(\C^4)}
\le C|\Re r|
\]
when $|r|+k$ is small.
Duhamel's formula and \eqref{endstate-semigroup} give
\begin{align*}
\bigl\|e^{t\widehat L_*(-ir,\eta)}\bigr\|_{\mathcal L(\C^4)}
&\le Ce^{-c_0t((\Im r)^2+k^2)}\\
&\quad+C|\Re r|\int_0^t e^{-c_0(t-\sigma)((\Im r)^2+k^2)}
\bigl\|e^{\sigma\widehat L_*(-ir,\eta)}\bigr\|_{\mathcal L(\C^4)}\,d\sigma.
\end{align*}
Gronwall's inequality with weight $e^{c_0t((\Im r)^2+k^2)}$ yields
\begin{equation}\label{complex-semigroup}
\bigl\|e^{t\widehat L_*(-ir,\eta)}\bigr\|_{\mathcal L(\C^4)}
\le C\exp\!\left\{\bigl(-c_0((\Im r)^2+k^2)+C|\Re r|\bigr)t\right\}.
\end{equation}
By \eqref{disp},
\[
\det\bigl(sI-\widehat L_*(-ir,\eta)\bigr)
=\left(s+Vr-\frac\mu R(r^2-k^2)\right)^2P(s,r,k).
\]
For each slow root $r$, \eqref{complex-semigroup} gives
\[
e^{\gamma t}\le\bigl\|e^{t\widehat L_*(-ir,\eta)}\bigr\|
\le Ce^{(-c_0((\Im r)^2+k^2)+C|\Re r|)t},\qquad t\ge0.
\]
Letting $t\to\infty$ gives $\gamma+c_0((\Im r)^2+k^2)\le C|\Re r|$. Also $\widehat L_*(0,0)=0$, so
\[
|s|\le\bigl\|\widehat L_*(-ir,\eta)\bigr\|_{\mathcal L(\C^4)}
\le C\bigl(|r|+k+(|r|+k)^2\bigr)\le C(|r|+k).
\]
Since $\varrho^2=|s|^2+k^2$ and $|\Re r|\ll1$,
\[
\gamma+\varrho^2\le C(\gamma+|r|^2+k^2)\le C|\Re r|,
\]
proving \eqref{damping}. In the outward normal coordinate $x=|z|$, every unstable slow root satisfies
\begin{equation}\label{kernel-l2}
\|e^{-rx}\|_{L^2(0,\infty)}^2
=\int_0^\infty e^{-2x\Re r}\,dx
=\frac1{2\Re r}\le\frac C{\gamma+\varrho^2}.
\end{equation}
\end{proof}

\Needspace{10\baselineskip}
\begin{lemma}\label{source-loss}
Suppose $0<\varrho\le\varrho_0\le1$, $|r|+k\le C\varrho$ and
$\Re r\ge c(\gamma+\varrho^2)$.
Let $B(x)=B_\infty+B_{\rm loc}(x)$ be a matrix satisfying
\[
|B_\infty|\le C,\qquad |\partial_x^jB_{\rm loc}(x)|\le Ce^{-\theta x},
\quad 0\le j\le1.
\]
For $\mathcal F\in H^1(0,\infty)$ and $Q\in L^2(0,\infty)$, the Laplace transform $\mathcal L_rg=\int_0^\infty e^{-rx}g(x)\,dx$ satisfies
\begin{equation}\label{source}
 \Bigl|\mathcal L_r\Bigl(B\mathcal F_1'+i\sum_{a=2}^3\eta_aB\mathcal F_a\Bigr)\Bigr|+|s|\,|\mathcal L_r(BQ)|
 \le C\bigl(\norm{\mathcal F}_{H^1(0,\infty)}+\norm Q_{L^2(0,\infty)}\bigr).
\end{equation}
The estimate is uniform in $\gamma$ and $\varrho$. The two terms may involve different matrices satisfying the same bounds.
\end{lemma}
\begin{proof}
By the Cauchy--Schwarz inequality and \eqref{kernel-l2},
\begin{equation}\label{kernel-cs}
\begin{aligned}
|\mathcal L_rg|&\le(2\Re r)^{-1/2}\|g\|_{L^2(0,\infty)}\le C\varrho^{-1}\|g\|_{L^2(0,\infty)},\\
|\mathcal L_r((\partial_x^jB_{\rm loc})g)|
&\le C\|e^{-\theta x}\|_{L^2(0,\infty)}\|g\|_{L^2(0,\infty)}\le C\|g\|_{L^2(0,\infty)},\qquad 0\le j\le1.
\end{aligned}
\end{equation}
Integration by parts gives
\begin{equation}\label{source-parts}
 \mathcal L_r(B\mathcal F_1')=-B(0)\mathcal F_1(0)+\mathcal L_r\bigl((rB-B')\mathcal F_1\bigr).
\end{equation}
Since $|s|\le\varrho$, we have
\begin{equation}\label{gain-ratios}
 \frac{|r|+k+|s|}{\sqrt{\Re r}}\le\frac{C\varrho}{\sqrt{\gamma+\varrho^2}}\le C.
\end{equation}
We use $B'=B_{\rm loc}'$ and $|\mathcal F_1(0)|^2\le2\|\mathcal F_1\|_2\|\mathcal F_1'\|_2$ in \eqref{source-parts}. Then \eqref{kernel-cs} and \eqref{gain-ratios} give \eqref{source}.
\end{proof}

\subsection{Modified transmission conditions}\label{sec:transmission}
We apply the block decomposition of \cite[Eq.~(3.182)]{GMWZ} to $(s-L_\eta)f=g$.

\Needspace{12\baselineskip}
\begin{lemma}\label{normal-reduction}
Let $0<\varrho\le\varrho_0$. The resolvent equation is equivalent to the first-order system
$\mathsf U_z=\mathsf G\mathsf U+\mathsf Jg$, with $\mathsf U=(\phi,v,\partial_zv)\in\C^7$ and
\begin{equation}\label{J}
\mathsf Jg=\begin{pmatrix}
g_\rho/\sigma_*\\0_{\C^3}\\(c^2g_\rho/V-Rg_{u,1})/\nu\\-Rg_{u,\perp}/\mu
\end{pmatrix}.
\end{equation}
The matrix $\mathsf J$ is independent of $\zeta$.
On each half-line an invertible matrix $C_\pm$, with $C_\pm$ and $C_\pm^{-1}$ uniformly bounded, reduces the system to the block diagonal form
\begin{gather*}
\mathsf U=C_\pm W,\qquad W_z=G_\pm W+\mathcal J_\pm g,
\qquad G_\pm=\diag(H_\pm,P_\pm),\\
H_\pm=O(\varrho),\qquad
\operatorname{dist}(\operatorname{spec}P_\pm,i\R)\ge c_\delta>0.
\end{gather*}
In coordinates $(\phi,v)$ on the slow subspace, $H_\pm$ agrees to first order with the inviscid normal matrix at the corresponding end state, with remainder $O(\varrho^2)$ uniformly in direction.
The transformed source matrices satisfy
\begin{equation}\label{Jloc}
\begin{gathered}
\mathcal J_\pm=\mathcal J_{\pm,\infty}(\zeta)+\mathcal J_{\pm,\mathrm{loc}}(z,\zeta),\\
|\partial_z^j\mathcal J_{\pm,\mathrm{loc}}|\le Ce^{-\theta|z|},\qquad j=0,1,2.
\end{gathered}
\end{equation}
\end{lemma}
\begin{proof}
\noindent\textit{(i) The source matrix, \eqref{J}.}
For $f=(R\phi,v)$, the linearization of \eqref{NS} and \eqref{profile} give
\begin{equation}\label{firstorder}
\left\{
\begin{aligned}
&\phi_z=-s\phi/V-R'v_1/(RV)-i\eta\cdot v_\perp/V-\partial_zv_1/V+g_\rho/(RV),\\[2pt]
&\partial_z^2v_1=\frac R\nu\Bigl[\left(s+V'+\frac{\mu k^2}R\right)v_1+V\partial_zv_1+c^2\phi_z\\
&\hspace{18mm}-\frac{\mu+\lambda}R i\eta\cdot \partial_zv_\perp+\frac{(\Gamma-1)c^2R'+\nu V''}{R}\phi-g_{u,1}\Bigr],\\[2pt]
&\partial_z^2v_\perp=\frac R\mu\Bigl[sv_\perp+V\partial_zv_\perp+ic^2\eta\phi+\frac\mu R k^2v_\perp\\
&\hspace{18mm}-\frac{\mu+\lambda}R i\eta \partial_zv_1+\frac{\mu+\lambda}R\eta\eta^Tv_\perp-g_{u,\perp}\Bigr].
\end{aligned}
\right.
\end{equation}
Eliminating $\phi_z$ from \eqref{firstorder}, we find that the source term in the equation for $\partial_z^2v_1$ is
$\frac R\nu(c^2g_\rho/(RV)-g_{u,1})=(c^2g_\rho/V-Rg_{u,1})/\nu$. Since $RV=\sigma_*$, this proves \eqref{J}.
\par\smallskip
\noindent\textit{(ii) Reduction to block diagonal form, \eqref{Jloc}.}
By \eqref{profilebounds}, $|\partial_z^j(\mathsf J-\mathsf J(\pm\infty))|\le Ce^{-\theta|z|}$ for $0\le j\le2$ on the corresponding half-line.
At $\zeta=0$ the homogeneous equations at the end states are
\[
\left\{
\begin{aligned}
&\phi_z=-\partial_zv_1/V,\\
&\partial_z^2v_1=\frac{R(V^2-c^2)}{\nu V}\partial_zv_1,\\
&\partial_z^2v_\perp=\frac{RV}{\mu}\partial_zv_\perp.
\end{aligned}
\right.
\]
By \eqref{lax},
\[
\frac{R(V^2-c^2)}{\nu V}\ne0,\qquad
\frac{RV}{\mu}>0,\qquad
\ker\mathsf G(\pm\infty,0)=\{(\phi,v,0): (\phi,v)\in\C^4\}.
\]
Thus zero is a semisimple eigenvalue of multiplicity four and the remaining eigenvalues lie off $i\R$.

We check the structural assumptions of \cite[Sections~2.2--2.3]{GMWZ} on a relatively compact neighborhood of the profile and end states in $(0,\infty)\times\R^3$. Smoothness of the fluxes, the block triangular form of $A_0$ with $\det A_0=R^3$ and the fact that viscosity acts only on $u$ give \textup{(H0)}--\textup{(H1)}.
For \textup{(H2)}, the parabolic symbol after multiplication by $A_0^{-1}$ is
\[
R^{-1}\bigl(\mu|\xi|^2I+(\mu+\lambda)\xi\xi^T\bigr),
\qquad\text{with eigenvalues }\quad
\mu|\xi|^2/R,\ \mu|\xi|^2/R,\ \nu|\xi|^2/R.
\]
For \textup{(H3)}--\textup{(H4)} at nearby constant states $(R,u)$, the $(1,1)$ block of the inviscid symbol is $u\cdot\xi$ and the inviscid eigenvalues for $\xi\ne0$ are $u\cdot\xi\pm c|\xi|$ and $u\cdot\xi$ (double).
In $(\phi,v)$ the common symmetrizer $\diag(c^2,I_3)$ gives semisimplicity. For any inviscid eigenvector in the kernel of the viscous symbol,
\[
\bigl(\mu|\xi|^2I+(\mu+\lambda)\xi\xi^T\bigr)v=0
\quad\Longrightarrow\quad v=0
\quad\Longrightarrow\quad c^2\xi\phi=0
\quad\Longrightarrow\quad\phi=0.
\]
This is the genuine coupling condition of Kawashima. By \cite[Remark~2.7(2)]{GMWZ} it yields \textup{(H5)}, namely $\Re s\le-\theta|\xi|^2/(1+|\xi|^2)$, which also follows from \eqref{constant-symbol} with $V\xi_1$ replaced by $u\cdot\xi$.

By \eqref{lax}, $V_->c_-$ and $0<V_+<c_+$, so both end states are noncharacteristic with $4+1=5$ incoming characteristics. For \textup{(H6)}, restrict to a compact neighborhood in the smooth manifold of Lax shocks \cite[Proposition~2.15(i)]{GMWZ}.

For \textup{(H7)}, substitute $\rho=\sigma_*/u_1$ in the integrated stationary system,
\[
\left\{
\begin{aligned}
&\nu u_1'=\sigma_*(u_1-V_-)+p(\sigma_*/u_1)-p(R_-),\\
&\mu u_\perp'=\sigma_* u_\perp.
\end{aligned}
\right.
\]
The eigenvalues of the linearized profile equation at the end states are
\[
\frac{R_\pm(V_\pm^2-c_\pm^2)}{\nu V_\pm},
\qquad \frac{\sigma_*}{\mu},\qquad \frac{\sigma_*}{\mu}.
\]
By \eqref{lax} the unstable manifold at the upstream state and the stable manifold at the downstream state have dimensions $3$ and $1$. The former has full dimension, so the intersection along $(V,0,0)$ is transverse. By \cite[Proposition~2.15(ii)]{GMWZ} the profiles depend smoothly on the nearby end states, shock speed and normal direction. The normalization in Section~\ref{sec:results} fixes the translation since $V'(0)\ne0$. Finally $V(z)\ge V_+>0$ gives \textup{(H8)}. These properties persist for nearby shocks.

On each half-line, we compose the conjugation to the limiting constant coefficient system \cite[Lemma~3.37]{GMWZ} with the block reduction \cite[Proposition~3.43]{GMWZ}. This gives $C_\pm$ and $G_\pm=\diag(H_\pm,P_\pm)$ as in \cite[Eq.~(3.182)]{GMWZ}.

By the spectral gap, the spectral projector onto the slow subspace is smooth at zero. Thus $(\phi,v)$ remain coordinates on its range. There $H_\pm=O(\varrho)$, $v_z=O(\varrho)(\phi,v)$ and $v_{zz}=O(\varrho^2)(\phi,v)$. Since $k\le\varrho$, all viscous terms are $O(\varrho^2)(\phi,v)$. Thus
\[
 \begin{pmatrix} V&e_1^T\\ c^2 e_1&VI_3\end{pmatrix}H_\pm
 =-\begin{pmatrix}s&i(0,\eta)^T\\ i c^2(0,\eta)&sI_3\end{pmatrix}
 +O(\varrho^2),
\]
where $(0,\eta)$ is a column vector. The coefficient matrix on the left has determinant $V^2(V^2-c^2)\ne0$, so $H_\pm/\varrho$ agrees with the normalized inviscid matrix up to $O(\varrho)$. On the left half-line the change $x=-z$ reverses the sign of the coefficient matrix.
The conjugators and their inverses converge exponentially together with their first two derivatives. Hence $\mathcal J_\pm=C_\pm^{-1}\mathsf J$ satisfies \eqref{Jloc}.
\end{proof}

For $g=\widehat w_0+\widehat G$ and $\Psi=\mathcal C\bar U'=(R'/R,V'e_1)$, we use $\mathcal L_{\rm prim}=\mathcal C(s-L_\eta)\mathcal C^{-1}$ to write \eqref{resolvent} as
\[
\mathcal L_{\rm prim}\mathcal C\widehat w
=\widehat X\,\mathcal L_{\rm prim}\Psi+\mathcal Cg.
\]
We adapt the construction of the good unknown in \cite[Lemma~3.33 and Eqs.~(3.148)--(3.151)]{GMWZ}. At $\zeta=0$, $\mathcal L_{\rm prim}\Psi=0$ and $|\Psi|+|\partial_z\Psi|\le Ce^{-\theta|z|}$. Its traces lie in the subspaces associated with decaying fast modes, which vary smoothly by Lemma~\ref{normal-reduction}.

Extend each trace smoothly in this subspace. Since $d>0$, normalize the decaying solution to have normal velocity $(d+s+k^2)/\ell$ at the interface. Subtracting it from $\Psi$ gives
\[
\mathcal L_{\rm prim}\mathcal R_\pm=\mathcal L_{\rm prim}\Psi,\qquad
\ell(\mathcal R_\pm)_{v_1}(0)=-(s+k^2),\qquad \mathcal R_\pm|_{\zeta=0}=0.
\]
Write
\[
Z^\sharp=\mathcal C\widehat w-\widehat X\mathcal R_\pm,\qquad
\varphi=\varrho\widehat X.
\]
The fast modes and their first derivatives with respect to frequency decay exponentially. Taylor expansion in the radial variable gives $|\partial_z^j\mathcal R_\pm|\le C\varrho e^{-\theta|z|}$ for $j=0,1,2$. On each half-line $\mathcal L_{\rm prim}Z^\sharp=\mathcal Cg$. Set
\[
\mathsf U=(Z^\sharp_\phi,Z^\sharp_v,\partial_zZ^\sharp_v),\qquad
b=\varrho^{-1}[(\mathcal R,\partial_z\mathcal R_v)].
\]
Here $[\,\cdot\,]$ denotes the trace at $0^+$ minus that at $0^-$, with the same $\partial_z$ on both sides. Continuity of the original traces and \eqref{linear} yield
\begin{equation}\label{transmission}
\left\{
\begin{aligned}
&\mathsf U_+(0)-\mathsf U_-(0)=-\varphi b,\\
&\ell Z^{\sharp,+}_{v_1}(0)=0.
\end{aligned}
\right.
\end{equation}
Since $\chi=1$ for $\varrho\le\varrho_0$, the second equation of \eqref{linear} gives
\[
\ell Z^{\sharp,+}_{v_1}(0)
=\mathcal B\widehat w-\widehat X\ell(\mathcal R_+)_{v_1}(0)
=-(s+k^2)\widehat X+(s+k^2)\widehat X=0.
\]
For $z<0$, $x=-z$ reverses the signs of the coefficient matrix and the source term. We retain $\partial_z Z^\sharp_v$ in $\mathsf U$.

In the outward normal coordinate $x=|z|$, let $\Pi_{n,\pm},\Pi_{p,\pm}$ be the spectral projectors of $\pm G_\pm$ for $\Re r<0$ and $\Re r>0$, respectively \cite[after Eq.~(3.88)]{GMWZ}.
Since there are four unknowns and three parabolic variables, and $V>0$, \cite[Lemma~3.39]{GMWZ} gives $\operatorname{rank}\Pi_{n,-}=3$, $\operatorname{rank}\Pi_{n,+}=4$.
The spaces of traces of decaying solutions $C_\pm(0)\ran\Pi_{n,\pm}$ extend continuously to $\varrho=0$ in polar coordinates \cite[Eqs.~(A.7)--(A.10)]{GMWZ}. Choose orthonormal bases $E_\pm$ on each patch of a finite cover of the closed unit hemisphere. Only the traces of decaying fast modes enter the radial Taylor expansion.
By variation of constants in $z$ and decay at $\pm\infty$, the components of the traces in the unstable subspaces are
\[
g_\pm=-C_\pm(0)\int_0^{\pm\infty}
e^{-G_\pm z}\Pi_{p,\pm}\mathcal J_\pm(z)g(z)\,dz.
\]
Thus \eqref{transmission} becomes
\begin{equation}\label{matchmatrix}
\begin{gathered}
\mathsf U_\pm(0)=E_\pm\mathbf c_\pm+g_\pm,\qquad
M\begin{pmatrix}\mathbf c_-\\\mathbf c_+\\\varphi\end{pmatrix}
=\begin{pmatrix}g_--g_+\\-\ell g_+\end{pmatrix},\\
M=\begin{pmatrix}-E_-&E_+&b\\0&\ell E_+&0\end{pmatrix}.
\end{gathered}
\end{equation}
On a seven-dimensional vector, $\ell$ acts only on the normal velocity component.

\Needspace{12\baselineskip}
\begin{proposition}\label{transmission-estimates}
Assume that the shock strength is sufficiently small and $0<\varrho\le\varrho_0$.
Then the matrix $M$ in \eqref{matchmatrix} is invertible, with
\begin{equation}\label{matching-inverse}
\|M^{-1}\|_{\mathcal L(\C^8)}\le C.
\end{equation}
For every $(g_-,g_+)\in\C^7\times\C^7$, \eqref{matchmatrix} uniquely determines the traces $\mathsf U_\pm(0)$ and the scalar $\varphi$. The resulting linear map
\[
\mathcal T(g_-,g_+)=(\mathsf U_-(0),\mathsf U_+(0),\varphi)
\]
satisfies
\begin{equation}\label{ann}
\mathcal T(E_-\mathbf d,0)=0,\qquad \mathcal T(0,E_+\mathbf d)=0.
\end{equation}
Here and below, $\mathcal T_+g=\mathcal T(0,g)$.
The downstream inviscid acoustic roots coincide on the glancing set $\gamma=0$, $\tau^2=(c_+^2-V_+^2)k^2$. Near this set let $\Pi_{p,\rm ac}$ and $\Pi_{n,\rm ac}$ denote the spectral projectors onto the unstable and stable slow acoustic modes, respectively. Their sum $P_{\rm ac}$ is uniformly bounded and satisfies
\begin{equation}\label{cancel}
\mathcal T_+C_+(0)\Pi_{p,\rm ac}=\mathcal T_+C_+(0)P_{\rm ac}.
\end{equation}
The shifted solution of \eqref{resolvent} satisfies
\begin{equation}\label{interior-recovery}
\|e^{-a|z|}\widehat w\|_{L^2(\R)}+\varrho|\widehat X|
\le C\left(|\mathsf U_-(0)|+|\mathsf U_+(0)|+|\varphi|+\|\widehat w_0+\widehat G\|_{L^2(\R)}\right).
\end{equation}
\end{proposition}
\begin{proof}
\noindent\textit{(i) Uniform invertibility of the transmission matrix, \eqref{matching-inverse}.}
Write $R,V,c$ for the values at the downstream state and set $\beta=c^2-V^2>0$.
From \eqref{profile}, $[p]=-\sigma_*[V]$ and $[R]=-\sigma_*[V]/(V_+V_-)$. Thus
\[
\frac{[p]}{[R]}=V_+V_-,\qquad V^2<\frac{[p]}{[R]}<c^2.
\]
Indeed, $V_->V_+$ and $[p]/[R]<p'(R_+)$ by strict convexity and $R_-<R_+$.
Let $\Omega=\sqrt{s^2+\beta k^2}$, where the square root with positive real part in the open right half-plane is extended continuously to the boundary.
The downstream inviscid equations for the density and velocity perturbations $(a,v)$ are
\[
 V a_z+R\partial_z v_1=-sa-iR\eta\cdot v_\perp,\qquad
 Vv_z=-sv-\frac{c^2}{R}(a_z,i\eta a).
\]
Eliminating $a_z$ and $v_z$ and using $\Omega^2=s^2+\beta k^2$, we find
\[
 J(a,v)=sv_1-iV\eta\cdot v_\perp-c\Omega a/R,\qquad
 \partial_zJ(a,v)=\frac{Vs+c\Omega}{\beta}J(a,v).
\]
For $\gamma>0$, $\Re(Vs+c\Omega)>0$, so $J=0$ on decaying solutions even when the stable acoustic and vorticity roots coincide.

The upstream inviscid system has no decaying mode. For a front displacement of amplitude $\widehat X$, $[RV]=[RV^2+p]=0$ and the linearized Rankine--Hugoniot conditions give
\begin{equation}\label{RHexplicit}
Va+Rv_1=s[R]\widehat X,\qquad
(V^2+c^2)a+2RVv_1=0,\qquad RVv_\perp=i\eta[p]\widehat X.
\end{equation}
Solving \eqref{RHexplicit} for $(a,v_1,v_\perp)$ gives
\[
a=-\frac{2Vs[R]}\beta\widehat X,\qquad
v_1=\frac{(c^2+V^2)s[R]}{R\beta}\widehat X,\qquad
v_\perp=\frac{i\eta[p]}{RV}\widehat X.
\]
Substitution into $J$ gives $J(a,v)=[R]D\widehat X/(R\beta)$, where
\begin{equation}\label{Lop}
D=(c^2+V^2)s^2+2cVs\Omega+\beta\frac{[p]}{[R]}k^2.
\end{equation}
The stable subspace at the downstream state has dimension three and thus equals $\ker J$. This description extends to the glancing set since $\Re(s\overline\Omega)\ge0$ and $\Omega^2-s^2=\beta k^2$ give
\[
|s+\Omega|^2\sim |s|^2+|\Omega|^2\sim\varrho^2,\qquad
\|J\|^2=|s|^2+V^2k^2+c^2|\Omega|^2/R^2\sim\varrho^2.
\]
For $\widehat X=1$, the trace in \eqref{RHexplicit} satisfies
\[
 \operatorname{dist}((a,v),\ker J)=\frac{|J(a,v)|}{\|J\|}
 \sim\left|\frac D{s+\Omega}\right|.
\]
With an orthonormal basis of $\ker J$, the modulus of the Lopatinski determinant is this distance times $|-R\beta(RV)^2|$, the absolute value of the determinant of the coefficient matrix in \eqref{RHexplicit}.

By \eqref{Lop} and $\Omega^2-s^2=\beta k^2$,
\[
\begin{aligned}
 D&=(cs+V\Omega)^2+\left(\frac{[p]}{[R]}-V^2\right)\beta k^2\\
  &=(Vs+c\Omega)^2-\left(c^2-\frac{[p]}{[R]}\right)\beta k^2 .
\end{aligned}
\]
Since $([p]/[R]-V^2)+(c^2-[p]/[R])=\beta$ with both summands positive, the reverse triangle inequality yields
\[
\begin{aligned}
 2|D|&\ge |cs+V\Omega|^2+|Vs+c\Omega|^2-\beta^2 k^2\\
 &=(c^2+V^2)(|s|^2+|\Omega|^2)+4cV\Re(s\overline\Omega)-\beta^2 k^2\\
 &\ge 2V^2(|s|^2+|\Omega|^2).
\end{aligned}
\]
Here $\Re(s\overline\Omega)\ge0$ and $\beta k^2\le |s|^2+|\Omega|^2$. Thus for $\Re s\ge0$, $\varrho>0$,
\[
 \left|\frac{D}{s+\Omega}\right|
 \ge \frac{V^2}{\sqrt{2}}\bigl(|s|^2+|\Omega|^2\bigr)^{1/2}
 \ge V^2\sqrt{\frac{\beta}{2(1+\beta)}}\,\varrho .
\]
This proves the uniform Lopatinski condition for the fixed shock \cite[Section~A.1.1]{GMWZ}.

For a decaying solution $f=(f_\rho,v)$ of $L_0f=0$, integrate $A_0L_0f=0$ in $z$ to obtain
\[
 Vf_\rho+Rv_1=0,\qquad
 \nu v_1'=(V^2+c^2)f_\rho+2RVv_1,\qquad
 \mu v_\perp'=\sigma_* v_\perp .
\]
Eliminating $f_\rho$ from the second identity yields
\begin{equation}\label{zerokernel}
\left\{
\begin{aligned}
&f_\rho=-Rv_1/V,\\
&\nu v_1'=\frac{R(z)(V(z)^2-c(z)^2)}{V(z)}v_1,\\
&\mu v_\perp'=\sigma_* v_\perp.
\end{aligned}
\right.
\end{equation}
Along the profile, \eqref{profile} and $V'\ne0$ give
\[
\left(\frac{v_1}{V'}\right)'=0,\qquad
v_\perp(z)=e^{\sigma_* z/\mu}v_\perp(0).
\]
Since $\sigma_*>0$ and $R'=-RV'/V$, decay gives
\[
v_1=CV',\qquad v_\perp=0,\qquad f_\rho=CR',\qquad f=C\bar U'.
\]

The proof of Lemma~\ref{normal-reduction} verifies transversality and hypotheses \textup{(H0)}--\textup{(H2)} and \textup{(H4)}--\textup{(H8)} of \cite{GMWZ}. Together with the uniform Lopatinski condition proved after \eqref{Lop}, \cite[Theorem~A.2 and Proposition~2.23(ii)]{GMWZ} yield
\[
 |\det[-E_-,E_+]|\ge c_\delta\varrho,\qquad 0<\varrho\le\varrho_0.
\]
Here the Evans function vanishes to first order in $\varrho$. The change of variables on the traces, given by $\diag(R(0)^{-1},I_3,I_3)$, has singular values in $[\min(1,R(0)^{-1}),\max(1,R(0)^{-1})]$. Thus both transformed bases span volumes $\sim1$. Orthonormalization preserves the bound up to a constant.

Write the traces of $\Psi-\mathcal R_\pm$ (including $\partial_z$ of the velocity) as $E_\pm\mathbf d_\pm$. Then
\[
 E_+\mathbf d_+-E_-\mathbf d_-=-\varrho b,\qquad
 \ell E_+\mathbf d_+=d+s+k^2.
\]
In \eqref{matchmatrix}, $M(\mathbf d_-^T,\mathbf d_+^T,\varrho)^T=(0,d+s+k^2)^T$. Expanding the determinant along the resulting last column gives
\[
 \varrho\det M=(d+s+k^2)\det[-E_-,E_+].
\]
Thus $|\det M|\ge c_\delta d$ and $\|M^{-1}\|\le C\|M\|^7/|\det M|\le C$, proving \eqref{matching-inverse}. This application of \cite[Proposition~2.23(ii)]{GMWZ} requires no spectral hypothesis away from the origin.

Integrating $A_0(s-L_\eta)\mathcal C^{-1}(\Psi-\mathcal R_\pm)=0$ on both half-lines and using the jump $-\varrho b=-\varrho(b_\phi,b_v,b_{v_z})$ recovers the displacement terms of \eqref{RHexplicit},
\[
 F_1'(\bar U(0))(R(0)b_\phi,b_v)-(0,\diag(\nu,\mu,\mu)b_{v_z})
 =-\frac1\varrho\bigl(s[R],i(0,\eta)[p]\bigr)+O(\varrho).
\]
Indeed, $A_0\bar U'=(R',0)$ and $F_a'(\bar U)\bar U'=(0,(p(R))'e_a)$ for $a=2,3$. Since $\int_\R V''\,dz=0$ and $\|\mathcal R_\pm\|_{W^{1,1}(\R_\pm)}\le C\varrho$, the mixed viscous terms are $O(k\varrho)$ before division by $\varrho$.

By \eqref{matchmatrix} and \eqref{matching-inverse}, $|\mathbf c_-|+|\mathbf c_+|+|\varphi|\le C(|g_-|+|g_+|)$. Thus $E_\pm^*E_\pm=I$ gives
\begin{equation}\label{matching-bound}
 |\mathcal T(g_-,g_+)|\le C(|g_-|+|g_+|).
\end{equation}

\par\smallskip
\noindent\textit{(ii) Traces of stable modes, \eqref{ann}.}
By \eqref{matchmatrix},
\[
\begin{aligned}
(g_-,g_+)=(E_-\mathbf d,0)&:\quad(\mathbf c_-,\mathbf c_+,\varphi)=(-\mathbf d,0,0),\\
(g_-,g_+)=(0,E_+\mathbf d)&:\quad(\mathbf c_-,\mathbf c_+,\varphi)=(0,-\mathbf d,0).
\end{aligned}
\]
In both cases $\mathsf U_-(0)=\mathsf U_+(0)=0$, proving \eqref{ann}.
\par\smallskip
\noindent\textit{(iii) Cancellation near the glancing set, \eqref{cancel}.}
On the glancing set at the downstream state, $s^2+\beta k^2=0$, $k\ne0$. The double acoustic root $Vs/\beta$ differs from $-s/V$. By Lemma~\ref{normal-reduction}, near each normalized glancing frequency a fixed contour separates the acoustic pair of $H_+/\varrho$ from the remaining eigenvalues. The corresponding spectral projector $P_{\rm ac}$, zero on the fast block, satisfies $\|P_{\rm ac}\|\le C$.
On the slow block,
\[
\Pi_{p,\rm ac}+\Pi_{n,\rm ac}=P_{\rm ac},\qquad
C_+(0)\ran\Pi_{n,\rm ac}\subset\ran E_+.
\]
By \eqref{ann},
\[
\begin{aligned}
\mathcal T_+C_+(0)\Pi_{n,\rm ac}&=0,\\
\mathcal T_+C_+(0)\Pi_{p,\rm ac}
&=\mathcal T_+C_+(0)(P_{\rm ac}-\Pi_{n,\rm ac})
=\mathcal T_+C_+(0)P_{\rm ac}.
\end{aligned}
\]
Thus \eqref{cancel} holds with $\|\mathcal T_+C_+(0)P_{\rm ac}\|\le C$ by \eqref{matching-bound}. Let $r_p$ be the unstable slow acoustic eigenvalue. Since $e^{-G_+x}\Pi_{p,\rm ac}=e^{-r_px}\Pi_{p,\rm ac}$, the corresponding kernel for the traces and $\varphi$ is
\begin{equation}\label{kernel}
-e^{-r_px}\mathcal T_+C_+(0)P_{\rm ac}
\bigl(\mathcal J_{+,\infty}+\mathcal J_{+,\rm loc}(x)\bigr).
\end{equation}
By \eqref{matching-bound}, \eqref{cancel} and \eqref{Jloc},
\begin{gather*}
\|\mathcal T_+C_+(0)P_{\rm ac}\mathcal J_{+,\infty}\|_{\mathcal L(\C^4,\C^{15})}\le C,\\
\bigl\|\partial_x^j\bigl(\mathcal T_+C_+(0)P_{\rm ac}
\mathcal J_{+,\rm loc}(x)\bigr)\bigr\|_{\mathcal L(\C^4,\C^{15})}
\le Ce^{-\theta x},\qquad j=0,1,2.
\end{gather*}
Hence Lemma~\ref{source-loss} applies uniformly to \eqref{kernel}. We apply \eqref{cancel} before estimating $g_+$, so no derivative of a spectral projector occurs.

\par\smallskip
\noindent\textit{(iv) The exponentially weighted estimate, \eqref{interior-recovery}.}
We use the subscripts $s,f$ for the slow and fast blocks in Lemma~\ref{normal-reduction}. For $z\ge0$,
\[
W_s(z)=e^{H_+z}W_s(0)+\int_0^z e^{H_+(z-x)}\mathcal J_s(x)g(x)\,dx.
\]
For $\|H_+\|\le C\varrho_0<a/2$,
\[
e^{-az}|W_s(z)|\le Ce^{-az/2}|W_s(0)|
+C\int_0^z e^{-a(z-x)/2}e^{-ax}|g(x)|\,dx.
\]
Young's inequality therefore yields
\begin{align*}
\|e^{-az}W_s\|_{L^2(0,\infty)}
&\le C\|e^{-az/2}\|_{L^2(0,\infty)}|W_s(0)|\\
&\quad+C\|e^{-az/2}\|_{L^1(0,\infty)}\|e^{-az}g\|_{L^2(0,\infty)}\\
&\le C_a(|W_s(0)|+\|g\|_{L^2(0,\infty)}).
\end{align*}
For the stable and unstable spectral projectors $\Pi_{f,n},\Pi_{f,p}$ of $P_+$,
\begin{align*}
W_f(z)={}&e^{P_+z}\Pi_{f,n}W_f(0)
+\int_0^z e^{P_+(z-x)}\Pi_{f,n}\mathcal J_f(x)g(x)\,dx\\
&-\int_z^\infty e^{P_+(z-x)}\Pi_{f,p}\mathcal J_f(x)g(x)\,dx.
\end{align*}
The spectral gap gives $\|e^{P_+x}\Pi_{f,n}\|+\|e^{-P_+x}\Pi_{f,p}\|\le Ce^{-cx}$ for $x\ge0$. Applying Young's inequality on both half-lines, with $x=-z$ on the left, gives
\[
 \|e^{-a|z|}W\|_{L^2(\R_\pm)}\le C_a\bigl(|W(0^\pm)|+\|g\|_{L^2(\R_\pm)}\bigr).
\]
Since $\mathcal C\widehat w=Z^\sharp+\widehat X\mathcal R_\pm$ and $|\widehat X\mathcal R_\pm|\le C|\varphi|e^{-\theta|z|}$, the uniform bounds on the conjugators and their inverses give \eqref{interior-recovery}.
\end{proof}

\Needspace{10\baselineskip}
\begin{lemma}\label{incoming-kernels}
There exist $\theta\in(0,1)$ and $\varrho_0>0$ such that the following estimates hold in outward normal coordinates for $0<\varrho\le\varrho_0$.
If $\gamma\le\theta\varrho$, each unstable slow spatial eigenvalue satisfies
\begin{equation}\label{incoming-monotonicity}
\partial_\tau\Im r\ge c_0>0.
\end{equation}
Let $H_p$ be the restriction of the slow block to its unstable subspace.
For $\gamma\ge\theta\varrho$, the following bounds hold on $\C^4$ upstream and on $\C$ downstream.
\begin{equation}\label{incoming-block}
\norm{e^{-H_px}}_{\mathrm{op}}\le Ce^{-c\gamma x},\qquad
\norm{H_p}_{\mathrm{op}}\le C\varrho,\qquad x\ge0.
\end{equation}
\end{lemma}
\begin{proof}
\noindent\textit{(i) Monotonicity of the imaginary parts, \eqref{incoming-monotonicity}.}
At the downstream state, with $\beta$ as in \eqref{Lop}, we expand \eqref{disp} as
\begin{align*}
P(s,r,k)={}&-\frac{\nu V}{R}r^3
-\left(\beta+\frac\nu R s\right)r^2
+\left(2Vs+\frac{\nu V}{R}k^2\right)r\\
&+s^2+c^2k^2+\frac\nu R sk^2.
\end{align*}
The fast root at $s=k=0$ is simple. The analytic implicit function theorem and polynomial division give
\[
P(s,r,k)=-\frac{\nu V}{R}(r-r_f)
\bigl(r^2+q_1(s,k)r+q_0(s,k)\bigr),
\qquad r_f(0,0)=-\frac{R\beta}{\nu V}.
\]
The analytic coefficients satisfy
\[
q_0=\frac{s^2+c^2k^2+(\nu/R)sk^2}{(\nu V/R)r_f},
\qquad
q_1=\frac{q_0+(2R/\nu)s+k^2}{r_f}.
\]
Thus $r_f=-R\beta/(\nu V)+O(\varrho)$ gives
\[
q_1=-\frac{2V}{\beta}s+O(\varrho^2),\qquad
q_0=-\frac{s^2+c^2k^2}{\beta}+O(\varrho^3).
\]
The discriminant $\Delta=q_1^2-4q_0$ satisfies
\[
\Delta(s,k)=\frac{4c^2}{\beta^2}(s^2+\beta k^2)+O(\varrho^3).
\]
Since $k^{-2}\Delta(k\sigma,k)$ extends analytically to $4c^2\beta^{-2}(\sigma^2+\beta)$ at $k=0$ with simple zeros $\pm i\sqrt\beta$, the implicit function theorem yields analytic branches
\[
\Delta(s_\pm(k),k)=0,\qquad s_\pm(k)=\pm i\sqrt\beta\,k+O(k^2).
\]
For real $k$, the coefficients are real and even in $k$. Uniqueness of the branches gives
\[
s_-(k)=\overline{s_+(k)},\qquad s_+(-k)=s_-(k).
\]
Thus $s_\pm=m\pm i\omega$ where $m$ is even, $\omega$ is odd and both are real. Dividing by $(s-s_+)(s-s_-)$ leaves an analytic factor equal to $4c^2/\beta^2$ at zero. Taking its analytic square root gives
\[
\Delta(s,k)=4b_0(s,k)^2\bigl((s-m(k))^2+\omega(k)^2\bigr),
\qquad b_0(0,0)=c/\beta.
\]
Indeed, after the first division the quotient vanishes at $s=s_-(k)$ for $k\ne0$, hence also at $k=0$ by continuity.
The quadratic formula gives
\begin{equation}\label{rootrepr}
r_p=-\frac12 q_1(s,k)+b_0(s,k)\sqrt{(s-m(k))^2+\omega(k)^2}.
\end{equation}
Substitute $s=ks_1+k^2s_2+O(k^3)$, $r=kr_1+k^2r_2+O(k^3)$ into $P=P_r=0$. Equating coefficients of order $k$ in $P_r$ and of orders $k^2,k^3$ in $P$ gives
\begin{gather*}
r_1=\frac{Vs_1}{\beta},\qquad s_1^2=-\beta,\\
\frac{c^2s_1}{\beta^2}
\left(2\beta s_2+\frac{\nu c^2}{R}\right)=0
\quad\Longrightarrow\quad s_2=-\frac{\nu c^2}{2R\beta}.
\end{gather*}
The coefficient of $r_2$ vanishes since $Vs_1-\beta r_1=0$. Taylor expansion and parity yield
\begin{align}\label{rootcoeff}
-\tfrac12\partial_s q_1&=V/\beta+O(\varrho),& b_0&=c/\beta+O(\varrho),& (b_0)_s&=O(1),\nonumber\\
m(k)&=-\frac{\nu c^2}{2R\beta}k^2+O(k^4),&
\omega(k)&=\sqrt\beta\,k+O(k^3).
\end{align}
Here $m(k)<0$ for $0<|k|\ll1$. We choose the square root with positive real part for $\gamma>0$. At $s>0$, $k=0$, \eqref{rootrepr} gives $r_p>0$. Since $\Re s_\pm(k)=m(k)\le0$ and \eqref{damping} excludes $\Re r_p=0$, this is the unstable slow root throughout $\gamma>0$, $0<\varrho\le\varrho_0$.

For $Z=(s-m)/\sqrt{(s-m)^2+\omega^2}$, $\Re(s-m)>0$ and
\[
\Re\sqrt{(s-m)^2+\omega^2}\,
\Im\sqrt{(s-m)^2+\omega^2}
=\Re(s-m)\Im(s-m)
\]
give $\Re Z\ge0$. For $k>0$, \eqref{rootcoeff} yields
\[
|s-m\pm i\omega|\ge\gamma-m\gtrsim\gamma+k^2.
\]
Near the glancing set, $|s-m|\le Ck$ and $\max_\pm|s-m\pm i\omega|\ge|\omega|\gtrsim k$. Thus
\[
\left|\sqrt{(s-m)^2+\omega^2}\right|
=\left(|s-m+i\omega|\,|s-m-i\omega|\right)^{1/2}\gtrsim k^{3/2},
\qquad |Z|\le Ck^{-1/2}.
\]
Away from the glancing set, $|\Delta|\gtrsim\varrho^2$, so $Z=O(1)$. Since $k\sim\varrho$ near the glancing set,
\[
\varrho(1+|Z|)\le C\sqrt\varrho,
\qquad 0<\varrho\le\varrho_0\le1,
\]
uniformly as $\gamma\downarrow0$. Differentiating \eqref{rootrepr},
\[
\partial_s r_p
=-\tfrac12\partial_s q_1+(b_0)_s\sqrt{(s-m)^2+\omega^2}+b_0Z.
\]
Using \eqref{rootcoeff} and $|\sqrt{(s-m)^2+\omega^2}|\le C\varrho$ gives
\[
\Re\partial_s r_p
\ge\frac V\beta+\frac c\beta\Re Z-C\varrho(1+|Z|)
\ge\frac V\beta-C\sqrt\varrho.
\]
By the Cauchy--Riemann equations, for smaller $\varrho_0$,
\begin{equation}\label{mono}
\partial_\tau\Im r_p=\Re\partial_s r_p\ge V/(2\beta)>0.
\end{equation}

At the upstream state the inviscid acoustic roots in outward normal coordinates are
\[
\lambda_\pm=\frac{V_-s\pm c_-\sqrt{s^2-(V_-^2-c_-^2)k^2}}{V_-^2-c_-^2}.
\]
For $\gamma\ge0$ these coincide only at $s=\sqrt{V_-^2-c_-^2}\,k$, which lies outside the cone $\gamma\le\theta\varrho$ for small $\theta$. We continue the square root in $\gamma$ from $i\sqrt{\tau^2+(V_-^2-c_-^2)k^2}$ at $\gamma=0$, where
\[
\partial_\tau\Im\lambda_\pm
=\frac{V_-\pm c_-\tau/\sqrt{\tau^2+(V_-^2-c_-^2)k^2}}{V_-^2-c_-^2}
\ge(V_-+c_-)^{-1}.
\]
On this cone $|\lambda_+-\lambda_-|\gtrsim\varrho$. We apply the implicit function theorem to $\varrho^{-2}P(s,-r,k)$ in $(s,r,k)/\varrho$, keeping the scale fixed when differentiating. Then
\[
r=\lambda_\pm+O(\varrho^2),\qquad
\partial_s r=\partial_s\lambda_\pm+O(\varrho).
\]
Uniform derivative bounds for the normalized branches yield
\[
\partial_\tau\Im r
\ge\frac1{V_-+c_-}-C(\theta+\varrho)
\ge\frac1{2(V_-+c_-)}>0
\]
for small $\theta,\varrho_0$. The slow vorticity root solves
$s-V_-r-(\mu/R_-)(r^2-k^2)=0$, so
\[
r=\frac{s}{V_-}+O(\varrho^2),\qquad
\partial_\tau\Im r=\frac1{V_-}+O(\varrho)\ge\frac1{2V_-}>0.
\]

At either end state the inviscid acoustic and vorticity roots can coincide only if $s=\pm Vk$. We decrease $\theta$ to exclude both directions from $\gamma\le\theta\varrho$. On this cone the two groups of normalized roots remain separated. The associated spectral projectors are uniformly bounded for small $\varrho_0$. Near the glancing set of the downstream state, \eqref{cancel} avoids estimating the individual acoustic projectors.

On the same cone \eqref{firstorder} gives, for an upstream vorticity mode $e^{rx}$ with $x=-z$,
\[
\phi=0,\qquad -rv_1+i\eta\cdot v_\perp=0,\qquad \partial_z v=-rv.
\]
Since $(r,\eta)\ne0$, the eigenspace has dimension two. The vorticity factor has a simple slow root and occurs twice. Thus this eigenvalue is semisimple and the semigroup on its eigenspace is $e^{-rx}I$. Taking the minimum of the lower bounds proves \eqref{incoming-monotonicity}.

\par\smallskip
\noindent\textit{(ii) The unstable subspace of the slow block, \eqref{incoming-block}.}
For $\gamma/\varrho\ge\theta>0$, a purely imaginary inviscid spatial root would give a temporal eigenvalue with positive real part at real frequency, contradicting hyperbolicity. Compactness of this set of normalized frequencies gives a uniform gap from $i\R$. By Lemma~\ref{normal-reduction} the perturbation of the normalized matrix is $O(\varrho)$. The spectral projector onto the entire unstable subspace of the slow block thus remains bounded even at multiple roots, with
\[
\|H_p/\varrho\|_{\mathrm{op}}\le C,\qquad
\min\Re\operatorname{spec}(H_p/\varrho)\ge c_\theta>0.
\]
The Schur decomposition in dimension at most four and successive integration yield
\[
\|e^{-H_px}\|_{\mathrm{op}}
\le C_\theta\bigl(1+\varrho x+(\varrho x)^2+(\varrho x)^3\bigr)e^{-c_\theta\varrho x}
\le C_\theta e^{-(c_\theta/2)\varrho x}
\le C_\theta e^{-(c_\theta/2)\gamma x}.
\]
This proves \eqref{incoming-block}. At the downstream state this subspace is one-dimensional, so $\|\Pi_{p,\rm ac}\|\le C$ and $\Re r_p\ge c\gamma$ on this cone.
\end{proof}

\subsection{Low-frequency resolvent estimates}\label{sec:low}
For $\gamma>0$ we use \eqref{resolvent} and \eqref{matchmatrix}. For $H^2$ data, Proposition~\ref{observation} justifies Laplace inversion of $e^{-a|z|}\widehat w$, $s\widehat X$ and $i\eta\widehat X$.

Set $x=|z|$ and include the sign of the source on the left half-line in $B$. To use \eqref{cancel}, we apply $\mathcal T$ to $(g_-,g_+)$ before taking norms. By Lemma~\ref{normal-reduction}, Proposition~\ref{transmission-estimates} and Lemma~\ref{incoming-kernels}, the slow part of $(\mathsf U_-(0),\mathsf U_+(0),\varphi)$ is a finite sum of terms
\[
\begin{aligned}
&A(\zeta)\int_0^\infty e^{-r(\zeta)x} B(x,\zeta)g(x)\,dx
&&\text{if }\gamma\le\theta\varrho,\\
&A(\zeta)\int_0^\infty e^{-H_p(\zeta)x} B(x,\zeta)g(x)\,dx
&&\text{if }\gamma\ge\theta\varrho.
\end{aligned}
\]
Here $g(x)=(\widehat w_0+\widehat G)(\pm x)$ for $z=\pm x$, $x\ge0$. By \eqref{Jloc} and \eqref{matching-bound}, $\|A\|\le C$ and $B=B_\infty+B_{\rm loc}$ satisfies the bounds in Lemma~\ref{source-loss}. On the first cone we use the spectral projectors for separated modes and \eqref{kernel} near the glancing set. On the second we use the spectral projector onto the entire unstable subspace of the slow block. Compactness of the normalized frequency sets gives uniform bounds. Lemma~\ref{normal-reduction} bounds the kernels of the fast modes by $Ce^{-cx}$.

\Needspace{12\baselineskip}
\begin{lemma}\label{resolvent-loss}
Suppose $0<\varrho\le\varrho_0$ and replace $\widehat w_0+\widehat G$ in \eqref{resolvent} by
\[
 g=A_0^{-1}\Bigl(\partial_z\widehat{\mathcal F}_1+i\sum_{a=2}^3\eta_a\widehat{\mathcal F}_a-(0,s\widehat Q)\Bigr).
\]
Then
\begin{equation}\label{shock-div-source}
 \norm{e^{-a|z|}\widehat w}_{L^2(\R)}+\varrho|\widehat X|
 \le C\left(\norm{\widehat{\mathcal F}}_{H^1(\R)}+\norm{\widehat Q}_{L^2(\R)}\right).
\end{equation}
\end{lemma}
\begin{proof}
By \eqref{profilebounds}, $BA_0^{-1}$ satisfies the same bounds as $B$. We absorb $A_0^{-1}$ into $B$. For $\gamma\le\theta\varrho$, Lemma~\ref{endstate-bounds} gives $|r|+k\le C\varrho$, $\Re r\ge c(\gamma+\varrho^2)$, so \eqref{source} applies with $\partial_z=\pm\partial_x$.

For $\gamma\ge\theta\varrho$, \eqref{incoming-block} gives
\[
 (\|H_p\|_{\mathrm{op}}+k+|s|)\left(\int_0^\infty
 \|e^{-H_px}\|_{\mathrm{op}}^2\,dx\right)^{1/2}
 \le C\varrho\gamma^{-1/2}\le C_\theta\sqrt{\varrho}.
\]
We use $(e^{-H_px}B)'=e^{-H_px}(B'-H_pB)$ in \eqref{source-parts}, with $|B'|\le Ce^{-\theta x}$ and $|\widehat{\mathcal F}_1(0)|\le C\|\widehat{\mathcal F}_1\|_{H^1}$.
The contribution of the fast modes is $O(\|g\|_2)$, where $\|g\|_2\le C(\|\widehat{\mathcal F}\|_{H^1}+\|\widehat Q\|_2)$. Summation yields
\begin{equation}\label{source-boundary}
 |\mathsf U_-(0)|+|\mathsf U_+(0)|+\varrho|\widehat X|
 \le C\bigl(\|\widehat{\mathcal F}\|_{H^1(\R)}+\|\widehat Q\|_{L^2(\R)}\bigr).
\end{equation}
Now \eqref{source-boundary} and \eqref{interior-recovery} imply \eqref{shock-div-source}.
\end{proof}

\begin{lemma}\label{initial-low}
Let $w_0\in L^2(\R^3)$ and $G=0$. Then the solution of the resolvent problem \eqref{resolvent} satisfies
\begin{equation}\label{LF-initial}
\sup_{\gamma>0}\int_{\varrho\le\varrho_0}
\left(\norm{e^{-a|z|}\widehat w}_{L^2(\R)}^2+\varrho^2|\widehat X|^2\right)d\tau d\eta
\le C\norm{w_0}_{L^2(\R^3)}^2.
\end{equation}
\end{lemma}
\begin{proof}
Fix $\gamma>0,\eta$ with $\gamma^2+k^2\le\varrho_0^2$. Here $g=\widehat w_0(\cdot,\eta)$ is independent of $\tau$.

For $\gamma\le\theta\varrho$ the scalar exponential commutes with $B_\infty$. Hence
\[
\begin{aligned}
&\left|A(\zeta)B_\infty(\zeta)
\int_0^\infty e^{-r(\zeta)x}\widehat w_0(x,\eta)\,dx\right|^2\\
&\qquad\le C\sum_{j=1}^4
\left|\int_0^\infty e^{-r(\zeta)x}\widehat w_{0,j}(x,\eta)\,dx\right|^2.
\end{aligned}
\]
The set $\{\tau:\varrho\le\varrho_0,\ \gamma\le\theta\varrho\}$ is a union of at most two intervals. On each interval the branches are analytic by the separation of the upstream acoustic roots (Lemma~\ref{incoming-kernels}), the scalar vorticity equation and \eqref{rootrepr} for $\gamma>0$. By \eqref{damping} and \eqref{incoming-monotonicity}, Lemma~\ref{hardy} gives
\[
\int_{\{\tau:\,\varrho\le\varrho_0,\,\gamma\le\theta\varrho\}}
\left|\int_0^\infty e^{-r(\zeta)x}\widehat w_{0,j}(x,\eta)\,dx\right|^2d\tau
\le Cc_0^{-1}\|\widehat w_{0,j}(\cdot,\eta)\|_{L^2(0,\infty)}^2.
\]
By nonnegativity the same bound holds on each coordinate patch. For $B_{\rm loc}$, Cauchy--Schwarz gives
\[
\left|\int_0^\infty e^{-r x}B_{\rm loc}(x,\zeta)
\widehat w_0(x,\eta)\,dx\right|
\le C\|e^{-cx}\|_{L^2(0,\infty)}\|\widehat w_0(\cdot,\eta)\|_{L^2(0,\infty)}.
\]
The same estimate holds for fast modes on both cones and $|\tau|\le\varrho_0$.

For $\gamma\ge\theta\varrho$, \eqref{incoming-block} gives
\[
\begin{aligned}
&\left|A(\zeta)\int_0^\infty e^{-H_px}
\bigl(B_\infty+B_{\rm loc}(x,\zeta)\bigr)
\widehat w_0(x,\eta)\,dx\right|^2\\
&\qquad\le C\int_0^\infty e^{-2c\gamma x}\,dx\,
\|\widehat w_0(\cdot,\eta)\|_{L^2(0,\infty)}^2
\le C\gamma^{-1}\|\widehat w_0(\cdot,\eta)\|_{L^2(0,\infty)}^2.
\end{aligned}
\]
Since $\tau^2+k^2\le(\theta^{-2}-1)\gamma^2$,
\[
\int_{\{\tau:\,\gamma\ge\theta\varrho\}}
\gamma^{-1}\|\widehat w_0(\cdot,\eta)\|_{L^2(0,\infty)}^2\,d\tau
\le2\sqrt{\theta^{-2}-1}\,\|\widehat w_0(\cdot,\eta)\|_{L^2(0,\infty)}^2.
\]
Summing over the modes on both half-lines gives
\[
\int_{\{\tau:\varrho\le\varrho_0\}}
\bigl(|\mathsf U_-(0)|^2+|\mathsf U_+(0)|^2+\varrho^2|\widehat X|^2\bigr)\,d\tau
\le C\|\widehat w_0(\cdot,\eta)\|_{L^2(\R)}^2.
\]
By \eqref{interior-recovery} and $|\{\tau:\varrho\le\varrho_0\}|\le2\varrho_0$,
\[
\int_{\{\tau:\varrho\le\varrho_0\}}
\left(\|e^{-a|z|}\widehat w\|_{L^2(\R)}^2+\varrho^2|\widehat X|^2\right)\,d\tau
\le C\|\widehat w_0(\cdot,\eta)\|_{L^2(\R)}^2.
\]
Integration in $\eta$ and Plancherel's theorem give \eqref{LF-initial} with $C$ independent of $\gamma>0$.
\end{proof}

\begin{proposition}\label{low-frequency}
Let $w_0\in L^2(\R^3)$, $\mathcal F\in L^2(0,T;H^1)$ and $Q\in H^1(0,T;L^2)$. Extend the source $G$ in \eqref{linear} by zero outside $[0,T]$, and let $\widehat{\mathcal F},\widehat Q$ denote the Fourier--Laplace transforms over $[0,T]$. The solution of \eqref{resolvent} satisfies
\begin{align}\label{LF}
 &\int_{\varrho\le\varrho_0}\left(\norm{e^{-a|z|}\widehat w}_{L^2(\R)}^2+
 \varrho^2|\widehat X|^2\right)d\tau d\eta\nonumber\\
 &\quad\le C\left(\norm{w_0}_2^2+\norm{Q(0)}_2^2+\norm{Q(T)}_2^2\right)
 +C\int_{\varrho\le\varrho_0}\left(\norm{\widehat{\mathcal F}}_{H^1(\R)}^2+
 \norm{\widehat Q}_{L^2(\R)}^2\right)d\tau d\eta ,
\end{align}
uniformly in $T>0$ and $\gamma>0$.
\end{proposition}
\begin{proof}
Integration by parts on $[0,T]$ and $A_0^{-1}(0,Q)=(0,Q/R)$ give
\begin{align*}
 \widehat G={}& A_0^{-1}\Bigl(\partial_z\widehat{\mathcal F}_1+i\sum_{a=2}^3\eta_a\widehat{\mathcal F}_a-(0,s\widehat Q)\Bigr)\\
 &+\bigl(0,\mathcal F_y Q(0)/R\bigr)-e^{-sT}\bigl(0,\mathcal F_y Q(T)/R\bigr).
\end{align*}
For the first line we square \eqref{shock-div-source} and integrate in $(\tau,\eta)$. By linearity and $|e^{-sT}|=e^{-\gamma T}\le1$, \eqref{LF-initial} applies separately to $w_0$, $(0,Q(0)/R)$ and $(0,Q(T)/R)$ after factoring out the scalar exponential in the last term. This proves \eqref{LF}.
\end{proof}

\subsection{Spectral stability and high-frequency resolvent estimates}\label{sec:high}
At either end state, \eqref{disp} with $r=i\xi_1$ and the two vorticity modes give
\begin{equation}\label{constant-symbol}
\left(s+iV\xi_1+\frac\mu R|\xi|^2\right)^2
\left((s+iV\xi_1)^2+\frac\nu R|\xi|^2(s+iV\xi_1)+c^2|\xi|^2\right)=0,
\end{equation}
where $\xi=(\xi_1,\eta)$.
The acoustic roots satisfy
\[
s+iV\xi_1=-\frac{\nu}{2R}|\xi|^2
\pm\sqrt{\frac{\nu^2}{4R^2}|\xi|^4-c^2|\xi|^2}.
\]
For a negative discriminant, $\Re s=-\nu|\xi|^2/(2R)$. Otherwise, for $\xi\ne0$,
\[
\frac\nu{2R}|\xi|^2-
\sqrt{\frac{\nu^2}{4R^2}|\xi|^4-c^2|\xi|^2}
=\frac{c^2|\xi|^2}{\frac\nu{2R}|\xi|^2+
\sqrt{\frac{\nu^2}{4R^2}|\xi|^4-c^2|\xi|^2}}
\ge\frac{Rc^2}{\nu}.
\]
Thus all roots of \eqref{constant-symbol} satisfy
\[
\Re s\le-\min\left\{\frac\mu R,\frac{\nu}{2R},\frac{Rc^2}{\nu}\right\}
\frac{|\xi|^2}{1+|\xi|^2}.
\]
A purely imaginary spatial root with $\Re s\ge0$ would force $\xi=0$, hence $(s,\eta)=(0,0)$.

\begin{lemma}\label{spectral}
Assume that the shock strength is sufficiently small.
If $\eta\in\R^2$, $\Re s\ge0$ and $(s,\eta)\ne(0,0)$, the only solution of $(s-L_\eta)f=0$ decaying at both ends is $f=0$.
At $(s,\eta)=(0,0)$, every such solution is a multiple of $\bar U'$.
\end{lemma}
\begin{proof}
We adapt the $\dot H^{-1}$ energy estimate of Huang--Xu \cite[Lemmas~2.2, 2.3 and Proposition~3.1]{HX} to the eigenvalue problem at fixed transverse frequency $\eta$.

Set $R_*=(R_-+R_+)/2$, $c_*^2=p'(R_*)$. In the Galilean frame of \cite[Eq.~(1.3)]{HX},
\[
\bar u=V-V(0),\qquad \bar u_-+\bar u_+=0,\qquad
\sigma=-V(0),\qquad \bar u-\sigma=V .
\]
This choice of $\sigma$ applies only in this proof and leaves $z,f,s,\eta$ unchanged.
Taylor expansion at $R_*$ in \eqref{profile} and $(RV)'=0$ give
\begin{equation}\label{spnear}
|R-R_*|+|\bar u|+|V-c_*|\le C\delta,\qquad
R'/\bar u'=-R/V.
\end{equation}
The constants are uniform for end-state densities in the prescribed compact interval.

Following \cite[Eq.~(2.4)]{HX}, we introduce the effective momentum $n$ by
\[
 g_*=(f_\rho,n),\qquad n=Rv+\bar u f_\rho e_1+d_*\nabla f_\rho,\qquad d_*=\frac{\nu}{2R_*}.
\]
The Euler flux Jacobians in the original and moving frames are, respectively,
\begin{equation}\label{spAj}
A_j=\begin{pmatrix}0&e_j^T\\
c^2e_j-\bar u^2\delta_{j1}e_1&\bar u(\delta_{j1}I+e_1e_j^T)\end{pmatrix},
\qquad \widetilde A_j=A_j-\sigma\delta_{j1}I.
\end{equation}
The linearized conservation laws read
\begin{align*}
 &\partial_t f_\rho-\sigma\partial_z f_\rho+\Div(Rv+\bar u f_\rho e_1)=0,\\
 &(\partial_t-\sigma\partial_z)(Rv+\bar u f_\rho e_1)+\nabla(c^2 f_\rho)
 +\partial_z\bigl(\bar u(Rv+\bar u f_\rho e_1)\bigr)+e_1\Div(R\bar u v)=\calL v .
\end{align*}
Adding $d_*$ times the gradient of the first equation to the second and substituting $Rv+\bar u f_\rho e_1=n-d_*\nabla f_\rho$ yields
\begin{equation}\label{spg}
(g_*)_t+\sum_j\partial_j(\widetilde A_jg_*)=\mathcal B_*g_*,
\end{equation}
where
\begin{equation}\label{spB}
\begin{gathered}
\mathcal B_*g_*=
\begin{pmatrix}d_*\Delta f_\rho\\
\calL\bigl((n-\bar u f_\rho e_1-d_*\nabla f_\rho)/R\bigr)
-d_*\nabla\Div n+d_*^2\nabla\Delta f_\rho+d_*T f_\rho\end{pmatrix},\\
T f_\rho=\partial_z(\bar u\nabla f_\rho)+e_1\Div(\bar u\nabla f_\rho).
\end{gathered}
\end{equation}
The two terms containing $\sigma d_*\partial_z\nabla f_\rho$ cancel.

Following \cite[Eq.~(2.46)]{HX}, we evaluate the inverse entropy Hessian for $|m|^2/(2\rho)+p(\rho)/(\Gamma-1)$ at $(R,R\bar u e_1)$,
\[
M=R\begin{pmatrix}
c^{-2}&c^{-2}\bar ue_1^T\\
c^{-2}\bar ue_1&I+c^{-2}\bar u^2e_1e_1^T
\end{pmatrix},\qquad A_jM=MA_j^T.
\]
For $h=(h_\rho,h_m)$, the modified curl of \cite[Eq.~(2.5)]{HX} reduces to $\curl h_m$ in the barotropic case. With $\omega_*=(R/R_*)^K$, $K>0$, the elliptic operator corresponding to \cite[Eq.~(2.47)]{HX} is
\begin{equation}\label{spA}
\mathcal Ah=-\sum_j\partial_j(\omega_*M\partial_jh)
+\begin{pmatrix}0\\\curl(\omega_*R\curl h_m)\end{pmatrix}.
\end{equation}
Since $M\sim I$ and $\omega_*\sim1$,
\[
\langle\mathcal Ah,h\rangle
=\int\omega_*\sum_j(\partial_jh)^*M\partial_jh
+\int\omega_*R|\curl h_m|^2\sim\|\nabla h\|_2^2.
\]
For $g_*\in L^2\cap\dot H^{-1}$, the Lax--Milgram theorem gives a unique $h=\mathcal A^{-1}g_*\in\dot H^1$. Set
\[
E_-=\frac12\Re\langle g_*,h\rangle,\qquad
D_s=\int\omega_*|\bar u'|\,|\nabla h|^2.
\]
By \eqref{spnear}, as in \cite[Lemma~2.3]{HX},
\[
|\partial_z(\omega_*M)|+|\partial_z(\omega_*R)|
\le C_K|\bar u'|.
\]
For smooth $h$, testing \eqref{spA} against $-\Delta h$ gives
\[
\begin{aligned}
c_K\|\nabla^2h\|_{L^2(\R^3)}^2
&\le\sum_j\Re\langle\mathcal A\partial_jh,\partial_jh\rangle\\
&\le\Re\langle g_*,-\Delta h\rangle
+C_K\|\bar u'\nabla h\|_{L^2(\R^3)}\|\nabla^2h\|_{L^2(\R^3)}\\
&\le\bigl(\|g_*\|_{L^2(\R^3)}+C_K\|\bar u'\nabla h\|_{L^2(\R^3)}\bigr)
\|\nabla^2h\|_{L^2(\R^3)}.
\end{aligned}
\]
For weak solutions, the corresponding estimate for difference quotients is uniform in the increment. Passing to the limit gives
\[
h\in\dot H^2,\qquad
\|\nabla^2h\|_{L^2(\R^3)}
\le C_K\bigl(\|g_*\|_{L^2(\R^3)}+\|\bar u'\nabla h\|_{L^2(\R^3)}\bigr).
\]
Coercivity, \eqref{spA} and \eqref{profilebounds} imply
\begin{equation}\label{sprecoverg}
\begin{aligned}
&E_-\sim\norm{g_*}_{\dot H^{-1}(\R^3)}^2,\qquad
\norm{g_*}_{L^2(\R^3)}^2\le C(\norm{\nabla^2h}_{L^2(\R^3)}^2+\delta^2D_s),\\
&\norm{\bar u'\nabla h}_{L^2(\R^3)}\le C\delta D_s^{1/2}.
\end{aligned}
\end{equation}
Indeed, by \eqref{spnear},
\[
\begin{aligned}
\|\mathcal Ah\|_{L^2(\R^3)}&\le C_K\|\nabla^2h\|_{L^2(\R^3)}+C_K\|\bar u'\nabla h\|_{L^2(\R^3)},\\
\|\bar u'\nabla h\|_{L^2(\R^3)}^2
&\le C\delta^2\int\omega_*|\bar u'|\,|\nabla h|^2=C\delta^2D_s.
\end{aligned}
\]

\par\smallskip
\noindent\textit{The Euler part of the energy identity.}
For smooth, rapidly decreasing solutions with $g_*\in C^1([0,T];\dot H^{-1})$, we use $\mathcal A^*=\mathcal A$, $\partial_t\mathcal A=0$ and \eqref{spg} to obtain
\begin{equation}\label{spectral-energy-identity}
E_-'=\Re\langle(g_*)_t,h\rangle
=Q_E+\Re\langle\mathcal B_*g_*,h\rangle,
\qquad
Q_E=\Re\left\langle\mathcal Ah,\sum_j\widetilde A_j^T\partial_jh\right\rangle.
\end{equation}
Integrating by parts in \eqref{spA} and \eqref{spectral-energy-identity}, with $\widetilde A_j M=M\widetilde A_j^T$ and $\nabla_y A_j=0$, yields
\begin{align}\label{spQM}
Q_M={}&-\frac12\Re\int\sum_j(\partial_jh)^*(\omega_*\widetilde A_1M)'\partial_jh
+\Re\int\omega_*\sum_j(\partial_zh)^*M(A_j')^T\partial_jh,\nonumber\\
Q_\Omega={}&-\frac12\int(\omega_*RV)'|\curl h_m|^2
+\int\omega_*R\bar u'\sum_{j=2}^3
\left(|\partial_zh_{m,j}|^2-|\partial_jh_{m,1}|^2\right),\\
Q_E={}&Q_M+Q_\Omega.\nonumber
\end{align}
For $Q_\Omega$, use the identity
\[
\begin{aligned}
 &\curl\bigl(\nabla h_\rho+V\partial_zh_m+\bar u\nabla h_{m,1}\bigr)\\
 &\qquad=V\partial_z\curl h_m+\bar u'e_1\times(\partial_zh_m+\nabla h_{m,1}).
\end{aligned}
\]
We integrate the first term by parts in $z$ against $\omega_*R\curl h_m$. For the second term we use
\[
 \Re\!\left[(\curl h_m)\cdot
 \overline{e_1\times(\partial_zh_m+\nabla h_{m,1})}\right]
 =\sum_{j=2}^3\left(|\partial_zh_{m,j}|^2-|\partial_jh_{m,1}|^2\right).
\]

By \eqref{spnear},
\[
\frac{(c^2)'}{\bar u'}=-\frac{(\Gamma-1)c^2}{V},\qquad
\frac{\omega_*'}{\omega_*\bar u'}=-\frac KV.
\]
Divide the integrand in \eqref{spQM} by $\omega_*\bar u'<0$ and freeze the coefficients at $(R,\bar u,V)=(R_*,0,c_*)$. The resulting quadratic form is $P+(K/2)F$, where
\begin{equation}\label{spF}
F=R_*\left\{\sum_{j=1}^3
\left[\left|\frac{\partial_jh_\rho}{c_*}+\partial_jh_{m,1}\right|^2
+|\partial_jh_{m,\perp}|^2\right]+|\curl h_m|^2\right\}.
\end{equation}
By \eqref{spAj} and the preceding identities,
\[
\left(\frac{(\widetilde A_1M)'}{\bar u'}\right)_*
=R_*\diag\bigl((\Gamma-1)c_*^{-2},2,0,0\bigr).
\]
Thus \eqref{spQM} and $(RV)'=0$ give
\begin{align}\label{spPexplicit}
\frac{P}{R_*}
={}&-\frac{\Gamma-1}{2c_*^2}|\nabla h_\rho|^2
-\frac{\Gamma-1}{c_*}\Re\!\left(
\overline{\partial_zh_\rho}\,\Div h_m\right)\nonumber\\
&+|\partial_zh_{m,1}|^2+2|\partial_zh_{m,\perp}|^2
-2|\nabla_yh_{m,1}|^2\nonumber\\
&+\Re\!\left(\partial_zh_{m,\perp}\cdot
\overline{\nabla_yh_{m,1}}\right).
\end{align}
By \eqref{spF}, $F=0$ if and only if $\nabla h_{m,\perp}=0$, $\nabla h_\rho=-c_*\nabla h_{m,1}$ and $\nabla_y h_{m,1}=0$. Thus
\[
\ker F=\operatorname{span}_{\C}\bigl\{\bigl((-c_*,1,0,0)^T,0,0\bigr)\bigr\}.
\]
By \eqref{spPexplicit},
\begin{equation}\label{spPkernel}
P\bigl((-c_*,1,0,0)^T,0,0\bigr)=R_*\left(-\frac{\Gamma-1}{2}+\Gamma-1+1\right)
=\frac{R_*(\Gamma+1)}2>0.
\end{equation}

Write $\nabla h=\xi+\zeta$, $\xi\in\ker F$, $\zeta\perp\ker F$. By \eqref{spF}--\eqref{spPkernel} and Young's inequality,
\[
F(\xi+\zeta)=F(\zeta)\ge c_F|\zeta|^2,\qquad
P(\xi+\zeta)\ge c_P|\xi|^2-C|\xi||\zeta|-C|\zeta|^2
\ge\tfrac{c_P}{2}|\xi|^2-C_P|\zeta|^2.
\]
Choose $K$ so large that $Kc_F/2-C_P\ge c_P/2$. Then $P+(K/2)F\ge2c_E|\nabla h|^2$.
By \eqref{spnear},
\[
Q_E\le -\int\omega_*|\bar u'|\left(P+(K/2)F-C_K\delta|\nabla h|^2\right)
\le -(2c_E-C_K\delta)D_s.
\]
For $C_K\delta\le c_E$ this gives
\begin{equation}\label{spEuler}
Q_E\le-c_ED_s.
\end{equation}
For complex $h$, add the estimates for the real and imaginary parts.

\par\smallskip
\noindent\textit{The viscous part of the energy identity.}
Freezing the coefficients of the second-order terms in \eqref{spB} at $(R_*,0,c_*)$ gives
\[
L_{\rm d}g_*=\left(d_*\Delta f_\rho,\ \frac{\mu}{R_*}\Delta n+\left(d_*-\frac{\mu}{R_*}\right)\nabla\Div n\right).
\]
For the corresponding constant-coefficient operator $\mathcal A_*$, we have $(\mathcal A_*h)_\rho=-R_*c_*^{-2}\Delta h_\rho$ and
\[
\begin{aligned}
(\mathcal A_*h)_m&=R_*(-\nabla\Div h_m+2\curl\curl h_m),\\
(L_{\rm d}^*h)_m&=d_*\nabla\Div h_m-\frac{\mu}{R_*}\curl\curl h_m.
\end{aligned}
\]
Since $\nabla\Div h_m\perp\curl\curl h_m$ in $L^2$, Plancherel's theorem gives
\[
\|\nabla\Div h_m\|_2^2+\|\curl\curl h_m\|_2^2
=\|\Delta h_m\|_2^2=\|\nabla^2 h_m\|_2^2.
\]
It follows that
\begin{align}\label{spdiff}
&\Re\langle\mathcal A_*h,L_{\rm d}^*h\rangle\nonumber\\
&\quad=-R_*d_*c_*^{-2}\|\Delta h_\rho\|_2^2
-R_*d_*\|\nabla\Div h_m\|_2^2-2\mu\|\curl\curl h_m\|_2^2\nonumber\\
&\quad\le -c_0\|\nabla^2h\|_2^2.
\end{align}
By \eqref{spA}, \eqref{spnear} and \eqref{sprecoverg},
\begin{align*}
\| (\mathcal A-\mathcal A_*)h\|_{L^2(\R^3)}
&\le C_K\delta\|\nabla^2h\|_{L^2(\R^3)}+C_K\|\bar u'\nabla h\|_{L^2(\R^3)}
\le C_K\delta(\|\nabla^2h\|_{L^2(\R^3)}+D_s^{1/2}),\\
|\langle(\mathcal A-\mathcal A_*)h,L_{\rm d}^*h\rangle|
&\le C_K\delta(\|\nabla^2h\|_{L^2(\R^3)}+D_s^{1/2})\|\nabla^2h\|_{L^2(\R^3)}
\le C_K\delta(\|\nabla^2h\|_{L^2(\R^3)}^2+D_s).
\end{align*}

Using the self-adjointness of $\calL$, \eqref{spnear} and \eqref{sprecoverg}, we obtain
\begin{align*}
&\left|\left\langle\left(\frac1R-\frac1{R_*}\right)n-\frac{\bar u}R f_\rho e_1,\calL h_m\right\rangle\right|
\le C\delta\|g_*\|_2\|\nabla^2h\|_2
\le C\delta(\|\nabla^2h\|_2^2+D_s).
\end{align*}
Integrating the third-order terms by parts twice gives
\begin{equation}\label{spthird}
\begin{aligned}
\left|\left\langle-d_*\calL(R^{-1}\nabla f_\rho)+d_*^2\nabla\Delta f_\rho,h_m\right\rangle\right|
&\le C\norm{\nabla f_\rho}_{L^2(\R^3)}\norm{\nabla^2h}_{L^2(\R^3)}\\
&\le\epsilon \norm{\nabla^2h}_{L^2(\R^3)}^2+C_\epsilon\norm{\nabla f_\rho}_{L^2(\R^3)}^2.
\end{aligned}
\end{equation}
Here we used $R^{-1}\in L^\infty$ and $\calL\nabla f_\rho=\nu\nabla\Delta f_\rho$. For the last term in \eqref{spB},
\[
\langle T f_\rho,h_m\rangle
=\int f_\rho\bar u\,\overline{(\partial_z\Div h_m+\Delta h_{m,1})}
+2\int f_\rho\bar u'\,\overline{\partial_zh_{m,1}}.
\]
Hence \eqref{spnear} and \eqref{sprecoverg} yield
\[
|\langle T f_\rho,h_m\rangle|
\le C\delta\|f_\rho\|_{L^2(\R^3)}\|\nabla^2h\|_{L^2(\R^3)}
+C\|f_\rho\|_{L^2(\R^3)}\|\bar u'\nabla h\|_{L^2(\R^3)}
\le C\delta(\|\nabla^2h\|_{L^2(\R^3)}^2+D_s).
\]
Substitute these bounds and \eqref{spEuler}--\eqref{spthird} into \eqref{spectral-energy-identity}. For $\epsilon<c_0/4$ and $\delta$ sufficiently small,
\begin{equation}\label{spnegative}
E_-'+c(\norm{\nabla^2h}_{L^2(\R^3)}^2+D_s)\le C\norm{\nabla f_\rho}_{L^2(\R^3)}^2.
\end{equation}

\par\smallskip
\noindent\textit{The $H^2$ energy estimate in primitive variables.}
In terms of $\phi$ and $v$, the linearized equations read
\begin{equation}\label{spprimitive}
\left\{
\begin{aligned}
&\partial_t\phi+V\partial_z\phi+\Div v=-(R'/R)v_1,\\
&\partial_t v+V\partial_zv+c^2\nabla\phi-R^{-1}\calL v\\
&\qquad=-\bar u'v_1e_1-\bigl((\Gamma-1)c^2R'/R+\nu\bar u''/R\bigr)\phi e_1.
\end{aligned}
\right.
\end{equation}
Apply $\partial^\beta$ to \eqref{spprimitive} and test against $(c^2\partial^\beta\phi,\partial^\beta v)$, $|\beta|\le2$. Integrating the acoustic terms by parts yields
\begin{align*}
&\frac12\frac d{dt}\sum_{|\beta|\le2}\int
\bigl(c^2|\partial^\beta\phi|^2+|\partial^\beta v|^2\bigr)
+c_0\|\nabla v\|_{H^2(\R^3)}^2\\
&\quad\le C\delta\|(\phi,v)\|_{L^2(\R^3)}^2
+C\delta\bigl(\|\nabla\phi\|_{H^1(\R^3)}^2+\|\nabla v\|_{H^2(\R^3)}^2\bigr).
\end{align*}
For $|\beta|\le1$, test the differentiated velocity equation against $\nabla\partial^\beta\phi$. The transport terms satisfy
\begin{align*}
 &-\Re\langle V\partial_z\partial^\beta v,\nabla\partial^\beta\phi\rangle
 -\Re\langle\partial^\beta v,\nabla(V\partial_z\partial^\beta\phi)\rangle\\
 &\qquad=\Re\langle V'\partial^\beta v_\perp,\nabla_y\partial^\beta\phi\rangle .
\end{align*}
Here $-\langle\partial^\beta v,\nabla\Div\partial^\beta v\rangle=\|\Div\partial^\beta v\|_2^2$ and
$C\|\nabla v\|_{H^2}\|\nabla\phi\|_{H^1}\le\epsilon\|\nabla\phi\|_{H^1}^2+C_\epsilon\|\nabla v\|_{H^2}^2$. Thus
\begin{align*}
&\frac d{dt}\sum_{|\beta|\le1}\Re\langle\partial^\beta v,\nabla\partial^\beta\phi\rangle
+c_1\|\nabla\phi\|_{H^1(\R^3)}^2\\
&\quad\le C_1\|\nabla v\|_{H^2(\R^3)}^2
+C\delta\bigl(\|(\phi,v)\|_{L^2(\R^3)}^2+\|\nabla\phi\|_{H^1(\R^3)}^2+\|\nabla v\|_{H^2(\R^3)}^2\bigr).
\end{align*}
For $1\le|\beta|\le2$, Leibniz's rule and \eqref{profilebounds} yield
\begin{align*}
&\|[\partial^\beta,V]\partial_z (\phi,v)\|_{L^2(\R^3)}
+\|[\partial^\beta,c^2]\nabla\phi\|_{L^2(\R^3)}
+\|[\partial^\beta,R^{-1}]\calL v\|_{L^2(\R^3)}\\
&\qquad\le C\delta^2\bigl(\|\nabla (\phi,v)\|_{H^1(\R^3)}+\|\nabla v\|_{H^2(\R^3)}\bigr).
\end{align*}
Choose $\theta>0$ sufficiently small that $\theta C_1\le c_0/4$, and then $\delta$ so that $C\delta(1+\theta)\le\min(c_0,\theta c_1)/4$. Set
\[
\mathcal P_*=
\frac12\sum_{|\beta|\le2}\int\bigl(c^2|\partial^\beta\phi|^2+|\partial^\beta v|^2\bigr)
+\theta\sum_{|\beta|\le1}\Re\langle\partial^\beta v,\nabla\partial^\beta\phi\rangle
\sim\|(\phi,v)\|_{H^2(\R^3)}^2.
\]
Adding $\theta$ times the second estimate to the first yields
\begin{equation}\label{spphysical}
\mathcal P_*'+c\bigl(\norm{\nabla\phi}_{H^1(\R^3)}^2+\norm{\nabla v}_{H^2(\R^3)}^2\bigr)\le C\delta\norm{(\phi,v)}_{L^2(\R^3)}^2.
\end{equation}
For the lower-order terms use \eqref{profilebounds} and
\begin{align*}
C\delta^2\|v\|_{L^2(\R^3)}\|\nabla v\|_{L^2(\R^3)}
&\le\epsilon\|\nabla v\|_{L^2(\R^3)}^2+C_\epsilon\delta^4\|v\|_{L^2(\R^3)}^2,\\
&\hspace{-8mm}C\delta^3\|(\phi,v)\|_{L^2(\R^3)}
\bigl(\|\nabla\phi\|_{H^1(\R^3)}^2+\|\nabla v\|_{H^2(\R^3)}^2\bigr)^{1/2}\\
&\le\epsilon\bigl(\|\nabla\phi\|_{H^1(\R^3)}^2+\|\nabla v\|_{H^2(\R^3)}^2\bigr)
+C_\epsilon\delta^6\|(\phi,v)\|_{L^2(\R^3)}^2.
\end{align*}
After pairing with $\partial^\beta(\phi,v)$, the commutator terms are bounded by $C\delta(\|\nabla\phi\|_{H^1}^2+\|\nabla v\|_{H^2}^2)$ and can be absorbed on the left of \eqref{spphysical}.

By \eqref{sprecoverg}, $\nabla f_\rho=R\nabla\phi+R'\phi e_1$ and $Rv=n-\bar u f_\rho e_1-d_*\nabla f_\rho$,
\begin{align}\label{sprecoverZ}
\norm{(\phi,v)}_{L^2(\R^3)}^2&\le C\left(\norm{\nabla^2h}_{L^2(\R^3)}^2+\delta^2D_s+\norm{\nabla\phi}_{L^2(\R^3)}^2\right),\nonumber\\
\norm{\nabla f_\rho}_{L^2(\R^3)}^2&\le C\norm{\nabla\phi}_{L^2(\R^3)}^2+C\delta^4\norm{(\phi,v)}_{L^2(\R^3)}^2.
\end{align}
Indeed,
\begin{align*}
\|(\phi,v)\|_{L^2(\R^3)}^2&\le C\bigl(\|g_*\|_{L^2(\R^3)}^2+\|\nabla f_\rho\|_{L^2(\R^3)}^2\bigr)\\
&\le C\bigl(\|\nabla^2h\|_{L^2(\R^3)}^2+\delta^2D_s+\|\nabla\phi\|_{L^2(\R^3)}^2\bigr)
+C\delta^4\|(\phi,v)\|_{L^2(\R^3)}^2
\end{align*}
by \eqref{sprecoverg}. For $C\delta^4\le1/2$ we absorb the last term on the left.
Adding $L_*$ times \eqref{spphysical} to \eqref{spnegative} and using \eqref{sprecoverZ}, we obtain
\begin{align*}
&(E_-+L_*\mathcal P_*)'+c_0(\|\nabla^2h\|_{L^2(\R^3)}^2+D_s)
+L_*c_1(\|\nabla\phi\|_{H^1(\R^3)}^2+\|\nabla v\|_{H^2(\R^3)}^2)\\
&\quad\le C_0\|\nabla f_\rho\|_{L^2(\R^3)}^2+L_*C_1\delta\|(\phi,v)\|_{L^2(\R^3)}^2\\
&\quad\le C_2\|\nabla\phi\|_{L^2(\R^3)}^2
+C_3(\delta^4+L_*\delta)
\bigl(\|\nabla^2h\|_{L^2(\R^3)}^2+\delta^2D_s+\|\nabla\phi\|_{L^2(\R^3)}^2\bigr).
\end{align*}
Take $L_*$ so large that $L_*c_1\ge4C_2$, then decrease $\delta$ so that $C_3(\delta^4+L_*\delta)\le\min(c_0,L_*c_1)/4$. This gives
\begin{equation}\label{sptotal}
(E_-+L_*\mathcal P_*)'+c(\norm{\nabla^2h}_{L^2(\R^3)}^2+D_s+\bigl(\norm{\nabla\phi}_{H^1(\R^3)}^2+\norm{\nabla v}_{H^2(\R^3)}^2\bigr))\le0.
\end{equation}
The choices of $K,\epsilon,\theta,L_*,\delta$, in this order, are independent of $\eta$.

\par\smallskip
\noindent\textit{The eigenvalue problem.}
For fixed $\eta\in\R^2$, the proof of \eqref{sptotal} carries over with $\nabla$ replaced by $\nabla_\eta=(\partial_z,i\eta)$ and integration over $\R_z$.
Since $\partial_z^*=-\partial_z$ and $(i\eta_j)^*=-i\eta_j$, \eqref{spQM} and \eqref{spdiff} still hold.
For the operator $\mathcal A_\eta$ obtained from \eqref{spA} by this substitution, the condition on the right-hand side is
\[
\int_\R\frac{|\widehat{g_*}(\xi)|^2}{\xi^2+|\eta|^2}\,d\xi<\infty,
\]
where the hat denotes the Fourier transform in $z$. By coercivity, $\mathcal A_\eta h=g_*$ has a unique solution in the completion of $C_c^\infty(\R_z;\C^4)$ under $\|\nabla_\eta h\|_2$ (modulo constants at $\eta=0$).
Taking difference quotients in $z$ and testing the equation against $|\eta|^2 h$, we obtain
\[
\|\nabla_\eta^2h\|_{L^2(\R)}
\le C_K\bigl(\|g_*\|_{L^2(\R)}+\|\bar u'\nabla_\eta h\|_{L^2(\R)}\bigr),
\]
with $C_K$ independent of $\eta$, since $[i\eta_j,\mathcal A_\eta]=0$.

Let $(s-L_\eta)f=0$, $f(\pm\infty)=0$, $\Re s\ge0$ and $(s,\eta)\ne(0,0)$. By \eqref{constant-symbol} and the conjugation lemma \cite[Lemma~3.37]{GMWZ} applied to the first-order system, $f$ and its derivatives decay exponentially.
If $\eta\ne0$, then
\[
\int_\R\frac{|\widehat{g_*}(\xi)|^2}{\xi^2+|\eta|^2}\,d\xi\le|\eta|^{-2}\norm{g_*}_{L^2(\R)}^2<\infty.
\]
The factor $|\eta|^{-2}$ is used only to verify integrability and does not enter \eqref{sptotal}.

For $\eta=0$, $s\ne0$, integrate $sA_0f=A_0L_0 f$ in $z$. Since $g_*=A_0 f+(0,-V(0)f_\rho e_1+d_*\partial_z f_\rho\,e_1)$,
\[
s\int_\R A_0f\,dz=0,\qquad\int_\R\partial_z f_\rho\,dz=0
\quad\Longrightarrow\quad\int_\R g_*\,dz=0.
\]
Therefore
\[
|\widehat{g_*}(\xi)|
=\frac1{\sqrt{2\pi}}\left|\int_\R(e^{-iz\xi}-1)g_*(z)\,dz\right|
\le\frac{|\xi|}{\sqrt{2\pi}}\int_\R|z|\,|g_*(z)|\,dz,
\]
and splitting the integral at $|\xi|=1$ gives, by Plancherel's theorem,
\[
\int_\R\frac{|\widehat{g_*}(\xi)|^2}{\xi^2}\,d\xi
\le\frac1\pi\left(\int_\R|z|\,|g_*(z)|\,dz\right)^2+\|g_*\|_{L^2(\R)}^2<\infty.
\]
Thus $g_*\in\dot H^{-1}(\R_z)$ as required by \eqref{spectral-energy-identity}.

Apply \eqref{sptotal} to $e^{st}f$ and divide by $e^{2\Re s\,t}$ to obtain
\[
\begin{aligned}
2\Re s\,(E_-+L_*\mathcal P_*)
&+c\biggl(\|\nabla_\eta^2h\|_{L^2(\R)}^2+D_s
+\sum_{|\beta|\le1}\|\nabla_\eta^\beta\nabla_\eta\phi\|_{L^2(\R)}^2\\
&\hspace{35mm}+\sum_{|\beta|\le2}\|\nabla_\eta^\beta\nabla_\eta v\|_{L^2(\R)}^2\biggr)\le0.
\end{aligned}
\]
Hence $\nabla_\eta\phi=\nabla_\eta v=0$, and the decay at infinity implies $f=0$.
At $(s,\eta)=(0,0)$, \eqref{zerokernel} gives $\ker L_0=\operatorname{span}\{\bar U'\}$. Since $\int_\R R'\,dz=[R]\ne0$, $\bar U'\notin\dot H^{-1}(\R_z)$.
\end{proof}

\Needspace{12\baselineskip}
\begin{lemma}\label{remaining-resolvent}
There exists a constant $C>0$ such that, for $\varrho\ge\varrho_0$ and $\gamma>0$,
\begin{equation}\label{offlow}
\norm{R_\eta(s)g}_{L^2(\R)}+|\mathcal BR_\eta(s)g|
\le C\norm g_{L^2(\R)}.
\end{equation}
\end{lemma}
\begin{proof}
Fix $(s,\eta)\ne(0,0)$ with $\Re s\ge0$. By \eqref{constant-symbol}, neither limiting system has a purely imaginary spatial eigenvalue along the ray $(ts,t\eta)$, $0<t\le1$. The dimensions of the spaces of solutions decaying at $-\infty$ and $+\infty$ are therefore constant along the ray. By the low-frequency calculation following \eqref{transmission}, they are $3$ and $4$, respectively, also for $\Re s=0$ by continuity. The conjugation lemma \cite[Lemma~3.37]{GMWZ} gives an exponential dichotomy on each half-line.
For $g\in L^2(\R;\C^4)$, variation of constants on each half-line and continuity of $(\phi,v,\partial_z v)$ at $z=0$ give a $7\times7$ linear system. Its kernel is trivial by Lemma~\ref{spectral}. The first-order equations give $(\phi,v)\in H^1\times H^2$, hence $f\in D(L_\eta)$ by \eqref{operator-graph}. Thus
\[
\operatorname{ind}(s-L_\eta)=3+4-7=0,\qquad
\ker(s-L_\eta)=\{0\},\qquad
\operatorname{ran}(s-L_\eta)=L^2(\R;\C^4).
\]
For each such $(s,\eta)$, the closed graph theorem gives $R_\eta(s)\in\mathcal L(L^2,D(L_\eta))$. The resolvent identity gives holomorphy in $s$ for $\Re s>0$. Since $(s,\eta)\mapsto s-L_\eta$ is continuous in $\mathcal L(H^1\times H^2,L^2)$, continuity of inversion and the trace theorem give, on each compact annulus,
\begin{equation}\label{medium}
\norm{R_\eta(s)g}_{L^2(\R)}+|\mathcal BR_\eta(s)g|
\le C_{\delta,\varrho_0,R_0}\norm{g}_{L^2(\R)},\qquad
\varrho_0\le\varrho\le R_0,\quad\gamma\ge0.
\end{equation}

For $f=R_\eta(s)g$, substitute $(\partial_t,\nabla)=(s,\nabla_\eta)$ in \eqref{spprimitive} and add the source $(g_\rho/R,g_u)$ on the right. Testing against $(Rc^2\phi,Rv)$ and taking real parts yields
\begin{equation}\label{high}
 \gamma\|f\|_2^2+\|\nabla_\eta v\|_2^2
 \le C\delta^2\|f\|_2^2+C\|g\|_2\|f\|_2 .
\end{equation}
Indeed, $(RV)'=0$ and $(Rc^2)'=O(\delta^2)$ by \eqref{profilebounds}. The viscous dissipation is $\mu\|\nabla_\eta v\|_2^2+(\mu+\lambda)\|\partial_zv_1+i\eta\cdot v_\perp\|_2^2$.

With $\|h\|_{H^{-1}_\eta}=\|(1-\partial_z^2+k^2)^{-1/2}h\|_2$, we have $k\|h\|_{H^{-1}_\eta}\le\|\nabla_\eta h\|_{H^{-1}_\eta}\le\|h\|_2$.
By duality, multiplication by a $W^{1,\infty}$ function is bounded on $H^{-1}_\eta$, uniformly in $\eta$. The resolvent equations therefore give
\[
 \varrho\|(\phi,v)\|_{H^{-1}_\eta}
 \le C\bigl(\|f\|_2+\|\nabla_\eta v\|_2+\|g\|_2\bigr).
\]
Also, by Plancherel,
$\|v\|_2^2\le\|v\|_{H^{-1}_\eta}^2+\|\nabla_\eta v\|_2^2$.

Test the velocity equation against $B\phi=\nabla_\eta(1-\partial_z^2+k^2)^{-1}\phi$. By Plancherel,
$\|B\phi\|_2\le\|\phi\|_{H^{-1}_\eta}$ and $\|\nabla_\eta B\phi\|_2\le\|\phi\|_2$.
Since $-\nabla_\eta\cdot B=I-(1-\partial_z^2+k^2)^{-1}$, integration by parts gives
\[
 \left|\Re\langle c^2\nabla_\eta\phi,B\phi\rangle-\int_\R c^2|\phi|^2\,dz\right|
 \le C\|\phi\|_2\|\phi\|_{H^{-1}_\eta}.
\]
The remaining terms are bounded by
\[
|s|\|\phi\|_{H^{-1}_\eta}\|v\|_2+C\|\nabla_\eta v\|_2\|\phi\|_2
+C(\|f\|_2+\|\nabla_\eta v\|_2+\|g\|_2)\|\phi\|_{H^{-1}_\eta}.
\]
The $H^{-1}_\eta$ estimate and $\|v\|_2\le\|v\|_{H^{-1}_\eta}+\|\nabla_\eta v\|_2$ give
\[
 |s|\|\phi\|_{H^{-1}_\eta}\|v\|_2
 \le\epsilon\|f\|_2^2+C_\epsilon
 \bigl(\|(\phi,v)\|_{H^{-1}_\eta}^2+\|\nabla_\eta v\|_2^2+\|g\|_2^2\bigr).
\]
For $\varrho\ge1$ and $\epsilon$ sufficiently small, Young's inequality and \eqref{high} yield
\[
\begin{aligned}
 \|f\|_2^2
 &\le C\bigl(\|\nabla_\eta v\|_2^2+\|(\phi,v)\|_{H^{-1}_\eta}^2+\|g\|_2^2\bigr)\\
 &\le C(\delta^2+\varrho^{-2})\|f\|_2^2+C\|g\|_2\|f\|_2+C\|g\|_2^2 .
\end{aligned}
\]
Choose $\delta_0$ small and $R_0$ large so that $C(\delta_0^2+R_0^{-2})\le1/2$ uniformly for end-state densities in the prescribed compact interval.
For $\varrho\ge R_0$, we absorb the first term on the right and apply Young's inequality, \eqref{high} and the trace inequality to obtain
\[
\|f\|_2\le C\|g\|_2,\qquad
|\mathcal Bf|^2\le2|\ell|^2\|v\|_2\|\partial_zv\|_2\le C\|g\|_2^2 .
\]
Together with \eqref{medium} this proves \eqref{offlow}.
\end{proof}

\Needspace{10\baselineskip}
\begin{proposition}\label{observation}
Let $(w,X)$ solve \eqref{linear} on $[0,T]$ in the energy class specified below, with $w_0\in H^2(\R^3)$,
$\mathcal F\in L^2(0,T;H^1(\R^3))$ and $Q\in H^1(0,T;L^2(\R^3))$.
Then
\begin{align}\label{full}
&\int_0^T\left(\norm{e^{-a|z|}w}_{L^2(\R^3)}^2+
\norm{X_t}_{L^2(\R^2)}^2+\norm{\nabla_y X}_{L^2(\R^2)}^2\right)dt\nonumber\\
&\quad\le C\left(\norm{w_0}_{H^2}^2+\sup_{0\le t\le T}\norm{Q(t)}_2^2\right)
 +C\int_0^T\left(\norm{\mathcal F}_{H^1}^2+\norm Q_2^2+\norm{Q_t}_2^2\right)dt,
\end{align}
where $C$ is independent of $T$.
\end{proposition}
\begin{proof}
\noindent\textit{(i) Continuous dependence on the data.}
For the unshifted perturbation $f$ and the shift $X$ in \eqref{resolvent}, we work in the class
\[
 f\in C([0,T];L^2),\quad v\in L^2(0,T;H^1),\quad
 X\in C([0,T];H^1),\quad X_t\in L^2(0,T;L^2).
\]
Here $f,v$ are defined on $\R^3$ and $X$ on $\R^2$. For $f_t=Lf+G$, test \eqref{spprimitive} with source $\mathcal C G$ against $(c^2\phi,v)$ to obtain
\[
 \frac d{dt}\int_{\R^3}(c^2|\phi|^2+|v|^2)\,dx
 +c_0\|\nabla v\|_2^2\le C(\|f\|_2^2+\|G\|_2^2).
\]
Differentiating the acoustic and viscous coefficients in the integration by parts contributes at most $\|(c^2)'\|_\infty\|\phi\|_2\|v\|_2+C\|(R^{-1})'\|_\infty\|v\|_2\|\nabla v\|_2$. Since $V$ is Lipschitz, spatial mollification justifies the integration by parts in the transport terms.
By $\|G\|_2\le C(\|\mathcal F\|_{H^1}+\|Q_t\|_2)$ and Gronwall's inequality,
\[
 \sup_{t\le T}\|f(t)\|_2^2+\int_0^T\|\nabla v\|_2^2\,dt
 \le Ce^{CT}\left(\|w_0\|_2^2+
 \int_0^T(\|\mathcal F\|_{H^1}^2+\|Q_t\|_2^2)\,dt\right).
\]
By \eqref{linear} the shift satisfies
\[
 X_t+(-\Delta_y+d\chi(D_y))X=-\chi(D_y)\mathcal Bf .
\]
The trace estimate $\|\mathcal Bf\|_2^2\le2|\ell|^2\|v\|_2\|\partial_z v\|_2$ gives $\Delta_y X\in L^2(0,T;L^2)$. Testing with $X_t$ and using $X(0)=0$ yields, for $t\le T$,
\[
 \int_0^t\|X_t\|_2^2\,d\sigma+\|\nabla_y X(t)\|_2^2
 +d\|\chi(D_y)^{1/2}X(t)\|_2^2
 \le\int_0^t\|\chi(D_y)\mathcal Bf\|_2^2\,d\sigma .
\]
Since $k^2+d\chi(\eta)\gtrsim1+k^2$, applying these estimates to differences gives uniqueness and continuous dependence on the data.

\par\smallskip
\noindent\textit{(ii) Uniform estimates for smooth data.}
For smooth data of compact support in space, extend $\mathcal F,Q_t$ separately by zero for $t>T$, as in Proposition~\ref{low-frequency}. The values $Q(0)$ and $Q(T)$ need not vanish.
Apply the Friedrichs approximation of Appendix~\ref{app:local} to $(c\phi,v)$. The orthogonal projection commutes with derivatives, and the acoustic terms cancel up to terms involving $c'$. As in \eqref{spphysical},
\[
 \frac d{dt}\|(c\phi,v)\|_{H^2}^2+c_0\|\nabla v\|_{H^2}^2
 \le C\bigl(\|(c\phi,v)\|_{H^2}^2+\|G\|_{H^2}^2\bigr)
\]
uniformly in the Fourier cutoff. By Gronwall's inequality, the limit satisfies $\|(c\phi,v)(t)\|_{H^2}\le C e^{Ct}$. For large $\gamma$ we have $\widehat f(s,\cdot,\eta)\in D(L_\eta)$ for a.e.\ $\eta$. The Fourier--Laplace transform commutes with the velocity trace at $z=0$. Solving the shift equation gives \eqref{resolvent}.
On $\varrho\ge\varrho_0$, we apply \eqref{phase-res} and \eqref{offlow} to $\widehat G$. Plancherel's theorem yields
\[
 \int\|\widehat G\|_{L^2(\R)}^2\,d\tau\,d\eta
 \le C\int_0^T(\|\mathcal F\|_{H^1}^2+\|Q_t\|_2^2)\,dt .
\]
Here $Q_t$ is transformed directly on $[0,T]$.
Since $\widehat w_0(\cdot,\eta)\in D(L_\eta)$ for a.e.\ $\eta$, applying $R_\eta(s)$ to $(s-L_\eta)\widehat w_0$ gives
\begin{equation}\label{initial-res}
R_\eta(s)\widehat w_0=s^{-1}\widehat w_0+s^{-1}R_\eta(s)L_\eta\widehat w_0.
\end{equation}
For $|\tau|\ge1$, \eqref{offlow} then gives
\begin{align}\label{initial-high}
&\norm{R_\eta(s)\widehat w_0}_{L^2(\R)}^2+|\mathcal BR_\eta(s)\widehat w_0|^2\nonumber\\
&\qquad\le\frac C{|\tau|^2}
\left(\norm{\widehat w_0}_{L^2(\R)}^2+|\mathcal B\widehat w_0|^2+
\norm{L_\eta\widehat w_0}_{L^2(\R)}^2\right).
\end{align}
Since $L$ is a second-order differential operator with bounded coefficients, the trace theorem and Plancherel's theorem give
\[
\int_{\R^2}|\mathcal B\widehat w_0|^2d\eta\le C\norm{w_0}_{H^1(\R^3)}^2,
\qquad
\int_{\R^2}\norm{L_\eta\widehat w_0}_{L^2(\R)}^2d\eta\le C\norm{w_0}_{H^2(\R^3)}^2.
\]
Since $\int_{|\tau|\ge1}|\tau|^{-2}\,d\tau=2$, integration of \eqref{initial-high} gives a bound of $C\|w_0\|_{H^2}^2$ uniformly in $\gamma$. For $|\tau|\le1$ and $\varrho\ge\varrho_0$, use \eqref{offlow} directly.
For $\varrho\le\varrho_0$, apply Proposition~\ref{low-frequency} to the initial datum and the two endpoint values. Plancherel's theorem bounds the last integral in \eqref{LF} by $C\int_0^T(\|\mathcal F\|_{H^1}^2+\|Q\|_2^2)\,dt$.

For $\Re s>0$, define $\widehat f,\widehat X$ by \eqref{resolvent} and set $\widehat w=\widehat f+\bar U'\widehat X$. Let
\[
\mathcal O(s)=\left(e^{-a|z|}\widehat w,\ s\widehat X,\ i\eta\widehat X\right)
\in L^2\bigl(\R^2_\eta;L^2(\R_z;\C^4)\oplus\C\oplus\C^2\bigr).
\]
Combining \eqref{LF}, \eqref{phase-res}, \eqref{offlow} and \eqref{initial-high}, we obtain the Hardy space estimate
\begin{equation}\label{hardy-full}
\begin{aligned}
&\sup_{\gamma>0}\int_\R\norm{\mathcal O(\gamma+i\tau)}_{L^2(\R_\eta^2;L^2(\R_z;\C^4)\oplus\C\oplus\C^2)}^2d\tau\\
&\quad\le C\left(\|w_0\|_{H^2}^2+\sup_{0\le t\le T}\|Q(t)\|_2^2\right)
 +C\int_0^T\bigl(\|\mathcal F\|_{H^1}^2+\|Q\|_2^2+\|Q_t\|_2^2\bigr)\,dt .
\end{aligned}
\end{equation}
Fix $K\Subset\{\Re s>0\}$. For $|\eta|\le\varrho_0$ use continuity of the resolvent in the graph norm, and for larger $|\eta|$ use \eqref{offlow}. By $\|e^{-t\Re s}\|_{L^2(0,T)}\le(2\Re s)^{-1/2}$ and \eqref{resolvent}--\eqref{phase-res},
\[
\begin{aligned}
 &\sup_{s\in K}\left(\|e^{-a|z|}\widehat w(s,\cdot,\eta)\|_{L^2_z}
             +(|s|+k)|\widehat X(s,\eta)|\right)\\
 &\qquad\le C_K\left(\|\widehat w_0(\cdot,\eta)\|_{L^2_z}
       +\|\mathcal F_yG(\cdot,\cdot,\eta)\|_{L^2((0,T)\times\R_z)}\right).
\end{aligned}
\]
The right-hand side belongs to $L^2_\eta$, with $C_K$ independent of $T$. The resolvent identity gives holomorphy in $s$ for a.e.\ $\eta$. Pairing with arbitrary elements of the Hilbert space above and applying Morera's theorem yields holomorphy of $\mathcal O$. The decomposition in $\varrho$ is used only in the estimates.

By \eqref{hardy-full} and the Paley--Wiener theorem \cite[Theorem~8.1.2 and Corollary~8.1.3]{STW}, $(2\pi)^{-1/2}\mathcal O$ is the Fourier--Laplace transform of an $L^2$ function supported in $t\ge0$, with the normalization of \cite[Eq.~(8.1)]{STW}. For large $\gamma$, uniqueness of the Fourier transform and $X(0)=0$ identify its inverse Fourier transform in $\eta$ with $(e^{-a|z|}w,X_t,\nabla_yX)$. Hence for every $\gamma>0$, Plancherel's theorem gives
\begin{align*}
 &\int_0^T e^{-2\gamma t}
 \bigl(\|e^{-a|z|}w\|_2^2+\|X_t\|_2^2+\|\nabla_y X\|_2^2\bigr)\,dt\\
 &\quad\le\frac1{2\pi}\int_\R\|\mathcal O(\gamma+i\tau)\|^2\,d\tau.
\end{align*}
By \eqref{hardy-full} and monotone convergence as $\gamma\downarrow0$, we obtain \eqref{full} for smooth data.

\par\smallskip
\noindent\textit{(iii) Approximation by smooth data.}
For fixed $T$, approximate the data in the stated spaces by smooth functions of compact support in space. Since $H^1(0,T;L^2)\hookrightarrow C([0,T];L^2)$, the two endpoint values of $Q$ converge. Part~(i) gives convergence in the energy class. Since
\[
\|e^{-a|z|}w\|_2\le\|f\|_2+\|\bar U'\|_{L^2_z}\|X\|_{L^2_y},
\]
\eqref{full} passes to the limit with $C$ independent of $T$.
\end{proof}

\Needspace{10\baselineskip}
\addtolength{\abovedisplayskip}{-1pt}
\addtolength{\belowdisplayskip}{-1pt}

\section{Proof of Theorem~\ref{main}}\label{sec:apriori}
We combine the linear estimate \eqref{full} with the nonlinear energy estimate \eqref{energy-integrated} to prove \eqref{aprioriestimate} uniformly in $T$. This yields global existence and \eqref{shifted-regularity}. We then prove \eqref{decay} separately for the perturbation and the shift function.

Let $(\Phi,\psi,X)$ be the local solution given by Proposition~\ref{localexistence} with $X(0)=0$. We assume that
\begin{equation}\label{bootstrap}
\sup_{0\le t\le T}\left(\norm{(\Phi,\psi)(t)}_{H^2(\R^3)}
+\norm{X(t)}_{\dot H^{1/2}(\R^2)}\right)\le\varepsilon_*.
\end{equation}
We fix the cutoff $\chi$ and the shock profile before choosing $\varepsilon_*$.

\subsection{Perturbation equations in shifted coordinates}\label{sec:equations}
In the coordinates of \eqref{flatten}, we suppress the tildes on $(\rho,u)$ and write
\begin{gather*}
D_1=\partial_z,
\qquad D_a=\partial_{y_a}-(\partial_{y_a}X)\partial_z\quad(a=2,3),\\
\nabla_D=(D_1,D_2,D_3),\qquad \Div_D\psi=\sum_{i=1}^3D_i\psi_i,\\
\calL_D=\mu\sum_{i=1}^3D_i^2+(\mu+\lambda)\nabla_D\Div_D.
\end{gather*}
For each component $f$ of $(\rho,u)$, the chain rule gives
\[
 (\partial_t f)^{\sim}=\partial_t\widetilde f-X_t\partial_z\widetilde f,\qquad
 (\partial_{x_i}f)^{\sim}=D_i\widetilde f.
\]
Since $\partial_zX=0$, we have $[D_i,D_j]=0$ and $D_i^*=-D_i$.
Thus $u\cdot\nabla_D-X_t\partial_z=b\cdot\nabla$ with $b=(V+\psi_1-X_t-\psi_\perp\cdot\nabla_y X,\psi_\perp)$. Substituting $\rho=Re^\Phi$ into \eqref{NS} and using \eqref{profile}, we obtain the perturbation equations
\begin{equation}\label{primitive-flat}
\left\{
\begin{aligned}
&\Phi_t+b\cdot\nabla\Phi+\Div_D\psi=F_\Phi,\\
&\psi_t+b\cdot\nabla \psi+p'(\rho)\nabla_D\Phi-\rho^{-1}\calL_D\psi=F_\psi,
\end{aligned}
\right.
\end{equation}
where
\begin{align}\label{primitive-sources}
F_\Phi={}&-\frac{R'}R(\psi_1-X_t-\psi_\perp\cdot \nabla_y X),\nonumber\\
F_\psi={}&-(\psi_1-X_t-\psi_\perp\cdot \nabla_y X)V'e_1
-(p'(\rho)-p'(R))\frac{R'}R e_1\nonumber\\*
&+(\rho^{-1}-R^{-1})\nu V''e_1
+p'(\rho)\frac{R'}R(0,\nabla_y X)\nonumber\\*
&+\rho^{-1}\Bigl\{\mu\bigl(|\nabla_y X|^2V''-(\Delta_y X)V'\bigr)e_1
-(\mu+\lambda)V''(0,\nabla_y X)\Bigr\}.
\end{align}
Indeed, $D_aV=-(\partial_{y_a}X)V'$ and $\Div_D(Ve_1)=V'$ give
\[
(\calL_D-\calL)(Ve_1)=
\mu(|\nabla_y X|^2V''-\Delta_y X\,V')e_1-(\mu+\lambda)V''(0,\nabla_y X).
\]

To apply \eqref{shock-div-source}, we use the momentum formulation at low frequencies as in Guo--Song--Yang \cite[Eqs.~(4.3)--(4.4)]{GSY}. The continuity equation $\rho_t+\Div(\rho b)=0$ gives
\begin{align*}
 \partial_t(\rho u)+\sum_i\partial_i(\rho b_i u)
 &=\rho(\partial_t+b\cdot\nabla)u+u\bigl(\rho_t+\Div(\rho b)\bigr)\\
 &=\rho(\partial_t+b\cdot\nabla)u .
\end{align*}
Since $\rho u=\sigma_*e_1+R\psi+Vr e_1+r\psi$, retaining the velocity as an unknown introduces $\partial_t(r\psi)$ in the source term.
With $F_i$ as in Section~\ref{sec:linear}, we write the nonlinear part of the Euler flux and the viscous fluxes as
\begin{align*}
N_i&=F_i(\bar U+w)-F_i(\bar U)-F_i'(\bar U)w,\\
\mathcal V_i^X(\psi)&=(0,\mu D_i\psi+(\mu+\lambda)e_i\Div_D\psi).
\end{align*}
Here $\mathcal V_i^0$ is obtained by taking $X=0$.

\Needspace{12\baselineskip}
\begin{lemma}\label{velocity-form}
In the shifted coordinates \eqref{flatten}, the perturbation $w$ satisfies
\begin{equation}\label{velocity-flux}
A_0\bigl(w_t-Lw-\bar U'X_t+L(\bar U'X)\bigr)
 =\sum_i\partial_i\mathcal F_i-(0,\partial_t(r\psi)),
\end{equation}
where
\begin{align}\label{flux}
\mathcal F_i={}&-N_i+\mathcal V_i^X(\psi)-\mathcal V_i^0(\psi)\nonumber\\*
&+\delta_{i1}\Bigl\{X_t\bigl(A_0w+(0,r\psi)\bigr)+
\sum_{a=2}^3(\partial_{y_a}X)\bigl(F_a(\bar U+w)-F_a(\bar U)\bigr)
\nonumber\\*
&\hspace{18mm}-\sum_{a=2}^3(\partial_{y_a}X)\mathcal V_a^X(\psi)
+(0,\mu|\nabla_y X|^2V'e_1)\Bigr\}.
\end{align}
The equation for $X$ is the second equation in \eqref{linear}.
\end{lemma}
\begin{proof}
Expanding $F_i(R+r,Ve_1+\psi)$ gives
\begin{equation}\label{flux-expansion}
 N_i=\begin{pmatrix}r\psi_i\\\rho \psi \psi_i+Vr(\psi_i e_1+\delta_{i1}\psi)
 +\bigl(p(R+r)-p(R)-p'(R)r\bigr)e_i\end{pmatrix}.
\end{equation}
Taylor's formula yields
\begin{equation}\label{pressure-taylor}
p(R+r)-p(R)-p'(R)r
=r^2\int_0^1(1-\theta)p''(R+\theta r)\,d\theta.
\end{equation}
Since $(RV)'=0$ and $\partial_z X_t=0$,
\begin{align*}
 \partial_t(\rho u)&=R \psi_t+Ve_1 r_t+\partial_t(r\psi),\\
 X_t\partial_z(\rho u)&=\partial_z\bigl(X_t(R\psi+Vr e_1+r\psi)\bigr).
\end{align*}
The conservation laws now read
\begin{align*}
 A_0 w_t+(0,\partial_t(r\psi))+\sum_iD_i F_i(\bar U+w)
 ={}&A_0\bar U'X_t+\partial_z\{X_t(A_0w+(0,r\psi))\}\\
 &+(0,\calL_D(Ve_1+\psi)).
\end{align*}
Using $\partial_z\partial_{y_a}X=0$, we obtain
\[
\sum_iD_iF_i(\bar U+w)
=\sum_i\partial_iF_i(\bar U+w)
-\partial_z\sum_{a=2}^3(\partial_{y_a}X)F_a(\bar U+w),
\]
and likewise
\begin{align*}
\sum_{i=1}^3D_i\mathcal V_i^X(\psi)
={}&\sum_{i=1}^3\partial_i\mathcal V_i^0(\psi)
+\sum_{i=1}^3\partial_i\bigl(\mathcal V_i^X(\psi)-\mathcal V_i^0(\psi)\bigr)\\
&-\partial_z\sum_{a=2}^3(\partial_{y_a}X)\mathcal V_a^X(\psi).
\end{align*}
Subtracting the profile equations \eqref{profile} and using $L_0\bar U'=0$, we find that the terms linear in $X$ are $A_0(\bar U'X_t-L(\bar U'X))$, where
\begin{equation}\label{linearphase}
-A_0L(\bar U'X)
=\left(0,-\mu V'\Delta_y X\,e_1
-(\sigma_* V'-\mu V'')(0,\nabla_y X)\right).
\end{equation}
Indeed, \eqref{profile} gives
\[
 (\mu+\lambda)V''-p'(R)R'=\sigma_* V'-\mu V'',
 \qquad \int_\R(\sigma_* V'-\mu V'')\,dz=\sigma_*[V]=-\delta\ne0.
\]
The term involving the transverse gradient of the shift thus remains in \eqref{linear}. The mass equation in \eqref{velocity-flux} reads
\begin{equation}\label{mass-flux}
r_t+\Div(Vr e_1+R\psi)=R'X_t-\Div(r\psi)
+\partial_z\left(X_t r+\sum_{a=2}^3(\partial_{y_a}X)\rho \psi_a\right).
\end{equation}
Collecting the fluxes in the momentum equation gives \eqref{velocity-flux}--\eqref{flux}. The equation for the shift follows from \eqref{flatten}.
\end{proof}

\Needspace{10\baselineskip}
\begin{lemma}\label{fluxbound}
Under \eqref{bootstrap}, the nonlinear terms in Lemma~\ref{velocity-form} satisfy
\begin{align}\label{fluxestimate}
&\norm{\mathcal F}_{H^1(\R^3)}+\norm{r\psi}_{L^2(\R^3)}+\norm{\partial_t(r\psi)}_{L^2(\R^3)}\nonumber\\
&\quad\le C_{\delta,\kappa}\varepsilon_*\Bigl(
\norm{\nabla\Phi}_{H^1(\R^3)}+\norm{\nabla \psi}_{H^2(\R^3)}
+\norm{e^{-a|z|}(\Phi,\psi)}_{L^2(\R^3)}\nonumber\\
&\hspace{44mm}+\norm{X_t}_{L^2(\R^2)}+\norm{\nabla_y X}_{L^2(\R^2)}\Bigr).
\end{align}
\end{lemma}
\begin{proof}
By \eqref{profilebounds}, \eqref{bootstrap} and $r=R(e^\Phi-1)$,
\[
 \|(R,V)\|_{W^{2,\infty}}\le C,\qquad
 \|e^\Phi-1\|_{H^2}+\|w\|_{H^2}\le C\|(\Phi,\psi)\|_{H^2}\le C\varepsilon_* .
\]
For the convective term in \eqref{flux-expansion}, \eqref{product} and $\dot H^1\hookrightarrow L^6$ yield
\begin{align*}
 \|\rho \psi\psi_i\|_{H^1}
 &\le C\bigl(\|R\|_{W^{1,\infty}}+\|r\|_{H^2}\bigr)\|\psi\psi_i\|_{H^1}\\
 &\le C\bigl(\|\psi\|_3\|\psi\|_6+\|\psi\|_\infty\|\nabla \psi\|_2\bigr)
 \le C\varepsilon_*\|\nabla \psi\|_2 .
\end{align*}
By \eqref{pressure-taylor} and $\rho=Re^\Phi$,
\begin{align*}
 p(R+r)-p(R)-p'(R)r
 &=R^\Gamma\bigl(e^{\Gamma\Phi}-1-\Gamma(e^\Phi-1)\bigr),\\
 |e^{\Gamma\Phi}-1-\Gamma(e^\Phi-1)|&\le C|\Phi|^2,\\
 \Gamma|e^{\Gamma\Phi}-e^\Phi|\,|\nabla\Phi|&\le C|\Phi||\nabla\Phi|.
\end{align*}
Since $R,R^\Gamma,V\in W^{1,\infty}$,
\begin{align*}
 \|p(R+r)-p(R)-p'(R)r\|_{H^1}
 &\le C\bigl(\|\Phi\|_3\|\Phi\|_6+\|\Phi\|_\infty\|\nabla\Phi\|_2\bigr)\\
 &\le C\varepsilon_*\|\nabla\Phi\|_2,\\
 \|r\psi\|_{H^1}+\|Vr\psi\|_{H^1}
 &\le C\bigl(\|\Phi\|_3\|\psi\|_6+\|\Phi\|_\infty\|\nabla \psi\|_2
    +\|\psi\|_\infty\|\nabla\Phi\|_2\bigr)\\
 &\le C\varepsilon_*\|\nabla(\Phi,\psi)\|_2 .
\end{align*}
Hence $\|N_i\|_{H^1}\le C\varepsilon_*\|\nabla(\Phi,\psi)\|_2$.

Since $r_t=\rho\Phi_t$,
\[
 \|\partial_t(r\psi)\|_2\le\|\rho\|_\infty\|\psi\|_\infty\|\Phi_t\|_2
 +\|r\|_\infty\|\psi_t\|_2\le C\varepsilon_*\|(\Phi_t,\psi_t)\|_2 .
\]
By \eqref{bootstrap}, \eqref{phase-small}, \eqref{phase-bounds} and \eqref{profilebounds},
\begin{gather*}
 \|b\|_\infty\le C,\qquad
 \|\calL_D\psi\|_2\le C_\kappa\|\nabla\psi\|_{H^1},\qquad
 |R'|+|V'|+|V''|\le C_\delta e^{-2a|z|},\\
 \|V'X_t\|_2=\|V'\|_{L^2_z}\|X_t\|_{L^2_y},\qquad
 \|\Delta_y X\|_2\le 2\kappa\|\nabla_y X\|_2 .
\end{gather*}
Substitution in \eqref{primitive-flat}--\eqref{primitive-sources} yields
\[
 \|(\Phi_t,\psi_t)\|_2
 \le C_{\delta,\kappa}\bigl(\|\nabla\Phi\|_2+\|\nabla \psi\|_{H^1}
 +\|e^{-a|z|}(\Phi,\psi)\|_2+\|X_t\|_2+\|\nabla_y X\|_2\bigr).
\]

Leibniz's rule, \eqref{bootstrap} and \eqref{phase-bounds} give
\begin{align*}
\norm{X_t(A_0w+(0,r\psi))}_{H^1(\R^3)}&\le C_\kappa\norm{X_t}_{L^2(\R^2)}\norm{w}_{H^1(\R^3)},\\
\norm{(\partial_{y_a}X)w}_{H^1(\R^3)}&\le C_\kappa\norm{(\partial_{y_a}X)}_{L^2(\R^2)}\norm{w}_{H^1(\R^3)},\\
\norm{(\partial_{y_a}X)\nabla \psi}_{H^1(\R^3)}&\le C_\kappa \varepsilon_*\norm{\nabla \psi}_{H^1(\R^3)},\\
\norm{|\nabla_y X|^2V'}_{H^1(\R^3)}&\le C\|V'\|_{H^1_z}\|\nabla_y X\|_{W^{1,\infty}_y}\|\nabla_y X\|_{H^1_y}\\
 &\le C_{\delta,\kappa}\varepsilon_*\norm{\nabla_y X}_{L^2(\R^2)}.
\end{align*}
Since $F_a(\bar U+w)-F_a(\bar U)=F_a'(\bar U)w+N_a$,
\begin{align*}
 \|(\partial_{y_a}X)N_a\|_{H^1}
 &\le C_\kappa\varepsilon_*\|N_a\|_{H^1},\\
 \|\mathcal V_i^X(\psi)-\mathcal V_i^0(\psi)\|_{H^1}
 +\|(\partial_{y_a}X)\mathcal V_a^X(\psi)\|_{H^1}
 &\le C\|\nabla_y X\|_{W^{1,\infty}}\|\nabla\psi\|_{H^1}.
\end{align*}
Applying these bounds to \eqref{flux} proves \eqref{fluxestimate}.
\end{proof}

\Needspace{10\baselineskip}
\subsection{Nonlinear energy estimates}\label{sec:energy}
\begin{lemma}\label{nonlinear-energy}
Assume \eqref{bootstrap}. There exists an energy functional $\mathcal P_2\sim\norm{(\Phi,\psi)}_{H^2(\R^3)}^2$ satisfying
\begin{align}\label{energy-final}
&\mathcal P_2'+c\left(\norm{\nabla\Phi}_{H^1(\R^3)}^2+\norm{\nabla \psi}_{H^2(\R^3)}^2\right)\nonumber\\
&\quad\le C_{\delta,\kappa}\left(\norm{e^{-a|z|}(\Phi,\psi)}_{L^2(\R^3)}^2
+\norm{X_t}_{L^2(\R^2)}^2+\norm{\nabla_y X}_{L^2(\R^2)}^2\right)\nonumber\\
&\qquad+C_{\delta,\kappa}\varepsilon_*\left(
\norm{\nabla\Phi}_{H^1(\R^3)}^2+\norm{\nabla \psi}_{H^2(\R^3)}^2
+\norm{X_t}_{L^2(\R^2)}^2+\norm{\nabla_y X}_{L^2(\R^2)}^2\right).
\end{align}
\end{lemma}
\begin{proof}
Set
\begin{align*}
S_2&=\frac12\sum_{|\beta|\le2}\int
\left(p'(R)|\partial^\beta\Phi|^2+|\partial^\beta \psi|^2\right)dx,\\
I_2&=\sum_{|\beta|\le1}\int\partial^\beta \psi\cdot\nabla\partial^\beta\Phi\,dx,
\qquad \mathcal P_2=S_2+\theta I_2.
\end{align*}
Since $0<c\le p'(R)\le C$,
\[
c\|(\Phi,\psi)\|_{H^2(\R^3)}^2\le S_2\le C\|(\Phi,\psi)\|_{H^2(\R^3)}^2,
\qquad |I_2|\le\|\psi\|_{H^1(\R^3)}\|\nabla\Phi\|_{H^1(\R^3)}\le C S_2.
\]
Hence $S_2/2\le\mathcal P_2\le3S_2/2$ whenever $\theta C\le1/2$.
For $|\beta|=2$, we interpret the transport terms for $\Phi$ in \eqref{S-identity} and \eqref{transport-comm} as limits in $L^1(0,T)$ after spatial mollification, as in Proposition~\ref{localexistence}. Since $b\in L^1(0,T;W^{1,\infty})$ and $\partial^\beta\Phi\in L^\infty(0,T;L^2)$, the commutator of the mollifier with $b\cdot\nabla$ applied to $\partial^\beta\Phi$ tends to zero in $L^1(0,T;L^2)$. Integration by parts in the density equation gives $\frac12\int\Div(p'(R)b)|\partial^\beta\Phi|^2\,dx$. In the velocity equation we pair $\partial^\beta\psi_t\in L^2(0,T;H^{-1})$ with $\partial^\beta\psi\in L^2(0,T;H^1)$. Thus \eqref{primitive-flat} yields
\begin{align}\label{S-identity}
S_2'={}&\sum_{|\beta|\le2}
\langle p'(R)\partial^\beta\Phi,
\partial^\beta(-b\cdot\nabla\Phi-\Div_D\psi+F_\Phi)\rangle\nonumber\\
&+\sum_{|\beta|\le2}
\langle\partial^\beta \psi,
\partial^\beta(-b\cdot\nabla \psi-p'(\rho)\nabla_D\Phi+\rho^{-1}\calL_D\psi+F_\psi)\rangle.
\end{align}
For the zeroth-order terms we integrate by parts using $D_i^*=-D_i$ to obtain
\begin{align}\label{principal}
\int p'(R)\Phi\Div_D\psi+\int p'(R)\psi\cdot\nabla_D\Phi
&=-\int\Phi\,\psi\cdot\nabla_Dp'(R),\nonumber\\
-\int \rho^{-1}\,\psi\cdot\calL_D\psi
&=\int \rho^{-1}\{\mu|\nabla_D\psi|^2+(\mu+\lambda)|\Div_D\psi|^2\}\nonumber\\
&\quad+\mu\sum_i\int D_i(\rho^{-1})\psi\cdot D_i\psi\nonumber\\
&\quad+(\mu+\lambda)\int(\psi\cdot\nabla_D(\rho^{-1}))\Div_D\psi.
\end{align}
By \eqref{profilebounds} and \eqref{phase-bounds}, $|\nabla_Dp'(R)|\le C_\delta e^{-2a|z|}$. Hence
\[
\left|\int\Phi \psi\cdot\nabla_Dp'(R)\right|
\le C_\delta\|e^{-a|z|}\Phi\|_{L^2(\R^3)}\|e^{-a|z|}\psi\|_{L^2(\R^3)}.
\]
Since $\mu+\lambda\ge\mu/3$, we have
\[
\begin{gathered}
\|\nabla_D\psi-\nabla \psi\|_{L^2(\R^3)}\le\|\nabla_y X\|_{L^{\infty}(\R^2)}\|\partial_z\psi\|_{L^2(\R^3)},\\
\int\rho^{-1}\{\mu|\nabla_D\psi|^2+(\mu+\lambda)|\Div_D\psi|^2\}
\ge c\|\nabla \psi\|_{L^2(\R^3)}^2,
\end{gathered}
\]
provided $\|\nabla_y X\|_{L^{\infty}(\R^2)}\le1/2$.

The identity $\rho^{-1}-R^{-1}=R^{-1}(e^{-\Phi}-1)$ and \eqref{bootstrap} give
\begin{equation}\label{qbound}
\norm{\nabla(\rho^{-1}-R^{-1})}_{L^3(\R^3)}+\norm{\nabla^2(\rho^{-1}-R^{-1})}_{L^2(\R^3)}\le C \varepsilon_*.
\end{equation}
Indeed,
\begin{align*}
\nabla(\rho^{-1}-R^{-1})
&=-R^{-1}e^{-\Phi}\nabla\Phi+(R^{-1})'(e^{-\Phi}-1)e_1,\\
\nabla^2(\rho^{-1}-R^{-1})
&=R^{-1}e^{-\Phi}(\nabla\Phi\otimes\nabla\Phi-\nabla^2\Phi)\\
&\quad-(R^{-1})'e^{-\Phi}(e_1\otimes\nabla\Phi+\nabla\Phi\otimes e_1)
+(R^{-1})''(e^{-\Phi}-1)e_1\otimes e_1.
\end{align*}
Now \eqref{qbound} follows from \eqref{bootstrap}, \eqref{profilebounds} and $H^2\hookrightarrow L^\infty\cap W^{1,3}\cap W^{1,4}$.
For $0\le|\beta|\le2$, \eqref{qbound} and $\dot H^1\hookrightarrow L^6$ give
\begin{align*}
 &\int |\nabla_D(\rho^{-1}-R^{-1})|\,|\partial^\beta \psi|\,|\nabla_D\partial^\beta \psi|\\
 &\quad\le C\|\nabla(\rho^{-1}-R^{-1})\|_3
 \|\partial^\beta \psi\|_6\|\nabla\partial^\beta \psi\|_2
 \le C\varepsilon_*\|\nabla\partial^\beta \psi\|_2^2 .
\end{align*}
For the terms in \eqref{principal} involving derivatives of the profile, Young's inequality gives
\[
 \int|\nabla_D(R^{-1})|\,|\psi|\,|\nabla_D\psi|
 \le\epsilon\|\nabla \psi\|_2^2+C_{\delta,\epsilon}\|e^{-a|z|}\psi\|_2^2 .
\]
By Leibniz's rule,
\begin{equation}\label{Dcomm}
[\partial^\beta,D_a]f
=-\sum_{0<\gamma\le\beta}\binom{\beta}{\gamma}
(\partial^\gamma (\partial_{y_a}X))\partial_z\partial^{\beta-\gamma}f,
\qquad [\partial^\beta,D_1]=0.
\end{equation}
For $1\le|\beta|\le2$, we apply \eqref{Dcomm}, \eqref{bootstrap} and \eqref{phase-bounds} to the identity
$[\partial^\beta,D_iD_j]=[\partial^\beta,D_i]D_j+D_i[\partial^\beta,D_j]$. This gives
\begin{gather*}
\norm{[\partial^\beta,\calL_D]\psi}_{L^2(\R^3)}\le C_\kappa \varepsilon_* \norm{\nabla \psi}_{H^2(\R^3)},\\
\sum_{1\le|\beta|\le2}
|\langle \rho^{-1}[\partial^\beta,\calL_D]\psi,\partial^\beta \psi\rangle|
\le C_{\delta,\kappa}\varepsilon_* \norm{\nabla \psi}_{H^2(\R^3)}^2.
\end{gather*}
The highest velocity derivative is $\nabla^3\psi$. For $a,b\in\{2,3\}$, the term $-(\partial_{y_a}\partial_{y_b}X)\partial_z\psi$ in $D_aD_b\psi$ contains two derivatives of the shift. By \eqref{phase-bounds} with $m=4$, for $|\beta|=2$ we have
\[
 \|(\partial^\beta\partial_{y_a}\partial_{y_b}X)\partial_z\psi\|_2
 \le C\kappa^{9/2}\|X\|_{\dot H^{1/2}(\R^2)}\|\partial_z\psi\|_2
 \le C\kappa^{9/2}\varepsilon_*\|\partial_z\psi\|_2 .
\]
For $1\le j,k\le3$, \eqref{qbound} gives
\begin{equation}\label{visccomm}
\begin{aligned}
&|\langle\partial_j(\rho^{-1}-R^{-1})\,\calL_D\partial_k \psi,\partial_j\partial_k \psi\rangle|\\
&\quad\le\norm{\partial_j(\rho^{-1}-R^{-1})}_3\norm{\calL_D\partial_k \psi}_2\norm{\partial_j\partial_k \psi}_6
\le C \varepsilon_* \norm{\nabla \psi}_{H^2}^2,\\
&|\langle\partial_j\partial_k(\rho^{-1}-R^{-1})\,\calL_D\psi,\partial_j\partial_k \psi\rangle|\\
&\quad\le\norm{\partial_j\partial_k(\rho^{-1}-R^{-1})}_2\norm{\calL_D\psi}_3\norm{\partial_j\partial_k \psi}_6
\le C \varepsilon_* \norm{\nabla \psi}_{H^2}^2.
\end{aligned}
\end{equation}
In the decomposition $\partial_k\calL_D\psi=\calL_D\partial_k\psi+[\partial_k,\calL_D]\psi$, the first term is covered by \eqref{visccomm}. For the commutator, \eqref{qbound} and \eqref{Dcomm} give
\begin{align*}
 &|\langle\partial_j(\rho^{-1}-R^{-1})[\partial_k,\calL_D]\psi,\partial_j\partial_k \psi\rangle|\\
 &\quad\le\|\partial_j(\rho^{-1}-R^{-1})\|_{L^3}
 \|[\partial_k,\calL_D]\psi\|_{L^2}\|\partial_j\partial_k \psi\|_{L^6}
 \le C_\kappa\varepsilon_*^2\|\nabla \psi\|_{H^2}^2 .
\end{align*}
Interchanging $j,k$ gives the same bounds. For first derivatives we use H\"older's inequality with exponents $3,2,6$ and \eqref{qbound}. For $1\le|\beta|\le2$, \eqref{profilebounds} yields
\[
\begin{aligned}
&\left|\langle[\partial^\beta,R^{-1}]\calL_D\psi,\partial^\beta \psi\rangle\right|
+\int|\nabla_D(R^{-1})|\,|\partial^\beta \psi|\,|\nabla_D\partial^\beta \psi|\\
&\qquad\le C\bigl(\|(R^{-1})'\|_{L^\infty(\R)}+\|(R^{-1})''\|_{L^\infty(\R)}\bigr)
\|\nabla \psi\|_{H^2(\R^3)}^2
\le C\delta^2\|\nabla \psi\|_{H^2(\R^3)}^2.
\end{aligned}
\]
Here $0<\gamma\le\beta$ implies $\|\partial^{\beta-\gamma}\calL_D\psi\|_2\le C\|\nabla\psi\|_{H^2}$ by \eqref{phase-small}.

For $1\le|\beta|\le2$, the terms with coefficient $p'(R)$ cancel as in \eqref{principal}, except for the term containing $\nabla_Dp'(R)$. By \eqref{phase-bounds}, \eqref{product} and $p'(\rho)-p'(R)=p'(R)(e^{(\Gamma-1)\Phi}-1)\in H^2$,
\[
 \nabla_D\partial^\beta\Phi\in H^{-1},\qquad
 (p'(\rho)-p'(R))\partial^\beta\psi\in H^1\quad\text{a.e.\ in }t.
\]
Using $D_i^*=-D_i$ in the $H^{-1}$--$H^1$ duality pairing gives
\begin{equation}\label{pressure-parts}
\begin{aligned}
 &\bigl\langle\nabla_D\partial^\beta\Phi,\bigl(p'(\rho)-p'(R)\bigr)\partial^\beta \psi\bigr\rangle\\
 &\quad=-\int \bigl(p'(\rho)-p'(R)\bigr)\Div_D\partial^\beta \psi\,\partial^\beta\Phi
 -\int\bigl(\partial^\beta \psi\cdot\nabla_D(p'(\rho)-p'(R))\bigr)\partial^\beta\Phi .
\end{aligned}
\end{equation}
As in \eqref{qbound},
\[
 \|p'(\rho)-p'(R)\|_\infty+\|\nabla(p'(\rho)-p'(R))\|_3
 +\|\nabla^2(p'(\rho)-p'(R))\|_2\le C\varepsilon_* .
\]
By H\"older's inequality, the right-hand side of \eqref{pressure-parts} is bounded by
\begin{align*}
&\|p'(\rho)-p'(R)\|_{L^{\infty}(\R^3)}\|\Div_D\partial^\beta \psi\|_{L^2(\R^3)}\|\partial^\beta\Phi\|_{L^2(\R^3)}\\
&\quad+\|\partial^\beta \psi\|_{L^6(\R^3)}\|\nabla_D(p'(\rho)-p'(R))\|_{L^3(\R^3)}\|\partial^\beta\Phi\|_{L^2(\R^3)}
\le C\varepsilon_*\|\nabla \psi\|_{H^2(\R^3)}\|\nabla\Phi\|_{H^1(\R^3)}.
\end{align*}
When derivatives fall on $p'(\rho)-p'(R)$ but not on the coefficients of $\nabla_D$, the second-order terms paired with $\nabla^2\psi$ are bounded by
\begin{align*}
&C\bigl(\|\nabla(p'(\rho)-p'(R))\|_{L^3(\R^3)}\|\nabla^2\Phi\|_{L^2(\R^3)}\\
&\qquad+\|\nabla^2(p'(\rho)-p'(R))\|_{L^2(\R^3)}\|\nabla\Phi\|_{L^3(\R^3)}\bigr)
\|\nabla^2\psi\|_{L^6(\R^3)}\\
&\quad\le C\varepsilon_*\|\nabla\Phi\|_{H^1(\R^3)}\|\nabla \psi\|_{H^2(\R^3)}.
\end{align*}
For $a=2,3$ and $1\le j,k\le3$, \eqref{Dcomm} gives $[\partial_k,D_a]\Phi=-(\partial_k\partial_{y_a}X)\partial_z\Phi$. By \eqref{bootstrap} and \eqref{phase-bounds},
\[
\begin{aligned}
&\left|\left\langle \partial_j\bigl(p'(\rho)-p'(R)\bigr)
 [\partial_k,D_a]\Phi,\,\partial_j\partial_k \psi_a\right\rangle\right|\\
&\quad\le\|\nabla(p'(\rho)-p'(R))\|_{L^3(\R^3)}
 \|\nabla_y^2X\|_{L^\infty(\R^2)}
 \|\partial_z\Phi\|_{L^2(\R^3)}\|\nabla^2\psi\|_{L^6(\R^3)}\\
&\quad\le C_\kappa\varepsilon_*^2
 \|\nabla\Phi\|_{L^2(\R^3)}\|\nabla \psi\|_{H^2(\R^3)}.
\end{aligned}
\]
The same estimate holds with $j$ and $k$ interchanged. For first derivatives we have
\[
 \|\partial_j(p'(\rho)-p'(R))\|_3\|\nabla_D\Phi\|_2\|\partial_j\psi\|_6
 \le C\varepsilon_*\|\nabla\Phi\|_2\|\nabla\psi\|_{H^1}.
\]
For $1\le|\beta|\le2$, \eqref{profilebounds} gives
\begin{align*}
 &\|[\partial^\beta,p'(R)]\nabla_D\Phi\|_2\|\partial^\beta\psi\|_2
 +\|\nabla_D p'(R)\|_\infty\|\partial^\beta\Phi\|_2\|\partial^\beta\psi\|_2\\
 &\qquad\le C\delta^2(\|\nabla\Phi\|_{H^1}^2+\|\nabla\psi\|_{H^2}^2).
\end{align*}
The zeroth-order pressure term satisfies
\[
 |\langle(p'(\rho)-p'(R))\nabla_D\Phi,\psi\rangle|
 \le C\|\Phi\|_3\|\psi\|_6\|\nabla\Phi\|_2
 \le C\varepsilon_*\|\nabla\Phi\|_2\|\nabla\psi\|_2.
\]
For the commutators with the gradient and divergence, \eqref{Dcomm} and \eqref{phase-bounds} with $m=2,3$ give
\[
 \|[\partial^\beta,\nabla_D]\Phi\|_2+\|[\partial^\beta,\Div_D]\psi\|_2
 \le C_\kappa\varepsilon_*\|\nabla(\Phi,\psi)\|_{H^1},\qquad 1\le|\beta|\le2.
\]

For the transport terms in \eqref{S-identity} we use
\begin{equation}\label{transport-comm}
\begin{aligned}
[\partial^\beta,b\cdot\nabla]f
&=\sum_{0<\gamma\le\beta}\binom{\beta}{\gamma}
(\partial^\gamma b)\cdot\nabla\partial^{\beta-\gamma}f,\\
-\langle b\cdot\nabla\partial^\beta f,\partial^\beta f\rangle
&=\frac12\int(\Div b)|\partial^\beta f|^2.
\end{aligned}
\end{equation}
For the second derivatives in the density equation, we have
\begin{align*}
\int|\nabla \psi||\nabla^2\Phi|^2
&\le C\norm{\nabla \psi}_{L^{\infty}(\R^3)}\norm{\nabla^2\Phi}_{L^2(\R^3)}^2\le C \norm{\nabla \psi}_{H^2(\R^3)} \varepsilon_* \norm{\nabla\Phi}_{H^1(\R^3)},\\
\int|\nabla^2\psi||\nabla\Phi||\nabla^2\Phi|
&\le\norm{\nabla^2\psi}_{L^6(\R^3)}\norm{\nabla\Phi}_{L^3(\R^3)}\norm{\nabla^2\Phi}_{L^2(\R^3)}\le C \norm{\nabla \psi}_{H^2(\R^3)} \varepsilon_* \norm{\nabla\Phi}_{H^1(\R^3)}.
\end{align*}
For the zeroth-order terms we use $\|\nabla\psi\|_2\|\Phi\|_3\|\Phi\|_6\le C\varepsilon_*\|\nabla\psi\|_{H^2}\|\nabla\Phi\|_{H^1}$.
Since $\partial_zX_t=0$,
\[
\Div b=V'+\partial_z\psi_1-\sum_{a=2}^3(\partial_{y_a}X)\partial_z\psi_a+\Div_y\psi_\perp
=V'+\Div_D\psi.
\]
For $f=\Phi,\psi_j$, \eqref{flatten}, the trace inequality and \eqref{phase-bounds} give
\[
 \int_{\R^3}|\nabla_y^2 X_t|\,|\partial_z f|\,|\nabla^2 f|\,dx
 \le \|\nabla_y^2X_t\|_\infty\|\partial_z f\|_2\|\nabla^2 f\|_2
 \le C_{\kappa,\ell}\varepsilon_*\|\nabla f\|_{H^1}^2.
\]
The corresponding term in \eqref{transport-comm} for the velocity satisfies
\[
 \int_{\R^3}|\nabla\psi|\,|\nabla^2\psi|^2\,dx
 \le \|\nabla\psi\|_\infty\|\nabla^2\psi\|_2^2
 \le C\varepsilon_*\|\nabla\psi\|_{H^2}\|\nabla\psi\|_{H^1}.
\]
To estimate $\Div(p'(R)b)=p'(R)\Div b+b_1(p'(R))'$, we use \eqref{profilebounds} in the form
\[
 |V'|+|(p'(R))'|\le\min\{C_\delta e^{-2a|z|},C\delta^2\},
\]
with the first bound for $\beta=0$ and the second for $1\le|\beta|\le2$.

By \eqref{primitive-sources}, \eqref{profilebounds}, \eqref{phase-bounds} and Young's inequality,
\begin{align}\label{source-energy}
&\sum_{|\beta|\le2}
\left(|\langle p'(R)\partial^\beta F_\Phi,\partial^\beta\Phi\rangle|
+|\langle\partial^\beta F_\psi,\partial^\beta \psi\rangle|\right)\nonumber\\
&\quad\le(\epsilon+C\delta^2+C_{\delta,\kappa}\varepsilon_*)
\bigl(\|\nabla\Phi\|_{H^1(\R^3)}^2+\|\nabla \psi\|_{H^2(\R^3)}^2\bigr)\nonumber\\
&\qquad+C_{\delta,\kappa,\epsilon}
\bigl(\|e^{-a|z|}(\Phi,\psi)\|_{L^2(\R^3)}^2+\|X_t\|_{L^2(\R^2)}^2+\|\nabla_y X\|_{L^2(\R^2)}^2\bigr).
\end{align}
For instance, \eqref{profilebounds} yields the following zeroth-order estimates
\begin{align*}
\left|\int_{\R^3}p'(R)\frac{R'}R \psi_1\Phi\,dx\right|
&\le C_\delta\|e^{-a|z|}\psi_1\|_{L^2(\R^3)}
\|e^{-a|z|}\Phi\|_{L^2(\R^3)},\\
\left|\int_{\R^3}V'X_t \psi_1\,dx\right|
&\le\|e^{a|z|}V'\|_{L^2(\R)}
\|X_t\|_{L^2(\R^2)}\|e^{-a|z|}\psi_1\|_{L^2(\R^3)}\\
&\le C_\delta\bigl(\|X_t\|_{L^2(\R^2)}^2
+\|e^{-a|z|}\psi_1\|_{L^2(\R^3)}^2\bigr).
\end{align*}
The other zeroth-order terms are estimated using \eqref{primitive-sources}, \eqref{phase-small} and
$|e^{(\Gamma-1)\Phi}-1|+|e^{-\Phi}-1|\le C|\Phi|$.

For $j,k\in\{1,2,3\}$,
\begin{align*}
&\partial_j\partial_k\left[\bigl(p'(\rho)-p'(R)\bigr)\frac{R'}R\right]\\
&\quad=(\Gamma-1)\frac{p'(R)R'}R e^{(\Gamma-1)\Phi}
\partial_j\partial_k\Phi\\
&\qquad+(\Gamma-1)^2\frac{p'(R)R'}R e^{(\Gamma-1)\Phi}
\partial_j\Phi\,\partial_k\Phi\\
&\qquad+(\Gamma-1)\left(\frac{p'(R)R'}R\right)'e^{(\Gamma-1)\Phi}
\bigl(\delta_{j1}\partial_k\Phi+\delta_{k1}\partial_j\Phi\bigr)\\
&\qquad+\delta_{j1}\delta_{k1}\left(\frac{p'(R)R'}R\right)''
\bigl(e^{(\Gamma-1)\Phi}-1\bigr).
\end{align*}
By \eqref{profilebounds}, \eqref{bootstrap}, $H^1\hookrightarrow L^6$ and $H^2\hookrightarrow W^{1,3}$,
\begin{align*}
&\left\|\partial_j\partial_k\left[\bigl(p'(\rho)-p'(R)\bigr)\frac{R'}R\right]\right\|_{L^2(\R^3)}\\
&\quad\le C\delta^2\bigl(\|\nabla^2\Phi\|_{L^2(\R^3)}
+\|\nabla\Phi\|_{L^3(\R^3)}\|\nabla\Phi\|_{L^6(\R^3)}
+\|\nabla\Phi\|_{L^2(\R^3)}\bigr)\\
&\qquad+C_\delta\|e^{-a|z|}\Phi\|_{L^2(\R^3)}\\
&\quad\le C\delta^2\|\nabla\Phi\|_{H^1(\R^3)}
+C_\delta\|e^{-a|z|}\Phi\|_{L^2(\R^3)}.
\end{align*}
To estimate $(\rho^{-1}-R^{-1})V''=(V''/R)(e^{-\Phi}-1)$, we replace $(p'(R)R'/R,\Gamma-1)$ by $(V''/R,-1)$ above.

For $1\le|\beta|\le2$, \eqref{profilebounds} and $\operatorname{supp}\widehat X_t\subset\{|\eta|\le 2\kappa\}$ give
\begin{align*}
\|\partial^\beta(V'X_t)\|_{L^2(\R^3)}
&=\|V^{(\beta_1+1)}\|_{L^2(\R)}
\|\partial_{y_2}^{\beta_2}\partial_{y_3}^{\beta_3}X_t\|_{L^2(\R^2)}\\
&\le C_{\delta,\kappa}\|X_t\|_{L^2(\R^2)}.
\end{align*}
For $|\beta|=2$, \eqref{phase-bounds} with $m=3$ controls the fourth derivatives of the shift, giving
\[
\begin{aligned}
 \|\rho^{-1}V'\partial^\beta\Delta_yX\|_{L^2(\R^3)}
 &\le \|\rho^{-1}\|_\infty\|V'\|_{L^2(\R)}\|\nabla_y^4X\|_{L^2(\R^2)}\\
 &\le (2\kappa)^3\|\rho^{-1}\|_\infty\|V'\|_{L^2(\R)}
        \|\nabla_y X\|_{L^2(\R^2)} .
\end{aligned}
\]
Taking norms separately in the normal and transverse variables, we obtain from \eqref{phase-bounds} and \eqref{profilebounds}
\begin{align*}
 \|V''\nabla_y X\|_{H^2}+\|(p'(R)R'/R)\nabla_y X\|_{H^2}
 &\le C_{\delta,\kappa}\|\nabla_yX\|_{L^2_y},\\
 \|e^{-a|z|}(\Phi,\psi)\nabla_y^m X\|_2
 &\le C_\delta\|(\Phi,\psi)\|_\infty(2\kappa)^{m-1}\|\nabla_yX\|_{L^2_y}
 \quad(1\le m\le4).
\end{align*}
When derivatives fall on $(\Phi,\psi)$, we use $\|\nabla_y X\|_{W^{3,\infty}}\le C_{\delta,\kappa}\varepsilon_*$. Leibniz's rule in \eqref{primitive-sources} yields
\begin{align*}
&\sum_{1\le|\beta|\le2}
\bigl(\|\partial^\beta F_\Phi\|_{L^2(\R^3)}
+\|\partial^\beta F_\psi\|_{L^2(\R^3)}\bigr)\\
&\quad\le(C\delta^2+C_{\delta,\kappa}\varepsilon_*)
\bigl(\|\nabla\Phi\|_{H^1(\R^3)}+\|\nabla \psi\|_{H^2(\R^3)}\bigr)\\
&\qquad+C_{\delta,\kappa}\bigl(\|e^{-a|z|}(\Phi,\psi)\|_{L^2(\R^3)}
+\|X_t\|_{L^2(\R^2)}+\|\nabla_y X\|_{L^2(\R^2)}\bigr).
\end{align*}
Taking the inner product with $(p'(R)\partial^\beta\Phi,\partial^\beta\psi)$ and applying Young's inequality proves \eqref{source-energy}.
Since $\|\nabla_y X\|_\infty\le1/2$ and $\rho\le2\sup R$,
\[
 \mu\sum_{|\beta|\le2}\int\rho^{-1}|\nabla_D\partial^\beta\psi|^2
 \ge \frac{\mu}{8\sup R}\|\nabla\psi\|_{H^2}^2.
\]
For sufficiently small $\epsilon,\delta,\varepsilon_*$, substitution of \eqref{principal}--\eqref{source-energy} into \eqref{S-identity} gives, with $0<c_\psi\le\mu/(16\sup R)$,
\begin{align}\label{S-new}
S_2'+c_\psi\norm{\nabla \psi}_{H^2(\R^3)}^2
&\le\bigl(\epsilon+C\delta^2+C_{\delta,\kappa}\varepsilon_*\bigr)\norm{\nabla\Phi}_{H^1(\R^3)}^2\nonumber\\
&\quad+C_{\delta,\kappa,\epsilon}\left(\norm{e^{-a|z|}(\Phi,\psi)}_{L^2(\R^3)}^2
+\norm{X_t}_{L^2(\R^2)}^2+\norm{\nabla_y X}_{L^2(\R^2)}^2\right).
\end{align}

To estimate the density gradient we differentiate the cross term in the energy. For $|\beta|\le1$, Proposition~\ref{localexistence} gives
$\partial^\beta\psi\in H^1(0,T;L^2)\cap L^2(0,T;H^1)$ and $\partial^\beta\Phi_t\in L^2(0,T;L^2)$. Mollifying in time and integrating by parts in space, we obtain the identity in $L^1(0,T)$
\[
 \frac d{dt}\langle\partial^\beta\psi,\nabla\partial^\beta\Phi\rangle
 =\langle\partial^\beta\psi_t,\nabla\partial^\beta\Phi\rangle
 -\langle\Div\partial^\beta\psi,\partial^\beta\Phi_t\rangle .
\]
Here $\nabla\partial^\beta\Phi_t\in L^2(0,T;H^{-1})$. By \eqref{primitive-flat},
\begin{align}\label{I-identity}
I_2'={}&\sum_{|\beta|\le1}
\langle\partial^\beta(-b\cdot\nabla \psi-p'(\rho)\nabla_D\Phi+\rho^{-1}\calL_D\psi+F_\psi),
\nabla\partial^\beta\Phi\rangle\nonumber\\
&-\sum_{|\beta|\le1}
\langle\Div\partial^\beta \psi,
\partial^\beta(-b\cdot\nabla\Phi-\Div_D\psi+F_\Phi)\rangle.
\end{align}
For $0<c\le\inf p'(R)$, \eqref{phase-bounds} gives
\begin{align*}
\sum_{|\beta|\le1}\int p'(R)|\nabla\partial^\beta\Phi|^2
&\ge c\|\nabla\Phi\|_{H^1(\R^3)}^2,\\
\sum_{|\beta|\le1}\left|\left\langle p'(R)(\nabla_D-\nabla)\partial^\beta\Phi,
\nabla\partial^\beta\Phi\right\rangle\right|
&\le C\|\nabla_y X\|_{L^{\infty}(\R^2)}\|\nabla\Phi\|_{H^1(\R^3)}^2,\\
\sum_{|\beta|\le1}\left|\left\langle\Div\partial^\beta \psi,\partial^\beta\Div_D\psi\right\rangle\right|
&\le C\|\nabla \psi\|_{H^2(\R^3)}^2.
\end{align*}
By Young's inequality,
\[
 \sum_{|\beta|\le1}|\langle \rho^{-1}\calL_D\partial^\beta \psi,\nabla\partial^\beta\Phi\rangle|
 \le \frac c8\|\nabla\Phi\|_{H^1}^2+C\|\nabla \psi\|_{H^2}^2 .
\]
Here $C$ is independent of $\epsilon$ in \eqref{S-new}. For $1\le j\le3$,
\[
 [\partial_j,\rho^{-1}\calL_D]\psi
 =\partial_j(R^{-1})\calL_D\psi
 +\partial_j(\rho^{-1}-R^{-1})\calL_D\psi
 +\rho^{-1}[\partial_j,\calL_D]\psi .
\]
Using $[\partial_j,D_iD_a]=[\partial_j,D_i]D_a+D_i[\partial_j,D_a]$ together with \eqref{Dcomm}, \eqref{profilebounds}, \eqref{qbound} and \eqref{phase-bounds}, we find
\begin{align*}
 \|\partial_j(R^{-1})\calL_D\psi\|_2
 &\le C\delta^2\|\nabla\psi\|_{H^1},\\
 \|\partial_j(\rho^{-1}-R^{-1})\calL_D\psi\|_2
 &\le C\varepsilon_*\|\calL_D\psi\|_6
 \le C\varepsilon_*\|\nabla\psi\|_{H^2},\\
 \|\rho^{-1}[\partial_j,\calL_D]\psi\|_2
 &\le C_{\delta,\kappa}\varepsilon_*\|\nabla\psi\|_{H^1}.
\end{align*}
Pairing with $\nabla\partial_j\Phi$ yields
\[
 \left|\left\langle[\partial_j,\rho^{-1}\calL_D]\psi,\nabla\partial_j\Phi\right\rangle\right|
 \le (C\delta^2+C_{\delta,\kappa}\varepsilon_*)\|\nabla\psi\|_{H^2}\|\nabla\Phi\|_{H^1}.
\]
For each fixed profile and cutoff, take $\varepsilon_*$ sufficiently small in \eqref{bootstrap} and \eqref{phase-small}. Then, uniformly for weak shocks,
\[
 \|(V-X_t)e_1\|_{W^{1,\infty}}+\|b-(V-X_t)e_1\|_{H^2}\le C.
\]
By \eqref{product}, $\|b\cdot\nabla f\|_{H^1}\le C\|\nabla f\|_{H^1}$ for $f=\Phi,\psi_j$. Hence the transport terms in \eqref{I-identity} satisfy
\begin{equation}\label{cross-transport}
 \|b\cdot\nabla \psi\|_{H^1}\|\nabla\Phi\|_{H^1}
 +\|\Div \psi\|_{H^1}\|b\cdot\nabla\Phi\|_{H^1}
 \le \frac{c}{16}\|\nabla\Phi\|_{H^1}^2+C\|\nabla \psi\|_{H^1}^2 .
\end{equation}
By \eqref{Dcomm}, \eqref{profilebounds} and \eqref{qbound} applied as in \eqref{pressure-parts},
\begin{align*}
 \|[\partial_j,p'(\rho)\nabla_D]\Phi\|_2
 &\le \|\nabla(p'(\rho)-p'(R))\|_3\|\nabla_D\Phi\|_6
 +C\delta^2\|\nabla\Phi\|_2+C\|[\partial_j,\nabla_D]\Phi\|_2\\
 &\le (C\delta^2+C_{\delta,\kappa}\varepsilon_*)\|\nabla\Phi\|_{H^1}.
\end{align*}
For the source terms, Young's inequality gives
\[
 \|F_\psi\|_{H^1}\|\nabla\Phi\|_{H^1}+\|F_\Phi\|_{H^1}\|\Div\psi\|_{H^1}
 \le \tfrac c{16}\|\nabla\Phi\|_{H^1}^2+C\bigl(\|(F_\Phi,F_\psi)\|_{H^1}^2+\|\nabla\psi\|_{H^1}^2\bigr).
\]
Combining \eqref{cross-transport} with the estimates for the source terms in the proof of \eqref{source-energy}, we deduce from \eqref{I-identity} that
\begin{equation}\label{I-new}
\begin{aligned}
 I_2'+c_\Phi\|\nabla\Phi\|_{H^1}^2
 &\le C\|\nabla \psi\|_{H^2}^2\\
 &\quad+(C\delta^2+C_{\delta,\kappa}\varepsilon_*)\bigl(\|\nabla\Phi\|_{H^1}^2+\|\nabla \psi\|_{H^2}^2\bigr)\\
 &\quad+C_{\delta,\kappa}\bigl(\|e^{-a|z|}(\Phi,\psi)\|_2^2+\|X_t\|_2^2+\|\nabla_y X\|_2^2\bigr).
\end{aligned}
\end{equation}
By \eqref{profilebounds} and the bounds on the end states, $c_\psi,c_\Phi$ and the coefficients of $\delta^2$ are uniform for weak shocks. We choose $\theta,\epsilon,\delta,\varepsilon_*$ in this order so that
\begin{gather*}
 \mathcal P_2\ge S_2/2,\qquad \theta C\le c_\psi/4,\qquad \epsilon\le\theta c_\Phi/8,\\
 C(1+\theta)\delta^2\le\tfrac18\min(c_\psi,\theta c_\Phi),\qquad
 C_{\delta,\kappa}(1+\theta)\varepsilon_*\le\tfrac18\min(c_\psi,\theta c_\Phi).
\end{gather*}
Here $C$ in $\theta C$ is the first constant on the right of \eqref{I-new}, and $\varepsilon_*$ depends on the profile and cutoff. Adding $\theta$ times \eqref{I-new} to \eqref{S-new} gives \eqref{energy-final}.
\end{proof}

Since $X(0)=0$, $\mathcal P_2(0)\le C\|w_0\|_{H^2}^2$. Absorbing the gradient terms on the right of \eqref{energy-final} and integrating in time, we obtain
\begin{equation}\label{energy-integrated}
\begin{aligned}
&\sup_{t\le T}\|(\Phi,\psi)\|_{H^2}^2
+\int_0^T\bigl(\|\nabla\Phi\|_{H^1}^2+\|\nabla \psi\|_{H^2}^2\bigr)\,dt\\
&\quad\le C\|w_0\|_{H^2}^2
 +C\int_0^T\bigl(\|e^{-a|z|}(\Phi,\psi)\|_2^2+\|X_t\|_2^2+\|\nabla_y X\|_2^2\bigr)\,dt .
\end{aligned}
\end{equation}

\Needspace{10\baselineskip}

\subsection{A priori estimates and global existence}\label{sec:mainproof}
\begin{proposition}[A priori estimates]\label{apriori}
Fix the shock profile and the cutoff function. Let $(\Phi,\psi,X)$ be a solution satisfying \eqref{bootstrap} on $[0,T]$, with $X(0)=0$. For $\varepsilon_*>0$ sufficiently small,
\begin{align}\label{aprioriestimate}
&\sup_{t\le T}\left(\norm{(\Phi,\psi)}_{H^2(\R^3)}^2+\norm{X}_{\dot H^{1/2}(\R^2)}^2\right)\nonumber\\
&\quad+\int_0^T\left(\norm{\nabla\Phi}_{H^1(\R^3)}^2+\norm{\nabla \psi}_{H^2(\R^3)}^2
+\norm{e^{-a|z|}(\Phi,\psi)}_{L^2(\R^3)}^2\right)dt\nonumber\\
&\quad+\int_0^T\left(\norm{X_t}_{L^2(\R^2)}^2+\norm{\nabla_y X}_{L^2(\R^2)}^2\right)dt
\le C\norm{(\rho_0-R,u_0-Ve_1)}_{H^2(\R^3)}^2,
\end{align}
where $C$ and $\varepsilon_*$ are independent of $T$.
\end{proposition}
\begin{proof}
Plancherel's theorem and $2ab\le a^2+b^2$ give
\begin{equation}\label{phaseenergy}
\frac d{dt}\norm{X}_{\dot H^{1/2}(\R^2)}^2
=2\Re\langle|D_y|X,X_t\rangle
\le\norm{\nabla_y X}_{L^2(\R^2)}^2+\norm{X_t}_{L^2(\R^2)}^2.
\end{equation}
\par\Needspace{5\baselineskip}
\noindent
Let $\mathcal X(T)$ denote the left-hand side of \eqref{aprioriestimate}. It is finite by Proposition~\ref{localexistence} and \eqref{phase-bounds}. By \eqref{bootstrap} and Lemma~\ref{velocity-form},
\[
 |r|=R|e^\Phi-1|\sim|\Phi|,\qquad
 A_0G=\Div\mathcal F-(0,\partial_t(r\psi))
\]
where $\mathcal F$ is given by \eqref{flux}. For the boundary terms at $t=0,T$ in \eqref{LF}, we use
\[
 \sup_{0\le t\le T}\|(r\psi)(t)\|_2^2
 \le\sup_{0\le t\le T}\|r(t)\|_\infty^2\sup_{0\le t\le T}\|\psi(t)\|_2^2
 \le C\varepsilon_*^2\mathcal X(T).
\]
We estimate $(\Phi_t,\psi_t)$ in $L^2$ by \eqref{primitive-flat} as in Lemma~\ref{fluxbound}. Squaring \eqref{fluxestimate} and integrating yields
\begin{equation}\label{source-time}
 \sup_{0\le t\le T}\|(r\psi)(t)\|_2^2+
 \int_0^T\left(\|\mathcal F\|_{H^1}^2+\|r\psi\|_2^2+\|\partial_t(r\psi)\|_2^2\right)dt
 \le C\varepsilon_*^2\mathcal X(T).
\end{equation}
Proposition~\ref{localexistence} and $\operatorname{supp}\mathcal F_y X\subset\{|\eta|\le2\kappa\}$ give
\[
 w-\bar U'X\in C([0,T];H^2),\quad X\in C([0,T];H^1),\quad X_t\in L^2(0,T;L^2).
\]
By \eqref{full} of Proposition~\ref{observation}, \eqref{velocity-flux} and \eqref{source-time},
\begin{align}\label{observation-nonlinear}
&\int_0^T\left(\norm{e^{-a|z|}(\Phi,\psi)}_{L^2(\R^3)}^2
+\norm{X_t}_{L^2(\R^2)}^2+\norm{\nabla_y X}_{L^2(\R^2)}^2\right)dt\nonumber\\
&\qquad\le C\norm{w_0}_{H^2(\R^3)}^2+C\varepsilon_*^2\mathcal X(T).
\end{align}
We integrate \eqref{phaseenergy} with $X(0)=0$ and add \eqref{energy-integrated}. By \eqref{observation-nonlinear},
\begin{equation}\label{closure}
\mathcal X(T)\le C\norm{w_0}_{H^2(\R^3)}^2+C\varepsilon_*^2\mathcal X(T).
\end{equation}
Fix the profile as in Lemmas~\ref{spectral} and~\ref{nonlinear-energy}, then choose $a,\kappa,\chi,\ell,\varrho_0$. By Lemmas~\ref{fluxbound} and~\ref{nonlinear-energy}, the constant in \eqref{closure} is independent of $T$ and $\varepsilon_*$. Hence
\[
 C\varepsilon_*^2\le\tfrac12\quad\Longrightarrow\quad
 \mathcal X(T)\le2C\|w_0\|_{H^2}^2 .
\]
\end{proof}

\Needspace{15\baselineskip}
\begin{proposition}[Global existence]\label{quantitative}
Fix a viscous shock profile of sufficiently small amplitude satisfying \eqref{profile}--\eqref{lax} and choose $a,\kappa,\chi,\ell$ as in Section~\ref{sec:results}. In the moving shock frame with $X(0)=0$, assume $\|(\rho_0-R,u_0-Ve_1)\|_{H^2}\le\varepsilon_0$ with $\varepsilon_0$ sufficiently small. Then \eqref{NS} coupled with \eqref{flatten} admits a unique global strong solution with density bounded away from zero and $X\in C^1([0,\infty);L^2(\R^2))$. This solution satisfies
\begin{align}\label{mainenergy}
 &\sup_{t\ge0}\left(\|(\rho,u)(t)-\bar U(z-X(t,y))\|_{H^2}^2
       +\|X(t)\|_{\dot H^{1/2}}^2\right)\nonumber\\
 &\quad+\int_0^\infty\!\left(\|\nabla(\rho-R(z-X))\|_{H^1}^2
       +\|\nabla(u-V(z-X)e_1)\|_{H^2}^2\right)dt\nonumber\\
 &\quad+\int_0^\infty\!\left(\|e^{-a|z|}(r,\psi)\|_2^2
      +\|X_t\|_2^2+\|\nabla_y X\|_2^2\right)dt
 \le C\|(\rho_0-R,u_0-Ve_1)\|_{H^2}^2 .
\end{align}
Here $C$ and $\varepsilon_0$ may depend on the profile and the fixed parameters.
\end{proposition}
\begin{proof}
We follow the continuation argument of \cite[Section~3.3]{WW}. Choose $\varepsilon_*$ as in Proposition~\ref{apriori} so that $\varepsilon_*/2$ satisfies the smallness condition in Proposition~\ref{localexistence}. Since $\inf R>0$, the chain rule in $H^2$ and \eqref{flatten} give, for sufficiently small $\varepsilon_0$,
\[
 \|(\Phi,\psi)(0)\|_{H^2}
 =\|(\log(\rho_0/R),\psi_0)\|_{H^2}\le C\|w_0\|_{H^2}\le C\varepsilon_0\le\varepsilon_*/2 .
\]
Proposition~\ref{localexistence} gives \eqref{bootstrap} for small $T$. As long as \eqref{bootstrap} holds, \eqref{aprioriestimate} and $8C\varepsilon_0^2\le\varepsilon_*^2$ imply
\[
\sup_{t\le T}\bigl(\|(\Phi,\psi)(t)\|_{H^2(\R^3)}+\|X(t)\|_{\dot H^{1/2}(\R^2)}\bigr)^2
\le2C\|w_0\|_{H^2(\R^3)}^2\le\varepsilon_*^2/4.
\]
By continuity this holds throughout the maximal interval of existence. For every finite $T$ in this interval,
\[
 X(T)\in L^2_y,\qquad \operatorname{supp}\mathcal F_y X(T)\subset\{|\eta|\le2\kappa\}
 \quad\text{(Lemma~\ref{phase-estimates})}.
\]
Proposition~\ref{localexistence} extends the solution uniquely by a time independent of $T$ and $\|X(T)\|_2$. Hence the solution is global and $\widetilde\rho=Re^\Phi\ge(\inf R)e^{-C\varepsilon_*}>0$.

Since $r=R(e^\Phi-1)$ and $\|\nabla\Phi\|_4^2\le\|\nabla\Phi\|_3\|\nabla\Phi\|_6\lesssim\varepsilon_*\|\nabla\Phi\|_{H^1}$, \eqref{profilebounds} yields
\[
 \|r\|_{H^2}\le C\|\Phi\|_{H^2},\qquad
 \|\nabla r\|_{H^1}\le C\bigl(\|\nabla\Phi\|_{H^1}+\|e^{-a|z|}\Phi\|_2\bigr).
\]
By \eqref{flatten} and \eqref{phase-bounds},
\[
 (\rho,u)(t,z,y)-\bar U(z-X)=w(t,z-X,y),\qquad
 \|\nabla_yX\|_{W^{2,\infty}}\le C_\kappa\varepsilon_* .
\]
Under the change of variables $z\mapsto z-X(t,y)$, the Jacobian is one and the spatial derivatives become $D_i$. Hence
\[
 \|\nabla[w(t,z-X,y)]\|_{H^1}\le C\|\nabla w(t)\|_{H^1},\qquad
 \|\nabla[\psi(t,z-X,y)]\|_{H^2}\le C\|\nabla \psi(t)\|_{H^2}.
\]
Letting $T\to\infty$ in \eqref{aprioriestimate} proves \eqref{mainenergy}. For $T<\infty$, \eqref{phase-bounds} and $X(0)=0$ give
\[
 \sup_{t\le T}\|X(t)\|_{H^3(\R^2)}\le C_\kappa\sqrt{T}\,\|X_t\|_{L^2(0,T;L^2(\R^2))}.
\]
The composition estimates in Appendix~\ref{app:local} therefore give
\[
 \sup_{t\le T}\|(\rho-R,u-Ve_1)(t)\|_{H^2}\le C(1+\sqrt{T})\|w_0\|_{H^2},\qquad T<\infty .
\]
\end{proof}

\Needspace{9\baselineskip}
\subsection{Time-asymptotic stability}\label{sec:asymptotic}
At $t=0$, $z=-x_1$ and the normal velocity perturbation changes sign. Hence $\|w_0\|_{H^2}$ equals the left-hand side of \eqref{data}. Proposition~\ref{quantitative} gives a unique global strong solution with density bounded away from zero. Returning to the original coordinates with shift $-X$, we obtain \eqref{shifted-regularity} and the uniform $H^2$ bound from \eqref{mainenergy} and Appendix~\ref{app:local}.

\noindent\textit{Decay of the perturbation.}
For the first limit in \eqref{decay}, we deduce from \eqref{primitive-flat} that
\begin{align}\label{timebound}
\norm{(\Phi_t,\psi_t)}_{H^1(\R^3)}
&\le C_{\delta,\kappa}\Bigl(\norm{\nabla\Phi}_{H^1(\R^3)}+\norm{\nabla \psi}_{H^2(\R^3)}
+\norm{e^{-a|z|}(\Phi,\psi)}_{L^2(\R^3)}\nonumber\\
&\hspace{36mm}+\norm{X_t}_{L^2(\R^2)}+\norm{\nabla_y X}_{L^2(\R^2)}\Bigr).
\end{align}
Indeed, \eqref{bootstrap} and \eqref{phase-small} give, uniformly in time,
\[
 \|(p'(R),R^{-1},V-X_t)\|_{W^{1,\infty}}
 +\|(p'(\rho)-p'(R),\rho^{-1}-R^{-1},b-(V-X_t)e_1)\|_{H^2}
 \le C_{\delta,\kappa}.
\]
Expanding $D_i$ and using \eqref{product} and \eqref{phase-bounds}, we obtain
\begin{align*}
\|b\cdot\nabla(\Phi,\psi)\|_{H^1(\R^3)}+\|\Div_D \psi\|_{H^1(\R^3)}
&\le C_{\delta,\kappa}\|\nabla(\Phi,\psi)\|_{H^1(\R^3)},\\*
\|p'(\rho)\nabla_D\Phi\|_{H^1(\R^3)}
&\le C_{\delta,\kappa}\|\nabla\Phi\|_{H^1(\R^3)},\\*
\|\rho^{-1}\calL_D\psi\|_{H^1(\R^3)}
&\le C_{\delta,\kappa}\|\nabla \psi\|_{H^2(\R^3)},\\
\|(F_\Phi,F_\psi)\|_{H^1(\R^3)}
&\le C_{\delta,\kappa}\bigl(\|e^{-a|z|}(\Phi,\psi)\|_{L^2(\R^3)}+\|\nabla(\Phi,\psi)\|_{H^1(\R^3)}\\
&\hspace{28mm}+\|X_t\|_{L^2(\R^2)}+\|\nabla_y X\|_{L^2(\R^2)}\bigr).
\end{align*}
For the pressure term we used
\[
 \nabla p'(\rho)=p''(\rho)(e^\Phi R'e_1+\rho\nabla\Phi),\qquad
 \|\nabla\Phi\|_3\|\nabla_D\Phi\|_6\le C_{\delta,\kappa}\varepsilon_*\|\nabla\Phi\|_{H^1}.
\]
The estimate for $(F_\Phi,F_\psi)$ follows from \eqref{primitive-sources} and \eqref{profilebounds}.

By \eqref{aprioriestimate}, \eqref{mainenergy} and \eqref{timebound},
\[
 \nabla(\Phi,\psi),\ \nabla(\Phi_t,\psi_t)\in L^2(0,\infty;L^2_x),
 \qquad \nabla_y X,\ X_t\in L^2(0,\infty;L^2_y).
\]
Choose $T_j\uparrow\infty$ with $\|\nabla(\Phi,\psi)(T_j)\|_2+\|\nabla_yX(T_j)\|_2\to0$. As in \cite[Eq.~(4.67)]{WW}, we integrate from $t$ to $T_j$ and let $j\to\infty$ to obtain
\begin{align*}
 \|\nabla(\Phi,\psi)(t)\|_2^2
 &=-2\Re\int_t^\infty\!\langle\nabla(\Phi,\psi),\nabla(\Phi_t,\psi_t)\rangle\,ds\\
 &\le 2\|\nabla(\Phi,\psi)\|_{L^2(t,\infty;L^2_x)}
       \|\nabla(\Phi_t,\psi_t)\|_{L^2(t,\infty;L^2_x)}\longrightarrow0 .
\end{align*}
The Gagliardo--Nirenberg inequality and \eqref{aprioriestimate} give
\[
 \|(\Phi,\psi)(t)\|_\infty
 \le C\|\nabla(\Phi,\psi)(t)\|_2^{1/2}\|\nabla^2(\Phi,\psi)(t)\|_2^{1/2}\longrightarrow0 .
\]

\noindent\textit{Decay of the shift function.}
We first prove the $\dot H^{1/2}$ decay in the \hyperref[comparison]{remark after Theorem~\ref*{main}}. Since $X\in C^1([0,\infty);L^2_y)$ and $\operatorname{supp}\mathcal F_yX\subset\{|\eta|\le2\kappa\}$, we may integrate the identity in \eqref{phaseenergy} over $[t,T_j]$ with $|\eta|\ge h>0$. Thus
\[
\begin{aligned}
 \int_{|\eta|\ge h}|\eta|\,|(\mathcal F_y X)(t,\eta)|^2\,d\eta
 &\le\int_{|\eta|\ge h}|\eta|\,|(\mathcal F_y X)(T_j,\eta)|^2\,d\eta
    +2\int_t^{T_j}\|\nabla_yX(s)\|_2\|X_t(s)\|_2\,ds\\
 &\le h^{-1}\|\nabla_yX(T_j)\|_2^2+2\int_t^{T_j}\|\nabla_yX(s)\|_2\|X_t(s)\|_2\,ds .
\end{aligned}
\]
Let $j\to\infty$ first and then $h\downarrow0$. By monotone convergence and the Cauchy--Schwarz inequality,
\begin{equation}\label{phase-decay}
 \|X(t)\|_{\dot H^{1/2}(\R^2)}^2
 \le 2\|\nabla_yX\|_{L^2(t,\infty;L^2_y)}
       \|X_t\|_{L^2(t,\infty;L^2_y)}
 \longrightarrow0 \qquad (t\to\infty).
\end{equation}
By \eqref{flatten}, Lemma~\ref{phase-estimates} and the trace inequality,
\[
 \|X_t(t)\|_{L^2_y}
 \le (2\kappa)^{3/2}\|X(t)\|_{\dot H^{1/2}(\R^2)}
 +|\ell|\bigl(2\|\psi_1(t)\|_2\|\partial_z\psi_1(t)\|_2\bigr)^{1/2}
 \longrightarrow0 .
\]
Consequently, by \eqref{phase-bounds} and \eqref{flatten},
\[
 \|X(t)\|_\infty+\|X_t(t)\|_\infty\le C_\kappa\big(\|X(t)\|_{\dot H^{1/2}}+\|X_t(t)\|_2\big)\to0,\qquad
 \|(r,\psi)(t)\|_\infty\lesssim\|(\Phi,\psi)(t)\|_\infty\to0 .
\]
Since $-(z-X)=x_1-\sigma t+X$, the change of sign of the shift gives \eqref{decay}. The mean value theorem then yields \eqref{prescribed-decay}.\hfill$\square$

\Needspace{14\baselineskip}
\section{Proof of Theorem~\ref{fixed-obstruction}}\label{sec:corproof}
We compare the solution with different translates of the shock on disjoint transverse disks.

\subsection{Construction of the initial data}\label{sec:cor-data}
Fix $0<\varepsilon\ll1$ and $\varphi\in C_c^\infty(B_3(0))$ on $\R^2$ with $\mathbf1_{B_2(0)}\le\varphi\le1$. For $j\ge1$ set $L_j=4^j$, $y_j=(6L_j,0)$, $h_j=\varepsilon jL_j^{-3/2}$ and
\[
 h(y)=\sum_{j\ge1}h_j\varphi\big((y-y_j)/L_j\big),\qquad
 (\rho_0,u_0)(x)=(\rho^s,u^s)(x_1-h(y)).
\]
For $i<j$, $|y_i-y_j|=6(L_j-L_i)>3(L_j+L_i)$. Thus the supports are disjoint, the sum is locally finite and $h=h_j$ on $B_{2L_j}(y_j)$. For $0\le m\le3$,
\[
 \|\nabla_y^m h\|_2^2\le C_m\sum_j h_j^2 L_j^{2-2m}
 \le C_m\varepsilon^2\sum_j j^2 L_j^{-1},\qquad
 \|\nabla_y^m h\|_\infty\le C_m\varepsilon .
\]
For $f\in\{\rho^s,u_1^s\}$, the chain rule and \eqref{profilebounds} give
\begin{align*}
 f(x_1-h)-f(x_1)&=-h\int_0^1f'(x_1-\theta h)\,d\theta,\\
 \|f(x_1-h)-f(x_1)\|_{H^2(\R^3)}
 &\le C\big(\|h\|_{H^2_y}+\|\nabla_y h\|_{L^4_y}^2\big)\le C\varepsilon .
\end{align*}
For $g_j=\mathbf1_{B_{3L_j}(y_j)}(y)\big(f(x_1-h(y))-f(x_1)\big)$, Lemma~\ref{profile-estimates} gives
\[
 |g_j(x)|\le C h_j e^{-c|x_1|}\mathbf1_{B_{3L_j}(y_j)}(y),\qquad
 \|g_j\|_2\le C h_j L_j .
\]
Integrating $\partial_{x_1}|\zeta|^4$ and using Sobolev's inequality, we have for $\zeta\in C_c^\infty(\R^3)$
\[
 \sup_{x_1}\|\zeta(x_1,\cdot)\|_{L^4_y}^4
 \le 4\|\zeta\|_6^3\|\partial_{x_1}\zeta\|_2
 \le C\|\nabla\zeta\|_2^4 .
\]
Thus $\|g_j\|_{\dot H^{-1}}\lesssim\|g_j\|_{L^1_{x_1}L^{4/3}_y}\lesssim h_jL_j^{3/2}$ by duality. For $0<\alpha<1$, interpolation gives
\[
 \sum_j\|g_j\|_{\dot H^{-\alpha}}
 \le\sum_j\|g_j\|_2^{1-\alpha}\|g_j\|_{\dot H^{-1}}^\alpha
 \le C\varepsilon\sum_j j L_j^{-(1-\alpha)/2}
 \le C_\alpha\varepsilon .
\]
As $\sum_jg_j=f(x_1-h(y))-f(x_1)$ in $L^2$, the two limits agree in $\mathcal D^\prime$.

Since $(\rho^s)'<0$, $\rho_0-\rho^s\ge0$ everywhere and $\rho_0-\rho^s\ge ch_j$ on $[-1,1]\times B_{L_j}(y_j)$ by Lemma~\ref{profile-estimates}. For $0\le\zeta\in C_c^\infty(\R^3)$ equal to one on $[-1,1]\times B_1(0)$,
\[
 \left\langle\rho_0-\rho^s,\zeta\left(\frac{x_1}{L_j},\frac{y-y_j}{L_j}\right)\right\rangle
 \ge c h_jL_j^2=c\varepsilon jL_j^{1/2}.
\]
Dividing by the $L^\infty$ or $\dot H^1$ norm of the test function, $\|\zeta\|_\infty$ or $L_j^{1/2}\|\nabla\zeta\|_2$, gives a divergent lower bound in both cases. Thus $\rho_0-\rho^s\notin L^1\cup\dot H^{-1}$.

\Needspace{8\baselineskip}
\subsection{A weighted relative entropy estimate}\label{sec:cor-entropy}
Fix $\varepsilon>0$ so that \eqref{data} holds. For each $j$, the traveling wave $(r,v)=(\rho^s,u^s)(x_1-\sigma t-h_j)$ agrees with the initial data on $\R\times B_{2L_j}(y_j)$ at $t=0$. By Theorem~\ref{main} and $H^2\hookrightarrow L^\infty$, $0<c\le\rho,r\le C$ and $|u|+|v|\le C$ uniformly in $j,t$. Hence
\[
 e=\tfrac12\rho |u-v|^2+
 \frac{p(\rho)-p(r)-p'(r)(\rho-r)}{\Gamma-1}
 \sim |\rho-r|^2+|u-v|^2 .
\]
By the continuity equation for $r$ and the momentum equations,
\begin{align*}
 (\partial_t+u\cdot\nabla)r
 &=-r\Div v+(u-v)\cdot\nabla r,\\*
 \rho(\partial_t+u\cdot\nabla)(u-v)
 &=\calL(u-v)-\nabla(p(\rho)-p(r))\\
 &\quad-\rho\big((u-v)\cdot\nabla\big)v
 -\frac{\rho-r}{r}\big(\calL v-\nabla p(r)\big).
\end{align*}
The continuity equation and $rp''(r)=(\Gamma-1)p'(r)$ give
\begin{align*}
 &\partial_t\big(e-\tfrac12\rho|u-v|^2\big)+\Div\big(u(e-\tfrac12\rho|u-v|^2)\big)\\
 &\qquad=-(p(\rho)-p(r))\Div u
   +(\rho-r)p'(r)\Div v-\frac{\rho-r}{r}(u-v)\cdot\nabla p(r).
\end{align*}
Testing the equation for $u-v$ against $u-v$ and adding the two identities yields
\begin{align*}
 &\partial_t e+\Div\big(ue+(p(\rho)-p(r))(u-v)\big)\\
 &\quad=(u-v)\cdot\calL(u-v)-\rho\big((u-v)\cdot\nabla v\big)\cdot(u-v)\\
 &\qquad-\frac{\rho-r}{r}(u-v)\cdot\calL v
 -\big(p(\rho)-p(r)-p'(r)(\rho-r)\big)\Div v .
\end{align*}
Let $\omega_j(y)=\exp(-\sqrt{1+|y-y_j|^2})$. By \eqref{profilebounds}, the relative entropy flux and the last three terms on the right are bounded in absolute value by $Ce$. Since $|\nabla\omega_j|\le\omega_j$ and $\mu+\lambda>0$, integration by parts gives
\[
 \int_{\R^3}\omega_j (u-v)\cdot\calL(u-v)\,dx
 \le -\tfrac{\mu}{2}\int_{\R^3}\omega_j|\nabla(u-v)|^2\,dx
      + C\int_{\R^3}\omega_j|u-v|^2\,dx .
\]
The boundary terms vanish as the cutoff radius tends to infinity since $\omega_j\in L^1_y$, the difference of translates lies in $L^\infty_tH^2_{x_1}$ and the perturbation of the prescribed profile lies in $C([0,T];H^2_x)$ for finite $T$. Thus
\[
 \frac{d}{dt}\int_{\R^3}\omega_j e\,dx+\frac{\mu}{2}\int_{\R^3}\omega_j|\nabla(u-v)|^2\,dx
 \le C\int_{\R^3}\omega_j e\,dx .
\]
At $t=0$ we have $e=0$ on $\R\times B_{2L_j}(y_j)$. For $f\in\{\rho^s,u_1^s\}$, the bound $\|f(\cdot-h)-f(\cdot-h_j)\|_{L^2_{x_1}}\le|h-h_j|\|f'\|_2$ gives
\[
 \int_{\R^3}\omega_j e(0)\,dx
 \le C\int_{|y-y_j|\ge2L_j}\omega_j|h-h_j|^2\,dy
 \le Ce^{-2L_j}\big(\|h\|_2^2+(1+L_j)h_j^2\big).
\]
Gronwall's inequality gives
\begin{equation}\label{weighted-comparison}
 \int_{\R^3}\omega_j e(t)\,dx\le e^{Ct}\int_{\R^3}\omega_j e(0)\,dx
 \le C\varepsilon^2 e^{Ct-2L_j}.
\end{equation}
Take $b>0$ with $Cb\le1/2$ in \eqref{weighted-comparison}. For $t\le bL_j$, $\omega_j\ge e^{-L_j-1}$ on $B_{L_j}(y_j)$ gives
\begin{equation}\label{disk-comparison}
 \|(\rho-r,u-v)(t)\|_{L^2(\R\times B_{L_j}(y_j))}^2
 \le C\varepsilon^2 e^{-L_j/2}.
\end{equation}

\Needspace{10\baselineskip}
\subsection{Lower bounds for the normal derivatives}\label{sec:cor-lower}
For $(g,f)=(\rho,\rho^s)$ or $(u_1,u_1^s)$, integration by parts in $x_1$ and Taylor's formula give
\begin{align*}
 &\big\langle\partial_{x_1}(g-f(x_1-\sigma t)),f''(x_1-\sigma t)\big\rangle\\
 &\quad=\big\langle f'(\cdot-h_j)-f',f''\big\rangle-\big\langle g-f(x_1-\sigma t-h_j),f'''(x_1-\sigma t)\big\rangle\\
 &\quad=-h_j\|f''\|_2^2+O(h_j^2)
   -\big\langle g-f(x_1-\sigma t-h_j),f'''(x_1-\sigma t)\big\rangle .
\end{align*}
Since $\|f''\|_2>0$ and $f'''\in L^2$, the Cauchy--Schwarz inequality gives, for large $j$ and a.e.\ $y$,
\[
 \|\partial_{x_1}(g-f(x_1-\sigma t))\|_{L^2_{x_1}}^2
 \ge c h_j^2-C\|g-f(x_1-\sigma t-h_j)\|_{L^2_{x_1}}^2 .
\]
By \eqref{disk-comparison}, integration over $[0,bL_j]\times B_{L_j}(y_j)$ gives
\[
 \int_0^{bL_j}\!\|\partial_{x_1}(g-f(x_1-\sigma t))\|_{L^2(\R^3)}^2\,dt
 \ge c h_j^2 L_j^3-C\varepsilon^2 L_j e^{-L_j/2}
 \longrightarrow\infty ,
\]
since $h_j^2L_j^3=\varepsilon^2j^2\to\infty$ for fixed $\varepsilon>0$. This proves both assertions in \eqref{fixed-divergence}.

If $X$ satisfies \eqref{shifted-regularity} and belongs to $L^2_{t,y}$, then translation in $x_1$ gives
\[
\begin{aligned}
 &\|\partial_{x_1}(g-f(x_1-\sigma t))\|_{L^2_{t,x}}\\
 &\quad\le \|\partial_{x_1}(g-f(x_1-\sigma t-X))\|_{L^2_{t,x}}
        +\|f'(x_1-\sigma t-X)-f'(x_1-\sigma t)\|_{L^2_{t,x}}\\
 &\quad\le \|\partial_{x_1}(g-f(x_1-\sigma t-X))\|_{L^2_{t,x}}
        +\|f''\|_{L^2(\R)}\|X\|_{L^2_{t,y}}<\infty,
\end{aligned}
\]
contrary to \eqref{fixed-divergence}. Thus every $X$ satisfying \eqref{shifted-regularity} lies outside $L^2_{t,y}$.\hfill$\square$

\Needspace{12\baselineskip}
\appendix
\section{Auxiliary results}\label{app:aux}
\subsection{Basic estimates}\label{app:basic}
The following estimates for the viscous shock profile are those of \cite[Lemma~2.1 and Remark~2.2]{WW} in the coordinates of \eqref{profile}.
\begin{lemma}\label{profile-estimates}
Let $(R,V)$ be the viscous shock profile satisfying \eqref{profile}--\eqref{lax}. Then $V'<0$, $R'>0$ and
\begin{equation}\label{profilebounds}
|V'|\le C\delta^2,\qquad
|R^{(m)}|+|V^{(m)}|\le C_m\delta^{m-1}|V'|\quad(m\ge1).
\end{equation}
The derivatives of $R$ and $V$ decay exponentially at a rate comparable to $\delta$.
\end{lemma}
\begin{proof}
Integrating \eqref{profile} from $-\infty$ to $z$ yields
\begin{equation}\label{profilefirst}
\nu V'=\sigma_*(V-V_-)+p(\sigma_*/V)-p(R_-).
\end{equation}
The right-hand side vanishes at $V_\pm$ and
$\frac{d^2}{dV^2}p(\sigma_*/V)=\Gamma(\Gamma+1)p(\sigma_*/V)/V^2\sim1$.
Taylor's theorem gives
\[
c(V_--V)(V-V_+)\le-\sigma_*(V-V_-)-p(\sigma_*/V)+p(R_-)
\le C(V_--V)(V-V_+)
\]
for $V_+<V<V_-$.
Thus, by \eqref{profilefirst},
\[
V'<0,\qquad R'=-\frac RVV'>0,\qquad
|V'|\le C(V_--V)(V-V_+)\le C\delta^2.
\]
Differentiating \eqref{profilefirst} yields
\[
\nu V''=\left(\sigma_*-\frac RVp'(R)\right)V',\qquad
\left|\sigma_*-\frac RVp'(R)\right|\le C\delta.
\]
The last bound follows from \eqref{lax}, the mean value theorem and $RV=\sigma_*$. Since $\inf V>0$, successive differentiation of \eqref{profilefirst} and $R=\sigma_*/V$ gives \eqref{profilebounds} by induction.
By $V_--V(0)=V(0)-V_+=\delta/(2\sigma_*)$ and monotonicity,
\begin{align*}
z\ge0:&\quad (V-V_+)'\le-c\delta(V-V_+)
\quad\Longrightarrow\quad 0<V-V_+\le\frac{\delta}{2\sigma_*}e^{-c\delta z},\\
z\le0:&\quad (V_--V)'\ge c\delta(V_--V)
\quad\Longrightarrow\quad 0<V_--V\le\frac{\delta}{2\sigma_*}e^{c\delta z}.
\end{align*}
Hence \eqref{profilefirst} and \eqref{profilebounds} yield
\[
|V'|\le C\delta^2e^{-c\delta|z|},\qquad
|R^{(m)}|+|V^{(m)}|\le C_m\delta^{m+1}e^{-c\delta|z|},\quad m\ge1.
\]
\end{proof}

For $f\in\mathcal S(\R^n)$, we use
\[
\widehat f(\xi)=\mathcal Ff(\xi)=(2\pi)^{-n/2}\int_{\R^n}e^{-ix\cdot\xi}f(x)\,dx,
\qquad \|\widehat f\|_{L^2(\R^n)}=\|f\|_{L^2(\R^n)}.
\]
Thus $\mathcal F^{-1}f(\xi)=\widehat f(-\xi)$, $\mathcal F(|D|f)(\xi)=|\xi|\widehat f(\xi)$ and $\mathcal F_y(\chi(D_y)f)=\chi\mathcal F_yf$.
For $m\in\mathbb N_0$, $s\in\R$, set
\[
\norm{f}_{H^m(\R^n)}^2=\sum_{|\beta|\le m}\norm{\partial^\beta f}_{L^2(\R^n)}^2,
\qquad \norm{f}_{\dot H^s(\R^n)}^2=\int_{\R^n} |\xi|^{2s}|\widehat f(\xi)|^2\,d\xi.
\]
We take homogeneous Sobolev spaces modulo polynomials. We write $\nabla^m f$ for the tensor of all $m$th derivatives and $\langle\cdot,\cdot\rangle$ for the $L^2$ inner product or the Sobolev duality pairing, linear in the first argument.

\Needspace{6\baselineskip}
\begin{lemma}\label{product-lemma}
Let $f\in W^{1,\infty}(\R^3)$, $g\in H^2(\R^3)$ and $h\in H^1(\R^3)$. Then
\begin{equation}\label{product}
 \|(f+g)h\|_{H^1}\le C\bigl(\|f\|_{W^{1,\infty}}+\|g\|_{H^2}\bigr)\|h\|_{H^1}.
\end{equation}
\end{lemma}
\begin{proof}
By Leibniz's rule and H\"older's inequality,
\[
\|(f+g)h\|_{H^1}
 \le(\|f\|_\infty+\|g\|_\infty)\|h\|_{H^1}
 +\|\nabla f\|_\infty\|h\|_2+\|\nabla g\|_3\|h\|_6 .
\]
The result follows from $\|g\|_\infty+\|\nabla g\|_3\le C\|g\|_{H^2}$ and $\|h\|_6\le C\|\nabla h\|_2$.
\end{proof}
\Needspace{10\baselineskip}
\begin{lemma}\label{phase-estimates}
Let $X$ solve the shift equation in \eqref{flatten} with $X(0)\in L^2(\R^2)\cap\dot H^{1/2}(\R^2)$ satisfying
$\operatorname{supp}\widehat X(0)\subset\{|\eta|\le2\kappa\}$.
Then $\operatorname{supp}\widehat X(t)\subset\{|\eta|\le2\kappa\}$ and for every integer $m\ge0$,
\begin{equation}\label{phase-bounds}
\begin{aligned}
\norm{\nabla_y^mX}_{L^{\infty}(\R^2)}&\le C_m\kappa^{m+1/2}\norm{X}_{\dot H^{1/2}(\R^2)},\\
\norm{X_t}_{W^{m,\infty}(\R^2)}&\le C_{\kappa,m}\norm{X_t}_{L^2(\R^2)},\\
\norm{\nabla_y^{m+1}X}_{L^2(\R^2)}&\le(2\kappa)^m\norm{\nabla_y X}_{L^2(\R^2)}.
\end{aligned}
\end{equation}
In addition,
\begin{equation}\label{phase-small}
\norm{X_t}_{W^{m,\infty}(\R^2)}+\norm{\nabla_y X}_{W^{m,\infty}(\R^2)}
\le C_{\delta,\kappa,m}(\norm{(\Phi,\psi)}_{H^2(\R^3)}+\norm{X}_{\dot H^{1/2}(\R^2)}).
\end{equation}
\end{lemma}
\begin{proof}

By \eqref{flatten},
\[
\widehat X(t,\eta)=e^{-t|\eta|^2}\widehat X(0,\eta)
-\ell\chi(\eta)\int_0^t e^{-(t-s)|\eta|^2}\widehat{\psi_1(s,0,\cdot)}(\eta)\,ds.
\]
Thus $\operatorname{supp}(\widehat X,\widehat{X_t})\subset\{|\eta|\le2\kappa\}$. By the Cauchy--Schwarz inequality,
\[
\|\nabla_y^mX\|_{L^{\infty}(\R^2)}
\le C\int_{|\eta|\le2\kappa}|\eta|^m|\widehat X|\,d\eta
\le C\left(\int_{|\eta|\le2\kappa}|\eta|^{2m-1}\,d\eta\right)^{1/2}
\|X\|_{\dot H^{1/2}(\R^2)}.
\]
Since $\int_{|\eta|\le2\kappa}|\eta|^{2m-1}\,d\eta=2\pi(2\kappa)^{2m+1}/(2m+1)$, the first bound follows. Likewise,
\[
\|\nabla_y^jX_t\|_{L^\infty(\R^2)}
\le C_j\kappa^{j+1}\|X_t\|_{L^2(\R^2)},\qquad 0\le j\le m.
\]
Summing over $j$ gives the second estimate. The last bound in \eqref{phase-bounds} follows from $|\eta|^{m+1}\le(2\kappa)^m|\eta|$ on the support. By \eqref{flatten} and the trace theorem,
\[
\|X_t\|_{L^2(\R^2)}
\le\|\Delta_y X\|_{L^2(\R^2)}+|\ell|\|\psi_1(t,0,\cdot)\|_{L^2(\R^2)}
\le(2\kappa)^{3/2}\|X\|_{\dot H^{1/2}(\R^2)}+C|\ell|\|\psi\|_{H^1(\R^3)}.
\]
Combining this inequality with \eqref{phase-bounds} proves \eqref{phase-small}.
\end{proof}

\Needspace{7\baselineskip}
\begin{lemma}\label{hardy}
Fix $\gamma>0$ and $k\ge0$. Suppose that $\tau\mapsto r(\gamma+i\tau,k)$ belongs to $C^1(I;\C)$ on an interval $I$, with $\Re r>0$ and $\partial_\tau\Im r\ge c_0>0$ on $I$.
Then, for every $g\in L^2(0,\infty)$ independent of $\tau$,
\begin{equation}\label{Hardy}
\int_I\left|\int_0^\infty e^{-r(\gamma+i\tau,k)x}g(x)\,dx\right|^2d\tau
\le Cc_0^{-1}\norm g_{L^2(0,\infty)}^2.
\end{equation}
\end{lemma}
\begin{proof}
Extend $g$ by zero to $x<0$. For $r=u+i\xi$,
\[
\int_0^\infty e^{-(u+i\xi)x}g(x)\,dx
=\sqrt{2\pi}\,\mathcal F(e^{-u|x|}g)(\xi)
=\sqrt{2\pi}\left(\frac{u}{\pi(u^2+|\cdot|^2)}*\widehat g\right)(\xi).
\]
The maximal function estimate for the Poisson integral gives
\[
\left|\int_0^\infty e^{-(u+i\xi)x}g(x)\,dx\right|
\le C\mathcal M(\widehat g)(\xi),\qquad u>0,
\]
where $\mathcal M$ is the Hardy--Littlewood maximal operator.
The change of variables $\xi=\Im r$ gives $d\tau/d\xi\le c_0^{-1}$. By the $L^2$ maximal inequality and Plancherel's theorem,
\begin{align*}
\int_I\left|\int_0^\infty e^{-r(\gamma+i\tau,k)x}g(x)\,dx\right|^2d\tau
&\le \frac C{c_0}\int_{\R}|\mathcal M(\widehat g)(\xi)|^2\,d\xi\\
&\le \frac C{c_0}\|\widehat g\|_{L^2(\R)}^2
=\frac C{c_0}\|g\|_{L^2(0,\infty)}^2.
\end{align*}

\end{proof}

\Needspace{12\baselineskip}
\subsection{Local existence}\label{app:local}
\begin{proposition}[Local existence]\label{localexistence}
Assume that the shock strength $\delta$ is sufficiently small.
Let $(\Phi_0,\psi_0)\in H^2(\R^3)$ and $X_0\in L^2(\R^2)\cap\dot H^{1/2}(\R^2)$ with $\operatorname{supp}\widehat X_0\subset\{|\eta|\le2\kappa\}$.
If $\|(\Phi_0,\psi_0)\|_{H^2}+\|X_0\|_{\dot H^{1/2}}$ is sufficiently small, then for some $T>0$ the system \eqref{primitive-flat}, coupled to the shift equation in \eqref{flatten} with $X(0)=X_0$, admits a unique solution satisfying
\begin{gather*}
(\Phi,\psi)\in C([0,T];H^2(\R^3)),\qquad \psi\in L^2(0,T;H^3(\R^3)),\qquad
(\Phi_t,\psi_t)\in L^2(0,T;H^1(\R^3)),\\
X\in C([0,T];L^2(\R^2)\cap\dot H^{1/2}(\R^2)),\qquad X_t\in C([0,T];L^2(\R^2)).
\end{gather*}
The solution can be continued as long as $\norm{(\Phi,\psi)}_{H^2(\R^3)}+\norm{X}_{\dot H^{1/2}(\R^2)}$ remains sufficiently small.
Under this condition the existence time is uniform and independent of the $L^2(\R^2)$ norm of the shift.
\end{proposition}
\begin{proof}
For $n>2\kappa$, let $J_n=\mathbf1_{\{|\xi|\le n\}}(D_x)$.
Fourier truncation gives the approximate system
\begin{equation}\label{local-approximation}
\left\{
\begin{aligned}
&\partial_t\Phi^n
=J_n(-b^n\cdot\nabla\Phi^n-\Div_{D^n}\psi^n+F_\Phi^n),\\
&\partial_t\psi^n
=J_n\bigl(-b^n\cdot\nabla \psi^n-p'(\rho^n)\nabla_{D^n}\Phi^n\\
&\hspace{20mm}+(\rho^n)^{-1}\calL_{D^n}\psi^n+F_\psi^n\bigr),\\
&\partial_t X^n-\Delta_y X^n
=-\chi(D_y)\ell \psi_1^n(t,0,y),\\
&(\Phi^n,\psi^n,X^n)|_{t=0}=(J_n\Phi_0,J_n\psi_0,X_0).
\end{aligned}
\right.
\end{equation}
Here $\rho^n=Re^{\Phi^n}$ and $b^n,D^n,F_\Phi^n,F_\psi^n$ are given by \eqref{primitive-flat}--\eqref{primitive-sources}, with $X_t^n$ determined by the third equation. The Fourier support conditions give
\[
\|\nabla(\Phi^n,\psi^n)\|_2\le n\|(\Phi^n,\psi^n)\|_2,\quad
\|\psi_1^n(t,0,\cdot)\|_{L_y^2}\le(2n)^{1/2}\|\psi^n\|_2,\quad
\|\nabla_y X^n\|_2\le2\kappa\|X^n\|_2 .
\]
By Bernstein's inequality the right-hand side is locally Lipschitz on the subspace determined by these Fourier supports. Picard's theorem gives a local solution.
For $f=\Phi^n$ or $\psi^n$ and $|\beta|\le2$, $J_nf=f$, $J_n^*=J_n$ and $[J_n,\partial_j]=0$ imply
\[
\begin{aligned}
\langle\partial^\beta J_nF,\partial^\beta f\rangle
&=\langle\partial^\beta F,J_n\partial^\beta f\rangle
=\langle\partial^\beta F,\partial^\beta f\rangle,\\
\|J_nF\|_{H^1(\R^3)}&\le\|F\|_{H^1(\R^3)}.
\end{aligned}
\]
Here $F$ denotes the right-hand side before projection. We omit the superscript $n$ and assume \eqref{bootstrap}.

For $R_*$ as in Lemma~\ref{spectral}, use $\rho^{-1}=R^{-1}e^{-\Phi}$, \eqref{phase-bounds} and $\kappa\le1$ to obtain
\begin{align}\label{localvisc}
&\norm{(\rho^{-1}-R_*^{-1})\calL \psi}_{H^1(\R^3)}
+\norm{\rho^{-1}(\calL_D-\calL)\psi}_{H^1(\R^3)}\nonumber\\
&\qquad\le C\left(\delta+\norm{(\Phi,\psi)}_{H^2(\R^3)}+\norm{X}_{\dot H^{1/2}(\R^2)}\right)\norm{\psi}_{H^3(\R^3)}.
\end{align}
By \eqref{primitive-sources}, \eqref{profilebounds} and \eqref{phase-bounds},
\[
\|(F_\Phi,F_\psi)\|_{H^2(\R^3)}\le C_{\delta,\kappa}
\bigl(\|(\Phi,\psi)\|_{H^2(\R^3)}+\|X\|_{\dot H^{1/2}(\R^2)}\bigr).
\]
In each product we estimate the profile derivative in $L^2_z$, one derivative of the shift in $L_y^2$ and the others in $L_y^\infty$. The Fourier support of the shift and the trace inequality give
\[
\begin{aligned}
 \|\nabla_y^jX\|_{L^2(\R^2)}
 &\le (2\kappa)^{j-1/2}\|X\|_{\dot H^{1/2}(\R^2)},\qquad j\ge1,\\
 \|X_t\|_{L^2(\R^2)}
 &\le (2\kappa)^{3/2}\|X\|_{\dot H^{1/2}(\R^2)}
       +C|\ell|\|\psi\|_{H^1(\R^3)} .
\end{aligned}
\]
Indeed, $|\eta|^{2j}\le(2\kappa)^{2j-1}|\eta|$ on $\operatorname{supp}\widehat X$.
For the transport equation, \eqref{transport-comm}, \eqref{phase-small} and Sobolev embedding give
\[
\sum_{|\beta|\le2}\norm{[\partial^\beta,b\cdot\nabla]\Phi}_{L^2(\R^3)}
\le \bigl(C_{\delta,\kappa}+C\|\nabla \psi\|_{H^2(\R^3)}\bigr)\|\Phi\|_{H^2(\R^3)}.
\]
For the terms of highest order we use
\[
\begin{gathered}
\|\nabla^2\psi\|_{L^6(\R^3)}\|\nabla\Phi\|_{L^3(\R^3)}\le C\|\psi\|_{H^3(\R^3)}\|\Phi\|_{H^2(\R^3)},\\
\int_0^T\|\Div_D\psi\|_{H^2(\R^3)}\,dt\le C\sqrt T\,\|\psi\|_{L^2(0,T;H^3(\R^3))}.
\end{gathered}
\]
The coefficients are bounded by \eqref{phase-small} and \eqref{profilebounds}.

By \eqref{phaseenergy},
\begin{align}\label{localphase}
\left|\frac d{dt}\norm{X}_{\dot H^{1/2}(\R^2)}^2\right|
&\le\norm{X_t}_{L^2(\R^2)}^2+\norm{\nabla_y X}_{L^2(\R^2)}^2\nonumber\\
&\le C_{\delta,\kappa}\left(\norm{(\Phi,\psi)}_{H^2(\R^3)}^2+\norm{X}_{\dot H^{1/2}(\R^2)}^2\right).
\end{align}
The symbol of $-R_*^{-1}\calL$ has eigenvalues $\mu|\xi|^2/R_*$ and $\nu|\xi|^2/R_*$. The $H^2$ energy estimate for the velocity equation and \eqref{localvisc} give, for $0<T\le1$,
\begin{align*}
&\|\psi\|_{L^\infty(0,T;H^2(\R^3))}+\|\psi\|_{L^2(0,T;H^3(\R^3))}\\
&\quad\le C\|\psi(0)\|_{H^2(\R^3)}
+C\|\psi_t-R_*^{-1}\calL \psi\|_{L^2(0,T;H^1(\R^3))}\\
&\quad\le C\|\psi(0)\|_{H^2(\R^3)}
+C_{\delta,\kappa}T^{1/2}
\sup_{t\le T}(\|(\Phi,\psi)(t)\|_{H^2(\R^3)}+\|X(t)\|_{\dot H^{1/2}(\R^2)})\\
&\qquad+C\left(\delta+\sup_{t\le T}(\|(\Phi,\psi)(t)\|_{H^2(\R^3)}+\|X(t)\|_{\dot H^{1/2}(\R^2)})\right)
\|\psi\|_{L^2(0,T;H^3(\R^3))}.
\end{align*}
By Appendix~\ref{app:basic}, $\|\nabla\psi\|_{H^2}^2\le3\|\psi\|_{H^3}^2$, so
\[
\int_0^T\|\nabla \psi\|_{H^2(\R^3)}\,dt
\le T^{1/2}\|\nabla \psi\|_{L^2(0,T;H^2(\R^3))}
\le \sqrt{3}\, T^{1/2}\|\psi\|_{L^2(0,T;H^3(\R^3))}.
\]
Applying Gronwall's inequality to the transport equation with the above commutator estimate gives
\begin{align*}
\sup_{t\le T}\|\Phi(t)\|_{H^2(\R^3)}
&\le C\exp\!\bigl\{C_{\delta,\kappa}T+CT^{1/2}\|\psi\|_{L^2(0,T;H^3(\R^3))}\bigr\}\\
&\quad\times\Bigl[\|\Phi(0)\|_{H^2(\R^3)}+T^{1/2}\|\psi\|_{L^2(0,T;H^3(\R^3))}\\*
&\hspace{20mm}+C_{\delta,\kappa}T\sup_{t\le T}
\bigl(\|(\Phi,\psi)(t)\|_{H^2(\R^3)}+\|X(t)\|_{\dot H^{1/2}(\R^2)}\bigr)\Bigr].
\end{align*}
Choose $\delta$ and $\varepsilon_*$ so that $C(\delta+\varepsilon_*)\le1/2$. For $0<t\le1$ such that \eqref{bootstrap} holds on $[0,t]$, we absorb the last term in the velocity estimate. Since $\|J_n\psi_0\|_{H^2}\le\|\psi_0\|_{H^2}$, we obtain
\[
 \|\psi^n\|_{L^\infty(0,t;H^2)}+\|\psi^n\|_{L^2(0,t;H^3)}
 \le C\|\psi_0\|_{H^2}+C_{\delta,\kappa}\sqrt t\,\varepsilon_* .
\]
For $\|\psi_0\|_{H^2}\le\varepsilon_*$, the exponent in the estimate for $\Phi^n$ is bounded by $C_{\delta,\kappa}t+C\sqrt t\,\varepsilon_*$. Choose $0<T\le1$, independently of $n$ and $\|X_0\|_2$, so that
\[
 C_{\delta,\kappa}T+C\sqrt T\,\varepsilon_*\le\log 2,\qquad C_{\delta,\kappa}\sqrt T\le\tfrac14 .
\]
Combining the preceding estimates with \eqref{localphase} gives, for $t\le T$ and sufficiently small initial data,
\[
\begin{aligned}
 &\sup_{0\le s\le t}\left(\|(\Phi^n,\psi^n)(s)\|_{H^2}+\|X^n(s)\|_{\dot H^{1/2}}\right)\\
 &\qquad\le C\left(\|(\Phi_0,\psi_0)\|_{H^2}+\|X_0\|_{\dot H^{1/2}}\right)
  +C_{\delta,\kappa}\sqrt t\,\varepsilon_*\le\tfrac12\varepsilon_* .
\end{aligned}
\]
Since $\|X^n(t)\|_2\le\|X_0\|_2+\int_0^t\|X_t^n(s)\|_2\,ds$, the approximate solutions of \eqref{local-approximation} extend to $[0,T]$ and satisfy
\[
\sup_n\left\{\|(\Phi^n,\psi^n)\|_{L^\infty(0,T;H^2(\R^3))}
+\|\psi^n\|_{L^2(0,T;H^3(\R^3))}
+\|(\partial_t\Phi^n,\partial_t\psi^n)\|_{L^2(0,T;H^1(\R^3))}\right\}<\infty.
\]
For the time derivatives we use \eqref{product}, \eqref{localvisc} and $\|J_n\|_{H^1\to H^1}\le1$ in \eqref{local-approximation}, together with
\[
((V-X_t)e_1,p'(R))\in W^{1,\infty},\qquad
(b-(V-X_t)e_1,p'(\rho)-p'(R))\in H^2
\]
uniformly in $n,t$. By \eqref{localphase} and the shift equation, $X^n$ is bounded in $W^{1,\infty}(0,T;L^2_y)$, with only $\|X^n\|_{L^\infty(0,T;L^2_y)}$ depending on $\|X_0\|_2$.
By local compactness, interpolation and the Fourier support of the shifts, we may extract a subsequence such that for $0<\epsilon<1/2$,
\begin{gather*}
(\Phi^n,\psi^n)\longrightarrow(\Phi,\psi)
\quad\text{in }C([0,T];H^{2-\epsilon}_{\rm loc}(\R^3)),\\
\psi^n\rightharpoonup \psi\quad\text{in }L^2(0,T;H^3(\R^3)),\\
X^n\longrightarrow X\quad\text{in }C([0,T];H^m_{\rm loc}(\R^2))
\quad(m\ge0).
\end{gather*}

The trace theorem gives, on each disk $B_M\subset\R^2$,
\[
\begin{gathered}
(\psi_1^n-\psi_1)(t,0,\cdot)\longrightarrow0
\quad\text{in }L^2(0,T;L^2(B_M)),\\
\sup_n\|\psi_1^n(t,0,\cdot)\|_{L^2(0,T;L^2(\R^2))}<\infty.
\end{gathered}
\]
For $M>2A$ split the convolution with $(2\pi)^{-1}\mathcal F_y^{-1}\chi\in\mathcal S(\R^2)$ into integrals over $B_M$ and its complement. For any $N>0$,
\begin{align}\label{local-trace-limit}
&\|\chi(D_y)[(\psi_1^n-\psi_1)(t,0,\cdot)]\|_{L^2(0,T;L^2(B_A))}\nonumber\\
&\quad\le C\|(\psi_1^n-\psi_1)(t,0,\cdot)\|_{L^2(0,T;L^2(B_M))}
\nonumber\\*
&\qquad+C_{A,N}M^{-N}\|(\psi_1^n-\psi_1)(t,0,\cdot)\|_{L^2(0,T;L^2(\R^2))}.
\end{align}
Let $n\to\infty$ and then $M\to\infty$ in \eqref{local-trace-limit}. The same estimate holds for derivatives of the kernel. Thus \eqref{local-approximation} yields
\[
\partial_t X^n\to\partial_t X\quad\text{in }L^2(0,T;H^m_{\rm loc}(\R^2)),\qquad m\ge0 .
\]
Since $J_n$ is self-adjoint, we transfer it to the test functions. We use $J_n\to I$ strongly on $L^2$ and the uniform $L^2$ bounds before projection. The viscous coefficients converge locally uniformly and $\nabla^2\psi^n\rightharpoonup\nabla^2\psi$ in $L^2$. Thus the limit solves \eqref{primitive-flat} and the shift equation in \eqref{flatten} with $(\Phi,\psi,X)(0)=(\Phi_0,\psi_0,X_0)$ and satisfies the same bounds by weak lower semicontinuity. At each $t$, local convergence and the uniform $L^2_y$ bound give $X^n(t)\rightharpoonup X(t)$ in $L^2_y$, hence $\operatorname{supp}\widehat X(t)\subset\{|\eta|\le2\kappa\}$.
For the velocity, interpolation gives
\[
\psi\in L^2(0,T;H^3(\R^3)),\quad \psi_t\in L^2(0,T;H^1(\R^3))
\quad\Longrightarrow\quad \psi\in C([0,T];H^2(\R^3)).
\]
Since $\Phi_t\in L^2(0,T;H^1)$ and $\Phi\in L^\infty(0,T;H^2)$, $\Phi$ is weakly continuous in $H^2$. By $\psi\in L^1(0,T;H^3)$ and \eqref{phase-bounds}--\eqref{phase-small},
\[
b\in L^1(0,T;W^{1,\infty}(\R^3)),\qquad F_\Phi-\Div_D\psi\in L^1(0,T;H^2(\R^3)).
\]
For $|\beta|\le2$, \eqref{transport-comm} gives
\[
(\partial_t+b\cdot\nabla)\partial^\beta\Phi
=\partial^\beta(F_\Phi-\Div_D\psi)-[\partial^\beta,b\cdot\nabla]\Phi
\in L^1(0,T;L^2).
\]
After spatial mollification, integration by parts bounds the $L^2$ norm of the commutator by $C\|\nabla b\|_\infty\|\partial^\beta\Phi\|_2\in L^1(0,T)$. By density the commutator tends to zero in $L^2$ for a.e.\ $t$. Dominated convergence in the integrated energy identity gives continuity of $\|\Phi(t)\|_{H^2}$, hence $\Phi\in C([0,T];H^2)$.
Since $\psi_1(t,0,\cdot)\in C([0,T];L^2_y)$, the support condition and \eqref{flatten} give $X\in C([0,T];L^2_y\cap\dot H_y^{1/2})$, $X_t\in C([0,T];L^2_y)$. Only derivatives of $X$ enter \eqref{localvisc}--\eqref{localphase}, so $T$ is independent of $\|X_0\|_2$.

To return to the original spatial coordinates in the shock frame, we use
\[
\norm{X(t)}_{L^2(\R^2)}\le\norm{X(0)}_{L^2(\R^2)}+\sqrt t\,\norm{X_t}_{L^2(0,t;L^2(\R^2))}.
\]
By the Fourier support condition, $X\in C([0,T];H_y^m)$ for all $m\ge0$. The maps $(z,y)\mapsto(z\pm X(y),y)$ have unit Jacobian and bounded derivatives through order two, hence preserve $H^2$. Moreover,
\[
R(z-X(y))-R(z)=-X(y)\int_0^1R'(z-\theta X(y))\,d\theta.
\]
By translation invariance of $L_z^2$ and the chain rule,
\begin{align*}
\|R(z-X)-R(z)\|_{L^2(\R^3)}&\le\|R'\|_{L^2(\R)}\|X\|_{L^2(\R^2)},\\
\partial_{y_a}R(z-X)&=-R'(z-X)\partial_{y_a}X,\\
\partial_{y_a}\partial_{y_b}R(z-X)
&=R''(z-X)\partial_{y_a}X\partial_{y_b}X
-R'(z-X)\partial_{y_a}\partial_{y_b}X.
\end{align*}
The same formulas hold for $V$ and for the normal derivatives of both profiles. Applying \eqref{profilebounds} and \eqref{phase-bounds} at two times gives continuity in $H^2$ of the differences of translates. Continuity of the compositions follows by density of $C_c^\infty$.

For the velocity we have
\[
u(t,z,y)-V(z)e_1
=\psi(t,z-X(t,y),y)
+\bigl(V(z-X(t,y))-V(z)\bigr)e_1.
\]
By the chain rule,
\begin{align*}
|\nabla_y^3[V(z-X)]|
&\le C\bigl(|V'(z-X)||\nabla_y^3 X|+|V''(z-X)||\nabla_y^2 X||\nabla_y X|\\
&\hspace{25mm}+|V^{(3)}(z-X)||\nabla_y X|^3\bigr).
\end{align*}
For $0\le j\le3$,
\[
\|V^{(j)}(z-X)-V^{(j)}(z)\|_{L^2(\R^3)}
\le\|V^{(j+1)}\|_{L^2(\R)}\|X\|_{L^2(\R^2)}.
\]
For mixed derivatives we replace $V$ by its normal derivatives. By \eqref{profilebounds}, \eqref{phase-bounds} and smallness of $\|X\|_{\dot H^{1/2}}$,
\begin{align*}
\|\psi(t,z-X,y)\|_{H^3(\R^3)}&\le C_{\delta,\kappa}\|\psi(t)\|_{H^3(\R^3)},\\
\|V(z-X)-V(z)\|_{H^3(\R^3)}&\le C_{\delta,\kappa}\|X(t)\|_{L^2(\R^2)}.
\end{align*}
Here $\|\partial_y^\beta X\|_2\le(2\kappa)^{|\beta|}\|X\|_2$ for one factor, and \eqref{phase-bounds} controls the others in $L^\infty$. Hence
\begin{align*}
\|u-Ve_1\|_{L^2(0,T;H^3(\R^3))}
\le C_{\delta,\kappa}\bigl(&\|\psi\|_{L^2(0,T;H^3(\R^3))}
+\sqrt T\,\|X(0)\|_{L^2(\R^2)}\\
&+T\|X_t\|_{L^2(0,T;L^2(\R^2))}\bigr)<\infty.
\end{align*}

To prove uniqueness, let $(\rho_i,u_i)$, $i=1,2$, solve \eqref{NS} in the class preceding Theorem~\ref{main}, with identical data in the unshifted frame. Subtraction gives
\begin{equation}\label{uniqueness-equations}
\left\{
\begin{aligned}
&(\partial_t+u_1\cdot\nabla)(\log\rho_1-\log\rho_2)+\Div(u_1-u_2)\\
&\qquad=-(u_1-u_2)\cdot\nabla\log\rho_2,\\[2pt]
&(\partial_t+u_1\cdot\nabla)(u_1-u_2)
+p'(\rho_1)\nabla(\log\rho_1-\log\rho_2)-\rho_1^{-1}\calL(u_1-u_2)\\
&\qquad=-(u_1-u_2)\cdot\nabla u_2
-(p'(\rho_1)-p'(\rho_2))\nabla\log\rho_2\\
&\qquad\quad+(\rho_1^{-1}-\rho_2^{-1})\calL u_2.
\end{aligned}
\right.
\end{equation}
We test the first equation with $\rho_1p'(\rho_1)(\log\rho_1-\log\rho_2)$ and the second with $\rho_1(u_1-u_2)$. The continuity equation gives
\[
(\partial_t+u_1\cdot\nabla)(\rho_1p'(\rho_1))
+\rho_1p'(\rho_1)\Div u_1
=-\rho_1^2p''(\rho_1)\Div u_1.
\]
Hence differentiating the weights contributes at most $C\|\nabla u_1\|_\infty\|\log\rho_1-\log\rho_2\|_2^2$. Integration by parts cancels the acoustic terms except for the derivative of the weight, which satisfies
$|\nabla(\rho_1p'(\rho_1))|\le C(|R'|+|\nabla(\rho_1-R)|)$, with $R'\in L^\infty$, $\nabla(\rho_1-R)\in L^3$.
By $\rho_1(\rho_1^{-1}-\rho_2^{-1})=1-e^{\log\rho_1-\log\rho_2}$, H\"older's inequality with exponents $(2,3,6)$ and $\dot H^1\hookrightarrow L^6$,
\begin{align*}
&\left|\int\rho_1(\rho_1^{-1}-\rho_2^{-1})\calL u_2\cdot(u_1-u_2)\right|\\
&\quad\le\varepsilon\norm{\nabla(u_1-u_2)}_{L^2(\R^3)}^2
+C_\varepsilon\norm{\calL(u_2-Ve_1)}_{L^3(\R^3)}^2\norm{\log\rho_1-\log\rho_2}_{L^2(\R^3)}^2\\
&\qquad+C\norm{(\log\rho_1-\log\rho_2,u_1-u_2)}_{L^2(\R^3)}^2.
\end{align*}
Here $\calL(Ve_1)=\nu V''e_1\in L^\infty$ by \eqref{profilebounds}. In \eqref{uniqueness-equations} we use
\[
 \nabla\log\rho_2=\rho_2^{-1}R'e_1+\rho_2^{-1}\nabla(\rho_2-R).
\]
Since $|p'(\rho_1)-p'(\rho_2)|\le C|\log\rho_1-\log\rho_2|$, H\"older's inequality with exponents $(3,6,2)$ and $\dot H^1\hookrightarrow L^6$ give
\begin{align*}
&C\int|\nabla\log\rho_2|\,|u_1-u_2|\,|\log\rho_1-\log\rho_2|\\
&\quad\le\varepsilon\|\nabla(u_1-u_2)\|_2^2
+C_\varepsilon(1+\|\nabla(\rho_2-R)\|_3^2)
\|(\log\rho_1-\log\rho_2,u_1-u_2)\|_2^2 .
\end{align*}
Using $\|\nabla u_i\|_\infty\le\|V'\|_\infty+\|\nabla(u_i-Ve_1)\|_\infty$ and absorbing the terms with coefficient $\varepsilon$, we obtain
\begin{align*}
&\frac d{dt}\int\bigl\{\rho_1p'(\rho_1)|\log\rho_1-\log\rho_2|^2
+\rho_1|u_1-u_2|^2\bigr\}\,dx+c\|\nabla(u_1-u_2)\|_{L^2(\R^3)}^2\\
&\quad\le C\left[1+\sum_{i=1}^2\left(\|\nabla(u_i-Ve_1)\|_{L^{\infty}(\R^3)}
+\|\calL(u_i-Ve_1)\|_{L^3(\R^3)}^2+\|\nabla(\rho_i-R)\|_{L^3(\R^3)}^2\right)\right]\\
&\qquad\times\|(\log\rho_1-\log\rho_2,u_1-u_2)\|_{L^2(\R^3)}^2.
\end{align*}
By $H^3\hookrightarrow W^{1,\infty}\cap W^{2,3}$ and $H^2\hookrightarrow W^{1,3}$,
\[
\nabla(u_i-Ve_1)\in L^2(0,T;L^\infty),\quad
\calL(u_i-Ve_1)\in L^2(0,T;L^3),\quad
\nabla(\rho_i-R)\in L^\infty(0,T;L^3).
\]
Both weights are comparable to one. Gronwall's inequality yields $(\rho_1,u_1)=(\rho_2,u_2)$.

Let $X,\widetilde X$ solve the shift equation in \eqref{flatten} for the same $u,X_0$. Then $\|V(X)-V(\widetilde X)\|_2\le\|V'\|_\infty\|X-\widetilde X\|_2$, and
\begin{align*}
&\|(u-Ve_1)(X(y),y)-(u-Ve_1)(\widetilde X(y),y)\|_{L^2(\R^2)}\\
&\quad\le\|X-\widetilde X\|_{L^\infty(\R^2)}
\int_0^1\|\partial_z(u-Ve_1)(\widetilde X+\theta(X-\widetilde X),y)\|_{L^2(\R^2)}\,d\theta\\
&\quad\le C_\kappa\|u-Ve_1\|_{H^2(\R^3)}\|X-\widetilde X\|_{L^2(\R^2)}.
\end{align*}
Here $H^1_z\hookrightarrow L^\infty_z$ and $\|X-\widetilde X\|_\infty\le C_\kappa\|X-\widetilde X\|_2$ by the Fourier support condition. Testing the difference of the two equations against $X-\widetilde X$ gives
\[
\tfrac12\tfrac d{dt}\|X-\widetilde X\|_2^2+\|\nabla_y(X-\widetilde X)\|_2^2
\le C_{\delta,\kappa}(1+\|u-Ve_1\|_{H^2})\|X-\widetilde X\|_2^2.
\]
Hence $X=\widetilde X$ by Gronwall's inequality.
\end{proof}

\Needspace{22\baselineskip}
\phantomsection

\section*{Statements and Declarations}
\addcontentsline{toc}{section}{Statements and Declarations}
\begingroup
\small
\titlespacing*{\subsection}{0pt}{1.2ex plus .2ex minus .1ex}{.45ex}
\subsection*{Acknowledgement}
This work was supported by the National Natural Science Foundation of China
(Grant Nos.~12661017, 12661048, 12561034) and the Jiangxi Province Natural Science
Foundation (Grant Nos.~2052BAC250004, 2052BAC200146).

\subsection*{Data Availability}
Data sharing is not applicable to this article since no datasets were generated or analyzed in this study.

\subsection*{Conflicts of Interest}
The authors declare that there is no conflict of interest.

\subsection*{Declaration of AI Assistance}
The proof of nonlinear stability of planar viscous shocks in $\R^3$ builds on the low-frequency analysis of the fourth author of this paper and his collaborators in~\cite{GSY}.
ChatGPT (OpenAI) assisted with mathematical discussions, drafting and organizing proofs, checking intermediate calculations, and editing the manuscript.
The authors directed the research and take full responsibility for all mathematical arguments, results, and conclusions.
\par\endgroup

\par\nopagebreak[4]
\medskip
\begingroup\raggedright
\footnotesize
\noindent\begin{tabular}{@{}l@{\quad}l@{}}
\href{mailto:lichengxiang@stu.jxufe.edu.cn}{\texttt{lichengxiang@stu.jxufe.edu.cn}} & (C. Li)\\[1pt]
\href{mailto:nculimin@gmail.com}{\texttt{nculimin@gmail.com}} & (M. Li)\\[1pt]
\href{mailto:liyatao@jxufe.edu.cn}{\texttt{liyatao@jxufe.edu.cn}} & (Y. Li)\\[1pt]
\href{mailto:minghuayang@jxufe.edu.cn}{\texttt{minghuayang@jxufe.edu.cn}} & (M. Yang)\\[3pt]
\multicolumn{2}{@{}l@{}}{\textsuperscript{*}Corresponding author}
\end{tabular}
\par\endgroup

\end{document}